\documentclass{amsart}

\usepackage{mathtools} 
\usepackage{amssymb}
\usepackage{amsthm} 
\usepackage{tikz-cd}
\usepackage[colorlinks]{hyperref}
\usepackage[capitalize]{cleveref} 

\numberwithin{equation}{section}

\newtheorem{introtheorem}{Theorem}

\newcommand*{\crefaliasfix}[1]{\AddToHook{env/#1/begin}{\crefalias{theorem}{#1}\crefalias{section}{#1}}}

\newtheorem{theorem}{Theorem}[section]
\crefaliasfix{theorem}

\newcommand*{\newsiblingtheorem}[3]{
  \newtheorem{#1}[theorem]{#2}%
  \crefname{#1}{#2}{#3}%
  \crefaliasfix{#1}%
}

\newsiblingtheorem{proposition}{Proposition}{Propositions}
\newsiblingtheorem{lemma}{Lemma}{Lemmas}
\newsiblingtheorem{corollary}{Corollary}{Corollaries}

\theoremstyle{definition}

\newsiblingtheorem{definition}{Definition}{Definitions}
\newsiblingtheorem{notation}{Notation}{Notations}

\theoremstyle{remark}

\newsiblingtheorem{remark}{Remark}{Remarks}
\newsiblingtheorem{example}{Example}{Examples}

\newcommand{\ab}{\mathrm{a}} 
\newcommand{\typeA}{\mathrm{A}}
\newcommand{\typeC}{\mathrm{C}}
\let\Omega\varOmega 

\DeclarePairedDelimiter{\abs}{\lvert}{\rvert}
\newcommand{\mirror}[1]{\overline{#1}}
\newcommand{\dmirror}[1]{\widehat{#1}}
\newcommand{\closure}[1]{\overline{#1}}
\newcommand{\restr}[2]{#1|_{#2}}
\newcommand{\dotop}[1]{\mathbin{\dot{#1}}}

\newcommand{\wedgep}{\bigwedge\nolimits}

\newcommand{\Natural}{\mathbb{N}}
\newcommand{\Integer}{\mathbb{Z}}
\newcommand{\Integergt}{\Integer_{> 0}}
\newcommand{\Integerge}{\Integer_{\ge 0}}
\newcommand{\Real}{\mathbb{R}}
\newcommand{\Complex}{\mathbb{C}}

\newcommand{\GL}{\mathrm{GL}}
\newcommand{\SL}{\mathrm{SL}}
\newcommand{\Sp}{\mathrm{Sp}}

\newcommand{\gllie}{\mathfrak{gl}} 
\newcommand{\sllie}{\mathfrak{sl}} 
\newcommand{\splie}{\mathfrak{sp}} 

\newcommand{\alie}{\mathfrak{a}} 
\newcommand{\blie}{\mathfrak{b}} 
\newcommand{\glie}{\mathfrak{g}}
\newcommand{\hlie}{\mathfrak{h}} 
\newcommand{\nlie}{\mathfrak{n}} 
\newcommand{\plie}{\mathfrak{p}} 

\DeclareMathOperator{\id}{id} 
\DeclareMathOperator{\im}{im} 
\DeclareMathOperator{\spn}{span}

\DeclareMathOperator{\pr}{pr} 

\newcommand{\skewtranspose}{\mathsf{ST}} 

\DeclareMathOperator{\gr}{gr} 
\DeclareMathOperator{\Hom}{Hom} 
\DeclareMathOperator{\Symm}{S} 
\DeclareMathOperator{\Univ}{U} 

\DeclareMathOperator{\width}{wd}
\DeclareMathOperator{\es}{es} 
\DeclareMathOperator{\supp}{supp} 
\newcommand{\Columns}{\mathcal{C}}
\newcommand{\Rows}{\mathcal{R}}
\newcommand{\vect}[1]{\mathbf{#1}}  

\newcommand{\Affine}{\mathbb{A}}
\newcommand{\Projective}{\mathbb{P}}
\newcommand{\Gr}{\mathrm{Gr}} 
\newcommand{\Grc}{\Gr^\circ} 
\newcommand{\SpGr}{\mathrm{SpGr}} 
\newcommand{\SpGra}{\SpGr^\ab} 
\newcommand{\SpGrac}{\SpGr^{\ab, \circ}} 
\newcommand{\Gg}{\mathfrak{G}} 
\newcommand{\Gc}{\Gg^\circ} 
\newcommand{\SpGG}{\mathrm{Sp}\mathfrak{G}} 
\newcommand{\SpGa}{\SpGG^\ab} 
\newcommand{\SpGac}{\SpGG^{\ab, \circ}} 
\newcommand{\AdditiveGroup}{\mathbb{G}_\ab} 

\title{Birational maps to degenerate symplectic Grassmannians}
\author[Yoni Katzuv]{Yoni Katzuv}
\address{School of Mathematical Sciences, Tel Aviv University}
\email{k.f.yoni@gmail.com}

\begin{document}

\begin{abstract}
  We study the closure of the graph of the birational map from a projective space to a PBW degenerate symplectic Grassmannian.
  We provide an explicit description of the graph closure and compute the fibers of the natural projection onto the Grassmannian.
  We construct embeddings of the graph closure into the projectivizations of certain cyclic representations of a degenerate symplectic Lie algebra and study algebraic and combinatorial properties of these representations.
  In particular, we describe monomial bases, generalizing the FFLV bases.
\end{abstract}

\maketitle

\section*{Introduction}
In \cite{feigin2024}, the closures of the graphs of birational maps from projective spaces to Grassmannians were studied from combinatorial, algebraic, and geometric points of view.
Additional results regarding these varieties were obtained in \cite{borovik2025}, see also \cite{faulstich2024, faulstich2025}.
The goal of this paper is to study the same construction in type \(\typeC\), i.e., to consider birational maps to Grassmannians of isotropic subspaces in a symplectic vector space.
However, the approach used in the classical case does not adapt itself directly to the symplectic Grassmannian:
In the classical case, the results are proven using a certain group action on the graph closure, but in the symplectic case there is no such group action.
The same obstruction was faced in \cite{feigin2025}, where the goal was to extend the picture to arbitrary type \(\typeA\) flag varieties; instead, PBW degenerations (see \cite{feigin2023}) of these varieties were considered, where suitable group actions can be constructed.
In that case, for a vector space of dimension \(n\), the group is a certain degeneration \(\SL_n^\ab\) of the classical special linear group (\cite{panyushev2012, feigin2014b, barnatan2023, bulois2024}).
We follow suit, and consider PBW degenerations of symplectic Grassmannians as defined in \cite{feigin2014}; the special case of the Lagrangian Grassmannian coincides with its degeneration.
The degenerate symplectic Grassmannian is defined using a certain degeneration \(\Sp_{2n}^\ab\) of the classical symplectic group, and the related group \(\Sp_{2n}^{(d)}\) acts on the associated graph closure.
Let us describe our results in more detail.

Let \(\SpGra(d,2n)\) be the PBW degeneration of the Grassmannian \(\SpGr(d,2n)\) of \(d\)-dimensional isotropic subspaces in a \(2n\)-dimensional symplectic complex vector space.
Both Lie theoretic and geometric descriptions of this variety are discussed in \cite{feigin2014} (see also \cite{balla2023}).
As in the classical case, \(\SpGra(d,2n)\) admits a cellular decomposition into Schubert cells with a unique open cell \(\Affine^N\), where
\[ N = \dim \SpGra(d,2n) = \dim \SpGr(d,2n) = d(2n - d) - \binom{d}{2}. \]
Treating the affine space \(\Affine^N\) as an open part of the projective space \(\Projective^N\), we get a birational map \(\iota : \Projective^N \dashrightarrow \SpGra(d,2n)\).
Our main object of study is the closure of the graph of this map, namely, the variety
\(\SpGa(d,2n) \subseteq \Projective^N \times \SpGra(d,2n)\) which is the closure of the set \(\left\{(x, \iota(x)) :x \in \Affine^N\right\}\).

By definition, there is a projection \(\varphi : \SpGa(d,2n) \twoheadrightarrow \SpGra(d,2n)\).
Our first task is to describe the fibers of this map.
To this end, let us denote by \(W\) the \(2n\)-dimensional symplectic vector space, with a fixed decomposition \(W = W_1 \oplus W_2 \oplus W_3\) such that \(W_1, W_3\) are \(d\)-dimensional and \(W_1 \oplus W_3\) is a symplectic subspace; any \(U \in \SpGra(d,2n)\) is a \(d\)-dimensional subspace of \(W\) whose projection to \(W_1 \oplus W_3\) is isotropic.
Consider the stratification
\[ \SpGra(d,2n) = \bigsqcup_{k = 0}^d \bigsqcup_{l = 0}^{\min \{k, 2 (n - d)\}} \SpGra(d,2n)_{k,l}, \]
where the \((k,l)\)-stratum consists of subspaces \(U \in \SpGra(d,2n)\) such that the dimensions of the intersections \((W_2 \oplus W_3) \cap U\) and \(W_2 \cap U\) are \(k\) and \(l\), respectively; the \((0,0)\)-stratum is the open cell.
We also use a coarser stratification \(\SpGra(d,2n) = \bigsqcup_{k = 0}^d \SpGra(d,2n)_k\) where the \(k\)-stratum is defined only by the first intersection above.
We prove the following theorem.
\begin{introtheorem}
  The projection \(\varphi\) is bijective over \(\SpGra(d,2n)_0 \sqcup \SpGra(d,2n)_1\).
  For \(2 \le k \le d\) and \(0 \le l \le \min \{k, 2 (n - d)\}\), the fiber of \(\varphi\) over each point of \(\SpGra(d,2n)_{k,l}\) is a projective space of dimension
  \[ \binom{k + 1}{2} + \binom{l}{2} - 1. \]
  In particular, \(\varphi^{-1}(\SpGra(d,2n)_k)\) has dimension \(\dim \SpGra(d,2n) - 1\) for every \(k \ge 1\).
\end{introtheorem}

In order to study the varieties \(\SpGa(d,2n)\) we consider the action of a certain group \(\Sp_{2n}^{(d)}\) on \(\SpGa(d,2n)\).
This group is a degeneration of the classical group \(\Sp_{2n}\) depending on the parameter \(d\).
It is defined as \(N_d^\ab \rtimes P_d\), where \(P_d\) is the maximal standard parabolic subgroup of \(\Sp_{2n}\) corresponding to the \(d^\text{th}\) simple root and \(N_d^\ab\) is an abelianization of the opposite unipotent radical \(N_d\) of \(\Sp_{2n}\).
We denote the Lie algebra of \(\Sp_{2n}^{(d)}\) by \(\splie_{2n}^{(d)}\) and the (abelian) Lie algebra of \(N_d^\ab\) by \(\nlie_d^\ab\), which has the same underlying vector space as the Lie algebra \(\nlie_d\) of \(N_d\).

\begin{introtheorem}
  For each pair \(m, M \in \Integergt\) there exists an \(\splie_{2n}^{(d)}\)-module \(L_{m,M}\), cyclic with respect to the action of \(\nlie_d^\ab\), such that \(\SpGa(d,2n)\) embeds into \(\Projective(L_{m,M})\) as the closure of the \(N_d^\ab\)-orbit through the cyclic line.
\end{introtheorem}

The modules \(L_{m,M}\) are defined for all pairs \(m, M \in \Integerge\).
They are responsible for the description of the bihomogeneous coordinate ring of \(\SpGa(d,2n)\) with respect to the Plücker embedding in a product of two projective spaces.
Thus, we are interested in algebraic and combinatorial properties of these modules; we describe them as \(\splie_{2n}^{(d)}\)-modules via explicit relations and find monomial bases, using the monomial bases described in \cite{feigin2011b} for abelianizations of highest weight irreducible \(\splie_{2n}\)-modules.

The monomial bases are described by a generalization of the FFLV bases, as defined in \cite{feigin2024}.
We consider the set of roots \(R_d\) of \(\nlie_d\) and for \(\alpha \in R_d\) denote by \(f_\alpha \in \nlie_d\) the corresponding root vector.
The set \(R_d\) has a natural partial order.
We define the polytope \(X_{m,M} \subset \Real_{\ge 0}^{R_d}\) to consist of points \((x_\alpha)_{\alpha \in R_d}\) subject to the conditions
\[ \sum_{\alpha \in A} x_\alpha \le m \width(A) + M, \quad \forall A \subseteq R_d, \]
where \(\width(A)\) is the width of the subset \(A\) with regard to the partial order on \(R_d\).
This polytope generalizes the poset polytope of \(R_d\) (see \cite{hibi2020, stanley1986}).
Then, \(S_{m,M}\) is defined to be the set of lattice points in \(X_{m,M}\).
We prove the following result.
\begin{introtheorem}
  The application of the elements \(\{\prod_{\alpha \in R_d} f_\alpha^{s_\alpha} : (s_\alpha)_\alpha \in S_{m,M}\}\) of \(\Symm(\nlie_d)\) to the cyclic vector yields a basis of \(L_{m,M}\).
\end{introtheorem}

The paper is organized as follows.
\Cref{algebra} starts with algebraic generalities in types \(\typeA\) and \(\typeC\) and recalls connections between the two.
We then introduce the modules \(L_{m,M}\) and study their algebraic properties using the polytopes \(X_{m,M}\).
In \Cref{geometry} we recall the construction of the degenerate symplectic Grassmannian \(\SpGra(d,2n)\), describe the action of \(\Sp_{2n}^{(d)}\) on it, and decompose it into affine cells.
We then introduce the graph closure \(\SpGa(d,2n)\) and describe the fibers of the natural projection \(\SpGa(d,2n) \twoheadrightarrow \SpGra(d,2n)\), obtaining an explicit description of the variety and calculating its dimension.
Finally, we use the results from the algebraic section to describe the bihomogeneous coordinate ring of \(\SpGa(d,2n)\).
Longer technical proofs, of combinatorial or computational nature, are deferred to \Cref{appendix}.

\section*{Acknowledgments}
The author wishes to thank his advisor, Evgeny Feigin, for introducing him to the study of representation theory and its beautiful connections with geometry and combinatorics, as well as for suggesting the research direction for this work and guiding him along the way.
This work was supported by the ISF grant 493/24.

\section{Algebra} \label{algebra}
In this section we introduce and study the main algebraic objects we are interested in.
Although the focus is the symplectic Lie algebra, at some points we will use its relationship with the special linear Lie algebra.
Thus, we begin with generalities in the two types, pointing out connections between objects of the two types along the way.

\subsection{\texorpdfstring{Generalities in type \(\typeA\)}{Generalities in type A}}
Fix a positive integer \(n\).
Let \(W\) be a complex vector space of dimension \(2n\) with basis denoted by \(\{w_i\}_{i = 1}^{2n}\).
For each subset \(I \subseteq [2n] = \{1, \dots, 2n\}\) we define the subspace \(W_I \coloneqq \spn \{w_i\}_{i \in I} \subseteq W\) and the projection \(\pr_I : W \twoheadrightarrow W_I\) onto \(W_I\) along the subspace \(W_{[2n] \setminus I}\).
In particular, \(W_{\emptyset} = \{0\}\) and \(W_{[2n]} = W\).

Let \(\SL_{2n} = \SL(W)\) be the special linear group and let \(\sllie_{2n}\) be the associated Lie algebra.
The positive roots of \(\sllie_{2n}\) are \(R_+ \coloneqq \{\alpha_{i,j} : 1 \le i \le j < 2n\}\) with simple roots \(\{\alpha_i \coloneqq \alpha_{i,i}\}_{i = 1}^{2n - 1}\) and fundamental weights \(\{\omega_i\}_{i = 1}^{2n - 1}\).
The decomposition of the positive roots as sums of simple roots is then \(\alpha_{i,j} = \sum_{k = i}^j \alpha_k\).

For each \(\alpha \in R_+\) we fix root vectors \(e_\alpha \in \sllie_{2n}\) of \(\alpha\) (a strictly upper triangular matrix) and \(f_\alpha \in \sllie_{2n}\) of \(-\alpha\) (a strictly lower triangular matrix).
We get nilpotent subalgebras \(\nlie_+ = \spn \{e_\alpha\}_{\alpha \in R_+}, \ \nlie_- = \spn \{f_\alpha\}_{\alpha \in R_+}\) and a decomposition \(\sllie_{2n} = \nlie_- \oplus \hlie \oplus \nlie_+\), where \(\hlie\) is the Cartan subalgebra of diagonal (traceless) matrices.

We define additional subalgebras of \(\sllie_{2n}\) which will be of interest later.
Fix \(d \in [2n - 1]\).
Define a subset of \(R_+\)
\[ R_d \coloneqq \{\alpha_{i,j} : 1 \le i \le d \le j < 2n\}; \]
these are all the roots with positive coefficient of \(\alpha_d\) in their decomposition as a sum of simple roots, and note that \(\abs{R_d} = d (2n - d)\).
Then the subspaces
\begin{gather*}
  \alie_d \coloneqq \spn\left\{ f_{\alpha}:\alpha \in R_d \right\} \subset \nlie_-, \quad
  \alie'_d \coloneqq \spn\left\{ f_{\alpha}:\alpha \in R_+ \setminus R_d \right\} \subset \nlie_-, \\
  \plie_d \coloneqq \alie'_d \oplus \hlie \oplus \nlie_+ \subset \sllie_{2n}
\end{gather*}
are all subalgebras.
In particular, \(\plie_d\) is the standard maximal parabolic subalgebra corresponding to the simple root \(\alpha_d\).
Note that \(\sllie_{2n} = \alie_d \oplus \plie_d\) as vector spaces and denote by \(\pr_{\alie_d} : \sllie_{2n} \twoheadrightarrow \alie_d\) the associated projection.

\(\alie_d\) consists of \(2n \times 2n\) matrices of the form \(\left(\begin{smallmatrix}0 & 0 \\ A & 0\end{smallmatrix}\right)\) where \(A\) is a \((2n - d) \times d\) matrix.
Note that \(\alie_d\) is a nilpotent associative algebra and an abelian Lie algebra.

For every dominant integral weight \(\lambda\) of \(\sllie_{2n}\) we denote by \(L_\lambda\) the irreducible \(\sllie_{2n}\)-module of highest weight \(\lambda\) and fix a highest weight vector \(\ell_\lambda \in L_\lambda\).
It is well-known that \(L_\lambda = \Univ(\nlie_-) \ell_\lambda\).
We will be interested in weights of the form \(m \omega_d\) for \(d \in [2n - 1], m \in \Integerge\).

Given \(d \in [2n]\), we consider the exterior power \(\wedgep^d W\) with basis \(\{ w_I : I \in \binom{[2n]}{d} \}\) where \(w_I \coloneqq \bigwedge_{i = 1}^d w_{I_i}\) with \(I = \{I_i\}_{i = 1}^d\) an increasing sequence.
For each \(d \in [2n - 1]\) we identify \(L_{\omega_d} = \wedgep^d W\) via \(\ell_{\omega_d} = w_{[d]}\).
For every \(d \in [2n - 1], m \in \Integerge\) we embed \(L_{m \omega_d} \subseteq (\wedgep^d W)^{\otimes m}\) by identifying \(\ell_{m \omega_d} = (\ell_{\omega_d})^{\otimes m}\).
We have \(L_{m \omega_d} = \Univ(\alie_d) \ell_{m \omega_d}\), because \(\nlie_- = \alie_d \oplus \alie'_d\) and \(\alie'_d\) acts trivially on \(\ell_{\omega_d}\).
In other words, \(L_{m \omega_d}\) is a cyclic \(\alie_d\)-module.

\subsection{\texorpdfstring{Generalities in type \(\typeC\)}{Generalities in type C}}
We describe the situation in type \(\typeC\) with more detail than in type \(\typeA\) due to the specific realization of the group as a matrix group.

From now on, we will refer to objects of type \(\typeA\) introduced in the previous section with an \(\square_\typeA\) subscript, for example, the negative nilpotent subalgebra of \(\sllie_{2n}\) will be denoted \(\nlie_{- , \typeA}\) and the irreducible \(\sllie_{2n}\)-module of highest weight \(\lambda\) will be denoted \(L_{\lambda, \typeA}\); the abelian subalgebra \(\alie_d \subset \sllie_{2n}\) will not need a subscript because the (nonabelian) type \(\typeC\) parallel will be denoted \(\nlie_d\).

From now on we suppose \(n \ge 2\).
Define an involution of \([2n]\) by \(i \mapsto \mirror{i} \coloneqq 2n + 1 - i\).
For each subset \(I \subseteq [2n]\) we write \(\mirror{I} \coloneqq \{\mirror{i} : i \in I\}\); in particular, \(\mirror{[n]} = [2n] \setminus [n]\).
Equip the vector space \(W\) introduced above with the symplectic form given by \((w_i, w_{\mirror{i}}) = 1\) for each \(i \in [n]\) and denote by \(\Omega\) its matrix relative to the standard basis.
Then in terms of \(2n \times 2n\) matrix units, \(\Omega = \sum_{i = 1}^n (E_{i, \mirror{i}} - E_{\mirror{i}, i})\), and in block form,
\[
  \Omega =
  \begin{pmatrix}
    0_{n \times n} & J              \\
    - J            & 0_{n \times n}
  \end{pmatrix},
\]
where \(J\) is the matrix of the involution of \([n]\) given by \(i \mapsto n + 1 - i\).

Let \(\Sp_{2n} = \Sp(W)\) be the symplectic group and let \(\splie_{2n}\) be the associated Lie algebra.
It is well-known that \(\Sp_{2n} \subset \SL_{2n}\) and \(\splie_{2n} \subset \sllie_{2n}\).
In block form we have
\[
  \splie_{2n}
  = \left\{
  \begin{pmatrix}
    A & B                  \\
    C & - A^\skewtranspose
  \end{pmatrix}
  : A, B, C \in \gllie_n, \ B = B^\skewtranspose, C = C^\skewtranspose
  \right\},
\]
where for any \(m \times n\) matrix, we denote by \(A^\skewtranspose\) the \(n \times m\) transposed matrix with respect to the skew diagonal, i.e., \((A^\skewtranspose)_{i,j} = A_{m + 1 - j, n + 1 - i}\).
We will use the term ``persymmetric'' for square matrices \(C\) satisfying \(C = C^\skewtranspose\).

The positive roots of \(\splie_{2n}\) are
\[
  R_+ \coloneqq \{\alpha_{i,j} : 1 \le i \le j < n\} \cup \{\alpha_{i, \mirror{j}} : 1 \le i \le j \le n\}
\]
with simple roots \(\{\alpha_i \coloneqq \alpha_{i,i}\}_{i = 1}^{n - 1} \cup \{\alpha_n \coloneqq \alpha_{n, \mirror{n}}\}\) and fundamental weights \(\{\omega_i\}_{i = 1}^n\).
The set of long positive roots is \(\{\alpha_{\mirror{i}} \coloneqq \alpha_{i, \mirror{i}}\}_{i = 1}^n\).
The positive roots decompose into simple roots as \(\alpha_{i,j} = \sum_{k = i}^j \alpha_k\) and \(\alpha_{i, \mirror{j}} = \sum_{k = i}^n \alpha_k + \sum_{k = j}^{n - 1} \alpha_k\).
We call the first index the row and the second index the column of the positive root.
For easier notation later, define the set of column indices
\[
  \Columns \coloneqq \{1, \dots, n - 1, \mirror{n}, \dots, \mirror{1}\} = \{1, \dots, n - 1, n + 1, \dots, 2n\},
\]
and for each \(i \in [n]\) define the set of column indices on row \(i\),
\[
  \Columns_i \coloneqq \{i, \dots, n - 1, \mirror{n}, \dots, \mirror{i}\} = \{i, \dots, n - 1, n + 1, \dots, 2n + 1 - i\},
\]
so that \(R_+ = \{\alpha_{i,j} : i \in [n], j \in \Columns_i\}\).
Note that these column index sets carry a total order induced from \(\Natural\).
Similarly, we define the set of row indices \(\Rows \coloneqq [n]\) and for each \(j \in \Columns\) we define the set of row indices on column \(j\), \(\Rows_j \coloneqq \{i \in \Rows : j \in \Columns_i\}\).

For each \(i \in \Rows, j \in \Columns_i\) we fix root vectors \(e_{i,j} = e_{\alpha_{i,j}} \in \splie_{2n}\) of \(\alpha_{i,j}\) and \(f_{i,j} = f_{\alpha_{i,j}} \in \splie_{2n}\) of \(-\alpha_{i,j}\); the root vectors \(f_{i, \mirror{i}}\) corresponding to the negative long roots \(-\alpha_{\mirror{i}}\) will be of particular importance later.
We get nilpotent subalgebras \(\nlie_+ = \spn \{e_\alpha\}_{\alpha \in R_+}, \ \nlie_- = \spn \{f_\alpha\}_{\alpha \in R_+}\) and a decomposition \(\splie_{2n} = \nlie_- \oplus \hlie \oplus \nlie_+\), where \(\hlie\) is the Cartan subalgebra of diagonal matrices.
This decomposition is compatible with that of \(\sllie_{2n} = \nlie_{-, \typeA} \oplus \hlie_\typeA \oplus \nlie_{+, \typeA}\) in the sense that \(\nlie_\pm \subset \nlie_{\pm, \typeA}\) and \(\hlie \subset \hlie_\typeA\).

We define additional subalgebras of \(\splie_{2n}\) which will be of interest later.
Fix \(d \in [n]\).
Define a subset of \(R_+\)
\begin{align*}
  R_d
   & \coloneqq \{\alpha_{i,j} : 1 \le i \le d \le j < n\} \cup \{\alpha_{i, \mirror{j}} : 1 \le i \le j \le n, \ i \le d\} \\
   & = \{\alpha_{i,j} : i \in [d], j \in \Columns_i \setminus [d - 1]\};
\end{align*}
these are all the roots with positive coefficient of \(\alpha_d\) in their decomposition as a sum of simple roots, and note that \(\abs{R_d} = d (2n - d) - \binom{d}{2}\).
Then the subspaces
\begin{gather*}
  \nlie_d \coloneqq \spn \{f_\alpha : \alpha \in R_d\} \subset \nlie_-, \quad
  \nlie'_d \coloneqq \spn \{f_\alpha : \alpha \in R_+ \setminus R_d\} \subset \nlie_-, \\
  \plie_d \coloneqq \nlie'_d \oplus \hlie \oplus \nlie_+ \subset \splie_{2n}
\end{gather*}
are all subalgebras.
In particular, \(\plie_d\) is the standard maximal parabolic subalgebra corresponding to the simple root \(\alpha_d\).
Note that \(\splie_{2n} = \nlie_d \oplus \plie_d\) as vector spaces and denote the associated projections by \(\pr_{\nlie_d} : \splie_{2n} \twoheadrightarrow \nlie_d\) and \(\pr_{\plie_d} : \splie_{2n} \twoheadrightarrow \plie_d\).

\(\nlie_d\) consists of \(2n \times 2n\) matrices of the form
\begin{equation} \label{nlie_d}
  \begin{pmatrix}
    0 & 0                & 0                 & 0 \\
    A & 0                & 0                 & 0 \\
    B & 0                & 0                 & 0 \\
    C & B^\skewtranspose & -A^\skewtranspose & 0
  \end{pmatrix}
\end{equation}
where \(A, B\) are \((n - d) \times d\) matrices and \(C\) is a persymmetric \(d \times d\) matrix.
Note that \(\nlie_d\) is nilpotent, but not abelian (unless \(d = n\)).
We have \(\plie_d \subset \plie_{d, \typeA}\) since \(\nlie'_d \subset \alie'_d\), but \(\nlie_d \nsubseteq \alie_d\) (again, unless \(d = n\)).
However, there is a linear embedding given by
\[
  \varepsilon \coloneqq \restr{\pr_{\alie_d}}{\nlie_d} : \nlie_d \hookrightarrow \alie_d;
\]
explicitly, this is the map \(X \mapsto X \circ \pr_{[d]}\) which forgets all but the first \(d\) columns of a matrix.

For every dominant integral weight \(\lambda\) of \(\splie_{2n}\) we denote by \(L_\lambda\) the irreducible \(\splie_{2n}\)-module of highest weight \(\lambda\) and fix a highest weight vector \(\ell_\lambda \in L_\lambda\).
It is well-known that \(L_\lambda = \Univ(\nlie_-) \ell_\lambda\).

For \(\lambda = \sum_{i = 1}^n m_i \omega_i\) with \(m_i \in \Integerge\) let \(\lambda_\typeA \coloneqq \sum_{i = 1}^n m_i \omega_{i, \typeA}\) be the corresponding dominant integral \(\sllie_{2n}\)-weight.
We denote the corresponding \(\sllie_{2n}\)-module by \(L_{\lambda, \typeA} \coloneqq L_{\lambda_\typeA, \typeA}\) and the cyclic vector by \(\ell_{\lambda, \typeA} \coloneqq \ell_{\lambda_\typeA, \typeA}\).
We embed \(L_\lambda \subseteq L_{\lambda, \typeA}\) by \(\ell_\lambda = \ell_{\lambda, \typeA}\).
In particular, we have the irreducible module \(L_{\omega_1} = L_{\omega_1, \typeA} = W\) with highest weight vector \(\ell_{\omega_1} = w_1\), and for all \(d \in [n], m \in \Integerge\), the irreducible module
\[
  L_{m \omega_d} = \Univ(\nlie_-) \ell_{m \omega_d} = \Univ(\nlie_-) \ell_{m \omega_d, \typeA} \subseteq L_{m \omega_d, \typeA} \subseteq \left(\wedgep^d W\right)^{\otimes m}
\]
with highest weight vector \(\ell_{m \omega_d} = \ell_{\omega_d}^{\otimes m}\).
As in type \(\typeA\), \(\nlie'_d \subset \alie'_d\) acts trivially on \(\ell_{\omega_d}\), hence \(L_{m \omega_d} = \Univ(\nlie_d) \ell_{m \omega_d}\).

\begin{remark} \label{power_action}
  For each \(d \in [n]\) and \(i \in \Rows\), the monomial \(f_{i, \mirror{i}}^2 \in \Univ(\nlie_-)\) kills \(\ell_{\omega_d} \in L_{\omega_d}\).
\end{remark}

\subsection{The PBW setup}
In this section we recall the PBW degeneration of representations of simple Lie algebras, as introduced in \cite{feigin2011a} for special linear Lie algebras and in \cite{feigin2011b} for symplectic Lie algebras.

Let \(\glie\) be a simple finite-dimensional complex Lie algebra of rank \(N \ge 2\).
Fix a Cartan decomposition \(\glie = \nlie_- \oplus \hlie \oplus \nlie_+\) and let \(\blie = \hlie \oplus \nlie_+\) be the corresponding Borel subalgebra.
Let \(R_+\) be the set of positive roots, denote by \(\{\alpha_i\}_{i = 1}^N, \{\omega_i\}_{i = 1}^N \subset \hlie^*\) the simple roots and the fundamental weights of \(\glie\).
For each \(\alpha \in R_+\) fix a vector \(f_\alpha \in \nlie_-\) corresponding to the negative root \(-\alpha\), so that \(\nlie_- = \spn \{f_\alpha : \alpha \in R_+\}\).
For every dominant integral weight \(\lambda\) of \(\glie\), let \(L_\lambda\) be the corresponding highest weight \(\glie\)-module with highest weight vector \(\ell_\lambda\).
Then \(L_\lambda = \Univ(\nlie_-) \ell_\lambda\), \(\nlie_+\) kills \(\ell_\lambda\) and \(\hlie \ell_\lambda = \Complex \ell_\lambda\).

The universal enveloping algebra \(\Univ(\nlie_-)\) is filtered by increasing degree,
\[
  {\Univ(\nlie_-)}_s \coloneqq \spn \left\{ \prod_{i = 1}^r X_i : r \le s, X_i \in \nlie_- \right\} \quad (s \in \Integerge);
\]
we will also write \(\Univ(\nlie_-)_{-1} \coloneqq \{0\}\).
By the Poincaré--Birkhoff--Witt theorem, the associated graded algebra
\[
  \gr \Univ(\nlie_-) \coloneqq \bigoplus_{s = 0}^\infty \Univ(\nlie_-)_s / \Univ(\nlie_-)_{s - 1}
\]
is isomorphic to the symmetric algebra \(\Symm(\nlie_-)\).
The filtration on \(\Univ(\nlie_-)\) induces the PBW filtration on the cyclic \(\nlie_-\)-module \(L_\lambda\) by \(L_\lambda(s) \coloneqq \Univ(\nlie_-)_s \ell_\lambda\), which means \(L_\lambda(-1) = \{0\}\) and
\[
  L_\lambda(s) = \spn \left\{ \prod_{i = 1}^r X_i \cdot \ell_\lambda : r \le s, X_i \in \nlie_- \right\} \quad (s \in \Integerge).
\]
The PBW degeneration of \(L_\lambda\) is the graded space associated to the PBW filtration of \(L_\lambda\):
\[
  L_\lambda^\ab \coloneqq \gr L_\lambda = \bigoplus_{s = 0}^\infty L_\lambda^\ab(s),
  \quad L_\lambda^\ab(s) \coloneqq L_\lambda(s) / L_\lambda(s - 1) \quad (s \in \Integerge).
\]
We denote by \([\square]_s : L_\lambda(s) \twoheadrightarrow L_\lambda^\ab(s)\) the quotient map, and write \(\ell_\lambda^\ab \coloneqq [\ell_\lambda]_0\) for the spanning vector of \(L_\lambda^\ab(0)\).

The \emph{vector space} \(\nlie_-\) acts on \(L_\lambda^\ab\) with \(X \in \nlie_-\) sending \([u]_s \in L_\lambda^\ab(s)\) to \([X u]_{s + 1} \in L_\lambda^\ab(s + 1)\).
However, this is not an action of the Lie algebra, since \(\nlie_-\) is not abelian while the action is commutative.
Let \(\nlie_-^\ab\) be the abelian Lie algebra with underlying vector space \(\nlie_-\); later, we will write \(\square^\ab : \nlie_- \to \nlie_-^\ab\) for the vector space isomorphism.
Then \(L_\lambda^\ab\) \emph{is} a module over the Lie algebra \(\nlie_-^\ab\).
This Lie algebra action extends to an action of \(\Univ(\nlie_-^\ab) = \Symm(\nlie_-)\) as follows:
If \(\tilde{x} \in \Symm^r (\nlie_-)\) is a homogeneous element, to compute \(\tilde{x} [u]_s\) we take any preimage \(x \in \Univ(\nlie_-)_r\) of \(\tilde{x}\) under the surjection \(\Univ(\nlie_-)_r \twoheadrightarrow \Symm^r (\nlie_-)\) and get \(\tilde{x} [u]_s = [x u]_{r + s}\).
Then \(L_\lambda^\ab\) is a graded \(\Symm(\nlie_-)\)-module, with grading induced by that of \(\Symm(\nlie_-)\), and it has a cyclic vector \(\ell_\lambda^\ab\).

In addition, \(L_\lambda(s)\) is a \(\blie\)-module, hence the quotient \(L_\lambda^\ab(s)\) has a natural structure of a \(\blie\)-module.
Therefore the direct sum \(L_\lambda^\ab\) has a natural structure of a \(\blie\)-module, with the action preserving the grading.
The same is true for any parabolic subalgebra \(\plie \subset \glie\) satisfying \(\plie \ell_\lambda \subseteq \Complex \ell_\lambda\) in place of \(\blie\).

\bigskip

We now specialize the results for the Lie algebras and weights that interest us.
Recall the negative nilpotent subalgebras \(\nlie_- \subset \splie_{2n}\) and \(\nlie_{-, \typeA} \subset \sllie_{2n}\), with the first contained in the second.
\begin{itemize}
  \item For each \(d \in [2n - 1]\), let \(\alie_d^\ab \subset \nlie_{-, \typeA}^\ab\) be the subalgebra which is the image of \(\alie_d\) under the vector space isomorphism; then \(\alie_d^\ab \simeq \alie_d\) as Lie algebras since they are both abelian and have the same underlying vector space.
  \item For each \(d \in [n]\), let \(\nlie_d^\ab \subset \nlie_-^\ab\) be the subalgebra which is the image of \(\nlie_d\) under the vector space isomorphism.
\end{itemize}
We get the following results.
\begin{lemma} \label{abelianized_module}
  For any \(m \in \Integerge\), \(L_{m \omega_d}^\ab\) is a cyclic \(\nlie_d^\ab\)-module which is graded over \(\Symm(\nlie_d)\).
  It is also a module over \(\plie_d\), whose action preserves the grading.
\end{lemma}
\begin{lemma} \label{abelianized_module_type_A}
  For any \(m \in \Integerge\), \(L_{m \omega_d, \typeA}^\ab\) is a cyclic \(\alie_d\)-module which is graded over \(\Symm(\alie_d)\).
  It is also a module over \(\plie_{d, \typeA}\), whose action preserves the grading.
  The action of \((\alie'_d)^\ab\) on \(L_{m \omega_d, \typeA}^\ab\) is trivial.

  Moreover (see \cite[Section 2.1]{feigin2024}), \(L_{m \omega_d, \typeA}^\ab \simeq L_{m \omega_d, \typeA}\) as graded \(\Symm(\alie_d)\)-modules via \(\ell_{m \omega_d, \typeA}^\ab \mapsto \ell_{m \omega_d, \typeA}\).
  In particular, this is an isomorphism of \(\alie_d\)-modules.
\end{lemma}

The degenerate modules in types \(\typeA\) and \(\typeC\) are intimately connected.
\begin{remark} \label{epsilon_ab}
  Recall the embedding \(\varepsilon = \restr{\pr_{\alie_d}}{\nlie_d} : \nlie_d \hookrightarrow \alie_d\) which is projection along \(\alie'_d\).
  Then for any \(X \in \nlie_d\), we have \(X^\ab - \varepsilon(X) \in (\alie'_d)^\ab\) hence \(X^\ab\) and \(\varepsilon(X)\) have the same image under the representation \(\nlie_{-, \typeA}^\ab \to \gllie(L_{m \omega_d, \typeA}^\ab)\), since \((\alie'_d)^\ab\) acts trivially on \(L_{m \omega_d, \typeA}^\ab\) (\Cref{abelianized_module_type_A}).
  Consequently, we have the following commutative diagram of vector spaces, where both the bottom and the right arrow are restrictions of \(\nlie_{-, \typeA}^\ab \to \gllie(L_{m \omega_d, \typeA}^\ab)\):
  \[
    \begin{tikzcd}
      \nlie_d \arrow[d, hook, "\varepsilon"] \arrow[r] & \nlie_d^\ab \arrow[d] \\
      \alie_d \arrow[r] & \gllie(L_{m \omega_d, \typeA}^\ab).
    \end{tikzcd}
  \]
  In other words, \(X^\ab u = \varepsilon(X) u\) for any \(X \in \nlie_d, u \in L_{m \omega_d, \typeA}^\ab\).
\end{remark}

Recall that for any dominant integral \(\splie_{2n}\)-weight \(\lambda\), we embed the highest weight \(\splie_{2n}\)-module \(L_\lambda\) in the highest weight \(\sllie_{2n}\)-module \(L_{\lambda, \typeA}\) by identifying their highest weight vectors, i.e., \(L_\lambda = \Univ(\nlie_-) \ell_{\lambda, \typeA} \subseteq L_{\lambda, \typeA}\).
This relationship extends to the associated graded modules.
\begin{proposition}[{\cite[Proposition 3.1]{feigin2014}}]
  For any dominant integral weight \(\lambda\) of \(\splie_{2n}\), the cyclic \(\nlie_-^\ab\)-module \(\Symm(\nlie_-) \ell_{\lambda, \typeA}^\ab \subseteq L_{\lambda, \typeA}^\ab\) is isomorphic to \(L_\lambda^\ab\) via \(\ell_{\lambda, \typeA}^\ab \mapsto \ell_\lambda^\ab\).
\end{proposition}
Specializing to \(\lambda \coloneqq m \omega_d\) we get:
\begin{lemma} \label{Symm_nn_-_module_embedding}
  The cyclic \(\nlie_d^\ab\)-module \(\Symm(\nlie_d) \ell_{m \omega_d, \typeA}^\ab \subseteq L_{m \omega_d, \typeA}^\ab\) is isomorphic to \(L_{m \omega_d}^\ab\) via \(\ell_{m\omega_d, \typeA}^\ab \mapsto \ell_{m\omega_d}^\ab\).
\end{lemma}
\begin{proof}
  From the preceding proposition, \(\Symm(\nlie_-) \ell_{m \omega_d, \typeA}^\ab \simeq L_{m \omega_d}^\ab\) as \(\nlie_-^\ab\)-modules. \\
  Since \(\nlie_- = \nlie_d \oplus \nlie'_d\) and \(\nlie'_d \subset \alie'_d\) kills \(\ell_{\omega_d, \typeA}\) it also kills \(\ell_{m \omega_d, \typeA}\) and \(\ell_{m \omega_d, \typeA}^\ab\), so \(\Symm(\nlie_-) \ell_{m \omega_d, \typeA}^\ab = \Symm(\nlie_d) \ell_{m\omega_d, \typeA}^\ab\).
  Finally, \(\nlie_d \subset \nlie_-\) hence the isomorphism of \(\nlie_-^\ab\)-modules is in particular an isomorphism of \(\nlie_d^\ab\)-modules.
\end{proof}

Thus, we have a sequence of vector spaces
\begin{equation} \label{connection_A_C}
  \begin{array}{ccccccc}
    L_{\omega_d}^\ab    & \hookrightarrow & L_{\omega_d, \typeA}^\ab    & \simeq  & L_{\omega_d, \typeA}    & = & \wedgep^d W \\
    \ell_{\omega_d}^\ab & \mapsto         & \ell_{\omega_d, \typeA}^\ab & \mapsto & \ell_{\omega_d, \typeA} & = & w_{[d]},
  \end{array}
\end{equation}
where the first map is an embedding of \(\nlie_d^\ab\)-modules and the second map is an isomorphism of \(\alie_d\)-modules.
Denote by the same name \(\varepsilon : \Symm(\nlie_d) \hookrightarrow \Symm(\alie_d)\) the unique extension of the embedding \(\varepsilon : \nlie_d \hookrightarrow \alie_d\).
For any \(x \in \Symm(\nlie_d)\), the first map sends \(x \ell_{\omega_d}^\ab\) to \(x \ell_{\omega_d, \typeA}^\ab = \varepsilon(x) \ell_{\omega_d, \typeA}^\ab\) (\Cref{epsilon_ab}), which is sent by the second map to \(\varepsilon(x) \ell_{\omega_d, \typeA} = \varepsilon(x) w_{[d]}\).

We finish this section with the definition of a degeneration \(\splie_{2n}^{(d)}\) of \(\splie_{2n}\), parame\-trized by \(d \in [n]\).
See \cite{panyushev2013} for a generalization of this construction.
The vector space isomorphism \(\nlie_d^\ab \simeq \nlie_d \simeq \splie_{2n} / \plie_d\) induces an adjoint action of \(\plie_d\) on \(\nlie_d^\ab\), which is given explicitly as follows:
If \(X \in \plie_d, Y \in \nlie_d\) then \(X \cdot Y^\ab = (\pr_{\nlie_d} [X, Y])^\ab\).

Define the degenerate symplectic Lie algebra \(\splie_{2n}^{(d)}\) to have underlying vector space \(\nlie_d^\ab \oplus \plie_d \simeq \splie_{2n}\) and Lie algebra structure as follows:
\(\plie_d\) is a subalgebra, \(\nlie_d^\ab\) is an abelian ideal, and the adjoint action of \(\plie_d\) on \(\nlie_d^\ab\) is as described above, i.e., \([X, Y^\ab] = (\pr_{\nlie_d} [X, Y])^\ab\) for \(X \in \plie_d, Y \in \nlie_d\).
The next result follows immediately from the definitions.
\begin{lemma} \label{abelianized_module_over_degenerate}
  The actions of \(\nlie_d^\ab\) and \(\plie_d\) on \(L_{m \omega_d}^\ab\) glue into an action of the Lie algebra \(\splie_{2n}^{(d)}\), i.e., \(L_{m \omega_d}^\ab\) is an \(\splie_{2n}^{(d)}\)-module.
\end{lemma}

Let \(P_d \subset \Sp_{2n}\) be the standard parabolic subgroup with Lie algebra \(\plie_d\);
equivalently, \(P_d\) is the stabilizer of \(W_{[d]}\) in \(\Sp_{2n}\).
Since \(\operatorname{Ad}_x\) preserves \(\plie_d\) for \(x \in P_d\), the group \(P_d\) acts on \(\splie_{2n} / \plie_d \simeq \nlie_d^\ab\), explicitly by
\(x \cdot Y^\ab = (\pr_{\nlie_d}(x Y x^{-1}))^\ab\) for \(x \in P_d, Y \in \nlie_d\);
the differential of this action is the action of \(\plie_d\) on \(\nlie_d^\ab\).
Let \(\AdditiveGroup\) be the additive group of the complex field and denote \(N_d^\ab \coloneqq \AdditiveGroup^{\dim \nlie_d} = \AdditiveGroup^{\abs{R_d}}\).
Using the basis \(\{f_\alpha^\ab\}_{\alpha \in R_d}\) of \(\nlie_d^\ab\), this is an Lie group with Lie algebra \(\nlie_d^\ab\) and a bijective exponential map \(\exp : \nlie_d^\ab \to N_d^\ab\).
Therefore we may define the degenerate symplectic Lie group \(\Sp_{2n}^{(d)} \coloneqq N_d^\ab \rtimes P_d\), where \(N_d^\ab\) is a normal abelian subgroup and \(P_d\) is a subgroup, with conjugation given by \(x (\exp Y^\ab) x^{-1} = \exp (x \cdot Y^\ab)\) for \(x \in P_d, Y \in \nlie_d\).
Its Lie algebra is then \(\splie_{2n}^{(d)}\).

\subsection{\texorpdfstring{The cyclic \(\nlie_d^\ab\)-modules}{The cyclic modules}}
In this section we define the main algebraic object of this paper.

We start with a general construction of cyclic modules.
Let \(\glie\) be a complex Lie algebra.
We define the cyclic product of two cyclic \(\glie\)-modules \(L, L'\) with fixed cyclic vectors \(\ell, \ell'\) to be the cyclic \(\glie\)-submodule of \(L \otimes L'\) generated by \(\ell \otimes \ell'\):
\[ L \odot L' \coloneqq \Univ(\glie)(\ell \otimes \ell') \subseteq L \otimes L'. \]
For every \(m \in \Integerge\) we define the \(m^{\text{th}}\) cyclic power of a cyclic \(\glie\)-module \(L\) with fixed cyclic vector \(\ell\) in the obvious way: \(L^{\odot m} \coloneqq \Univ(\glie) \ell^{\otimes m} \subseteq L^{\otimes m}\).

In the case of \(\glie = \nlie_d \subset \splie_{2n}\) and the modules discussed above, for any \(m, m' \in \Integerge\) we have
\[
  L_{m \omega_d} \odot L_{m' \omega_d}
  = \Univ(\nlie_d) (\ell_{m \omega_d} \otimes \ell_{m' \omega_d})
  = \Univ(\nlie_d) \ell_{(m + m') \omega_d} = L_{(m + m') \omega_d}.
\]
In addition, the equality \(L_{\omega_d}^{\odot m} = (L_{\omega_d})^{\odot m} = L_{m \omega_d}\) follows from the calculation above and the associativity of the tensor product.

The following result is a special case of \cite[Theorem 4.6]{feigin2011b}.
\begin{lemma} \label{cyclic_power_and_abelianization_commute}
  For any \(m \in \Integerge\), we have \((L_{\omega_d}^\ab)^{\odot m} \simeq (L_{\omega_d}^{\odot m})^\ab = L_{m \omega_d}^\ab\) as \(\nlie_d^\ab\)-modules via \((\ell_{\omega_d}^\ab)^{\otimes m} \mapsto \ell_{m \omega_d}^\ab\).
\end{lemma}

We define a one-dimensional extension of \(\nlie_d^\ab\) which would be a graded \(\nlie_d^\ab\)-module.
Let \(V \coloneqq V(0) \oplus V(1)\) where \(V(0)\) is a one-dimensional vector space spanned by a vector \(v\) and \(V(1) = \nlie_d^\ab\), hence \(\dim V = 1 + \dim \nlie_d^\ab = 1 + \abs{R_d}\).
Then \(V\) admits a natural structure of an \(\nlie_d^\ab\)-module with the trivial action on \(V(1)\) and \(X^\ab \cdot v \coloneqq X^\ab \in \nlie_d^\ab = V(1)\) for all \(X \in \nlie_d\).
It is clear that \(V\) is a cyclic \(\nlie_d^\ab\)-module with cyclic vector \(v\).
An equivalent description is as a quotient of the symmetric algebra by the homogeneous ideal generated by degree-\(2\) homogeneous elements:
\(V \simeq \Symm(\nlie_d) / \langle\Symm^2 (\nlie_d)\rangle\) via \(v \mapsto 1 + \langle\Symm^2 (\nlie_d)\rangle\).

Similarly, we define for any \(M \in \Integerge\) the cyclic \(\nlie_d^\ab\)-module
\[
  V_M \coloneqq \Symm(\nlie_d) / \langle\Symm^{M + 1} (\nlie_d)\rangle
\]
with cyclic vector \(v_M \in V_M\), the image of \(1 \in \Symm^0 (\nlie_d)\) in \(V_M\).
It is graded with \(V_M = \bigoplus_{r = 0}^M V_M (r)\) where \(V_M (r) \simeq \Symm^r (\nlie_d)\).
We denote by \([\square]_M : \Symm(\nlie_d) \twoheadrightarrow V_M\) the quotient map.

\begin{remark} \label{v_M_isomorphism}
  There is an isomorphism of \(\nlie_d^\ab\)-modules
  \[
    V_M \simeq V^{\odot M} = \Univ(\nlie_d^\ab) v^{\otimes M} = \Symm(\nlie_d) v^{\otimes M}
  \]
  given by \(v_M \mapsto v^{\otimes M}\).
\end{remark}

Since \(\nlie_d^\ab\) is a \(\plie_d\)-module, so is \(\Symm(\nlie_d^\ab)\).
Thus, there is a vector space action of \(\splie_{2n}^{(d)}\) on \(\Symm(\nlie_d^\ab)\).
In fact, \(\splie_{2n}^{(d)}\) acts on \(\Symm(\nlie_d^\ab)\) as a Lie algebra.
As a consequence we have:
\begin{lemma} \label{V_M_module_over_degenerate}
  \(V_M\) has a natural structure of an \(\splie_{2n}^{(d)}\)-module.
\end{lemma}

We are now ready to define the main algebraic object of this paper.
We present two isomorphic definitions.

\begin{definition}
  Let \(m, M \in \Integerge\).
  Define the cyclic \(\nlie_d^\ab\)-module
  \[
    L_{m,M} \coloneqq L_{m \omega_d}^\ab \odot V_M
  \]
  with cyclic vector \(\ell_{m,M} \coloneqq \ell_{m \omega_d}^\ab \otimes v_M\).
  Define the cyclic \(\nlie_d^\ab\)-module
  \[
    L'_{m,M} \coloneqq (L_{\omega_d}^\ab)^{\odot m} \odot V^{\odot M}
  \]
  with cyclic vector \(\ell'_{m,M} \coloneqq (\ell_{\omega_d}^\ab)^{\otimes m} \otimes v^{\otimes M}\).
\end{definition}
\begin{remark}
  \(L'_{m,M} = L_{1,0}^{\prime \odot m} \odot L_{0,1}^{\prime \odot M}\).
\end{remark}

\begin{lemma} \label{module_isomorphism}
  \(L_{m,M} \simeq L'_{m,M}\) as \(\nlie_d^\ab\)-modules via \(\ell_{m,M} \mapsto \ell'_{m,M}\).
  In particular, \(L_{m,M} \simeq L_{1,0}^{\odot m} \odot L_{0,1}^{\odot M}\).
\end{lemma}
\begin{proof}
  Combine \Cref{cyclic_power_and_abelianization_commute} and \Cref{v_M_isomorphism}.
\end{proof}

We have seen that the two cyclic factors of \(L_{m,M}\) are \(\splie_{2n}^{(d)}\)-modules (\Cref{abelianized_module_over_degenerate}, \Cref{V_M_module_over_degenerate}) therefore so is \(L_{m,M}\).
Note that \(\plie_d\) scales the cyclic vector \(\ell_{m,M}\), and moreover, that \(\nlie_+\) kills it.

\begin{remark} \label{Symm_nn_d_to_L_m_M_is_nn_pluss_linear}
  The map \(\Symm(\nlie_d) = \Symm(\nlie_d^\ab) \twoheadrightarrow L_{m,M}, \, x \mapsto x \ell_{m,M}\) is \(\nlie_+\)-linear.
\end{remark}

\subsection{Bases}
In this section we will construct bases for the modules \(L_{m,M}\).
We first recall past results.

\cite[Theorem B]{feigin2011b} constructs bases of the irreducible \(\splie_{2n}\)-modules \(L_\lambda\) (and of their associated graded modules \(L_\lambda^\ab\)) for any dominant integral weight \(\lambda\) in terms of certain polytopes.
It builds upon the type \(\typeA\) case, presented in \cite{feigin2011a} and conjectured in \cite{vinberg2005}.

Let \(\le\) be the partial order on the set \(R_+\) of positive roots of \(\splie_{2n}\) given, for \(i, k \in \Rows, j \in \Columns_i, l \in \Columns_k\), by \(\alpha_{i,j} \le \alpha_{k,l}\) if and only if \(i \le k\) and \(j \le l\).
\begin{example}
  For \(n = 4\), i.e., \(\splie_{8}\), the partial order \(\le\) on \(R_+\) has the following Hasse diagram, with the subset \(R_3\) in \textbf{bold}.
  \[
    \begin{tikzcd}[sep=small]
      \alpha_{1,1} \arrow[r] & \alpha_{1,2} \arrow[d] \arrow[r] & \boldsymbol{\alpha_{1,3}} \arrow[d] \arrow[r] & \boldsymbol{\alpha_{1, \mirror{4}}} \arrow[d] \arrow[r] & \boldsymbol{\alpha_{1, \mirror{3}}} \arrow[d] \arrow[r] & \boldsymbol{\alpha_{1, \mirror{2}}} \arrow[d] \arrow[r] & \boldsymbol{\alpha_{1, \mirror{1}}} \\
      & \alpha_{2,2} \arrow[r] & \boldsymbol{\alpha_{2,3}} \arrow[d] \arrow[r] & \boldsymbol{\alpha_{2, \mirror{4}}} \arrow[d] \arrow[r] & \boldsymbol{\alpha_{2, \mirror{3}}} \arrow[d] \arrow[r] & \boldsymbol{\alpha_{2, \mirror{2}}} \\
      & & \boldsymbol{\alpha_{3,3}} \arrow[r] & \boldsymbol{\alpha_{3, \mirror{4}}} \arrow[d] \arrow[r] & \boldsymbol{\alpha_{3, \mirror{3}}} \\
      & & & \alpha_{4, \mirror{4}}.
    \end{tikzcd}
  \]
\end{example}

Throughout the paper there will be additional partial orders, some of them total, defined on \(R_+\) (or one of its subsets); whenever we talk about a chain in \(R_+\) (or one of its subsets) we always mean a chain with regard to the partial order \(\le\) defined here.

\begin{notation}
  For any \(\vect{s} = (s_\alpha)_{\alpha \in R_d} \in \Integerge^{R_d}\) define the monomial
  \[
    f^\vect{s} \coloneqq \prod_{\alpha \in R_d}f_\alpha^{s_\alpha} \in \Symm(\nlie_d).
  \]
  For any \(A \subseteq B \subseteq R_d\) and \(\vect{x} \in \Real^{B}\) we write \(\sum_A \vect{x} \coloneqq \sum_{\alpha \in A} x_\alpha\), and \(\abs{\vect{x}} \coloneqq \sum_B \vect{x}\).
\end{notation}

The following result is a special case of {\cite[Theorem B]{feigin2011b}}.
\begin{proposition}
  The set \(\{f^\vect{s} \ell_{m \omega_d}^\ab : \vect{s} \in S_{m \omega_d}\}\) is a basis of \(L_{m \omega_d}^\ab\), where \(S_{m \omega_d}\) is the set of lattice points in the convex polytope
  \[
    X_{m \omega_d} = \left\{ \vect{x} \in \Real_{\ge 0}^{R_d} : \forall \text{ chain } C \subseteq R_d, \sum_C \vect{x} \le m \right\}.
  \]
\end{proposition}

\begin{example}
  When \(m = 1\), \(S_{\omega_d}\) consists of the indicator functions of antichains in \(R_d\).
\end{example}

We now define a polytope \(X_{m,M} \subset \Real_{\ge 0}^{R_d}\) which would play the same role for the \(\splie_{2n}^{(d)}\)-module \(L_{m,M}\) that the polytope \(X_\lambda\) plays for \(L_\lambda\).

\begin{definition}
  Define a convex polytope \(X_{m,M} \subset \Real_{\ge 0}^{R_d}\) by
  \[
    X_{m,M} \coloneqq \left\{ \vect{x} \in \Real_{\ge 0}^{R_d} : \forall A \subseteq R_d, \sum_A \vect{x} \le m \width(A) + M \right\}.
  \]
  Here \(\width(A)\) is the minimal number of (disjoint) chains in \(R_d\) (with respect to the partial order induced from \(R_+\)) needed to cover \(A\), or, equivalently, by Dilworth's theorem \cite{dilworth1950}, the maximal cardinality of an antichain in \(A\) (with respect to the same partial order).
  Denote the set of lattice points by \(S_{m,M} \coloneqq X_{m,M} \cap \Integer^{R_d}\).
\end{definition}

\begin{example} \label{example_0_M}
  For \(m = 0\),
  \[
    X_{0,M}
    = \left\{ \vect{x} : \forall A \subseteq R_d, \sum_A \vect{x} \le M \right\}
    = \left\{ \vect{x} : \abs{\vect{x}} = \sum_{R_d} \vect{x} \le M \right\}
  \]
  is the simplex in \(\Real_{\ge 0}^{R_d}\) scaled by \(M\).
\end{example}

\begin{example} \label{example_m_0}
  For \(M = 0\), we get \(X_{m \omega_d}\):
  \[
    X_{m,0}
    = \left\{ \vect{x} : \forall A \subseteq R_d,\sum_A \vect{x} \le m \width(A) \right\}
    = \left\{ \vect{x} : \forall \text{ chain } C \subseteq R_d, \sum_C \vect{x} \le m \right\}.
  \]
\end{example}

The definition is a special case of the polytopes considered in \cite{feigin2024}.
The next combinatorial result will be useful in what follows.
\begin{theorem}[{\cite[Theorem 1.3]{feigin2024}}] \label{minkowski}
  For any \(m, m', M, M' \in \Integerge\) one has
  \[ S_{m,M} + S_{m',M'} = S_{m + m',M + M'}. \]
\end{theorem}

Over the rest of this section we will prove:
\begin{theorem} \label{basis}
  The set \(\{f^\vect{s} \ell_{m,M} : \vect{s} \in S_{m,M}\}\) is a basis of \(L_{m,M}\).
  The relations
  \begin{equation} \label{relations}
    f^\vect{s} \ell_{m,M} = 0 \text{ for } \vect{s} \in \Integerge^{R_d} \text{ with } \supp \vect{s} \subseteq \{\alpha_{\mirror{i}}\}_{i = 1}^d, \abs{\vect{s}} > m \abs{\supp\vect{s}} + M
  \end{equation}
  are defining relations of \(L_{m,M}\) as a cyclic \(\splie_{2n}^{(d)}\)-module.
\end{theorem}

\begin{proposition} \label{linear_independence}
  The set \(\{f^\vect{s} \ell_{m,M} : \vect{s} \in S_{m,M}\}\) is linearly independent.
\end{proposition}
The proof is similar to the one used for type \(\typeA\) in \cite{feigin2024}, and we give it here with more detail.
We use the combinatorial result from \cite{feigin2024} (\Cref{minkowski}) and some results from \cite{feigin2017}.

First, we specialize \cite[Definition 2.3]{feigin2017} to the case of the nilpotent Lie algebra \(\nlie_d^\ab\).
\begin{definition}
  Fix a homogeneous monomial order \(\le\) on \(\Symm(\nlie_d)\) and let \(L\) be a cyclic \(\nlie_d^\ab\)-module with cyclic vector \(\ell \in L\).
  A multi-exponent \(\vect{s} \in \Integerge^{R_d}\) is said to be essential for \(L\) if
  \[ f^\vect{s} \ell \notin \spn \{f^\vect{t} \ell : \vect{t} \in \Integerge^{R_d}, f^\vect{t} < f^\vect{s}\}. \]
  In that case we say that \(f^\vect{s}\) is an essential monomial and \(f^\vect{s} \ell\) is an essential vector.
  An essential basis consists of essential vectors.
\end{definition}
\begin{notation}
  We denote by \(\es(L) \subset \Integerge^{R_d}\) the set of essential multi-exponents of a cyclic \(\nlie_d^\ab\)-module \(L\) with a fixed cyclic vector.
\end{notation}

\begin{lemma}
  \(\{f^\vect{s} \ell_{0,1} : \vect{s} \in S_{0,1}\}\) is an essential basis of \(L_{0,1}\) with regard to any homogeneous monomial order on \(\Symm(\nlie_d)\).
\end{lemma}
\begin{proof}
  We have (\Cref{module_isomorphism}) that \(L_{0,1} \simeq L'_{0,1} = V\) via \(\ell_{0,1} \mapsto v\), hence it is equivalent to prove the result after replacing \(\ell_{0,1}\) by \(v\) and \(L_{0,1}\) by \(V\).
  By \Cref{example_0_M},
  \[
    S_{0,1}
    = \left\{ \vect{s} \in \Integerge^{R_d} : \abs{\vect{s}} \le 1 \right\}
    = \{\vect{0}\} \cup \{(\delta_{\alpha, \beta})_{\alpha \in R_d} : \beta \in R_d \}
  \]
  therefore
  \[
    \{f^\vect{s} v : \vect{s} \in S_{0,1}\}
    = \{1 v\} \cup \{f_\alpha v : \alpha \in R_d\}
    = \{v\} \cup \{f_\alpha : \alpha \in R_d\}
  \]
  is certainly a basis of \(V\).
  To see that it is essential, note that its monomials consists of all monomials of degrees \(0\) and \(1\), hence it is an initial segment of any homogeneous monomial order (which, by definition, compares first by degree).
\end{proof}

\begin{lemma} \label{s10}
  There exists a homogeneous monomial order on \(\Symm(\nlie_d)\) with regard to which \(\{f^\vect{s} \ell_{1,0} : \vect{s} \in S_{1,0}\}\) is an essential basis of \(L_{1,0}\).
\end{lemma}
\begin{proof}
  Recall that \(L_{1,0} = L_{\omega_d}^\ab\) and \(\ell_{1,0} = \ell_{\omega_d}^\ab\).
  By \Cref{example_m_0}, \(S_{1,0} = S_{\omega_d}\).
  Hence \(\{f^\vect{s} \ell_{1,0} : \vect{s} \in S_{1,0}\}\) is a basis of \(L_{\omega_d}^\ab\).
  To show that it is essential, it suffices to prove that \(\es(L_{\omega_d}^\ab) \subseteq S_{\omega_d}\), since the two sets have the same cardinality \(\dim L_{\omega_d}^\ab\).
  We will actually prove the contrapositive \(\Integerge^{R_d} \setminus S_{\omega_d} \subseteq \Integerge^{R_d} \setminus \es(L_{\omega_d}^\ab)\).

  \cite[Theorem 3.4]{feigin2011b} contains the necessary ingredient for showing this claim.
  It provides a homogeneous monomial order \(\preceq\) on \(\Symm(\nlie_-)\) such that if \(\vect{s} \in \Integerge^{R_+} \setminus S_{\omega_d}\), then there exists a homogeneous expression \(f^\vect{s} - \sum_{\vect{t} \prec \vect{s}} c_\vect{t} f^\vect{t} \in I_{\omega_d}\), where the ideal \(I_{\omega_d} \subseteq \Symm(\nlie_-)\) kills \(\ell_{\omega_d}^\ab\).
  In other words, \(\vect{s} \in \Integerge^{R_+} \setminus S_{\omega_d}\) implies \(f^\vect{s} \ell_{\omega_d}^\ab \in \spn \{f^\vect{t} \ell_{\omega_d}^\ab : \vect{t} \in \Integerge^{R_+}, \vect{t} \prec \vect{s}\}\).
  But we already know that \(\alpha \in R_+ \setminus R_d\) implies \(f_\alpha \ell_{\omega_d} = 0 \in L_{\omega_d}\) hence \(f_\alpha \ell_{\omega_d}^\ab = 0 \in L_{\omega_d}^\ab\), therefore \(\vect{t} \in \Integerge^{R_+} \setminus \Integerge^{R_d}\) implies \(f^\vect{t} \ell_{\omega_d}^\ab = 0\) and consequently
  \(\spn \{f^\vect{t} \ell_{\omega_d}^\ab : \vect{t} \in \Integerge^{R_+}, \vect{t} \prec \vect{s}\} = \spn \{f^\vect{t} \ell_{\omega_d}^\ab : \vect{t} \in \Integerge^{R_d}, \vect{t} \prec \vect{s}\}\).

  Combining everything together we get that if \(\vect{s} \in \Integerge^{R_d} \setminus S_{\omega_d}\) then
  \[ f^\vect{s} \ell_{\omega_d}^\ab \in \spn \left\{ f^\vect{t} \ell_{\omega_d}^\ab : \vect{t} \in \Integerge^{R_d}, \vect{t} \prec \vect{s} \right\}, \]
  which is exactly the definition of \(\vect{s} \notin \es(L_{\omega_d}^\ab)\).
\end{proof}

\begin{proof}[Proof of \Cref{linear_independence}]
  Fix the homogeneous monomial order on \(\Symm(\nlie_d)\) from \Cref{s10}, then \(S_{0,1} = \es(L_{0,1})\) and \(S_{1,0} = \es(L_{1,0})\).
  Let \(U, V\) be any cyclic \(\nlie_d^\ab\)-modules.
  Then by \cite[Proposition 2.11]{feigin2017}, if \(\vect{s} \in \es(U), \vect{t} \in \es(V)\) then \(\vect{s} + \vect{t} \in \es(U \odot V)\).
  In other words, \(\es(U) + \es(V) \subseteq \es(U \odot V)\).
  Consequently and by the isomorphism \(L_{m,M} \simeq L_{1,0}^{\odot m} \odot L_{0,1}^{\odot M}\) from \Cref{module_isomorphism},
  \[
    \es(L_{m,M})
    = \es(L_{1,0}^{\odot m} \odot L_{0,1}^{\odot M})
    \supseteq \sum_1^m \es(L_{1,0}) + \sum_1^M \es(L_{0,1})
    = \sum_1^m S_{1,0} + \sum_1^M S_{0,1}.
  \]
  By
  \Cref{minkowski}, the latter equals \(S_{m,M}\), so we get \(S_{m,M} \subseteq \es(L_{m,M})\).
  The essential monomials define linearly independent vectors, hence \(\{f^\vect{s} \ell_{m,M} : \vect{s} \in S_{m,M}\}\) is linearly independent.
\end{proof}

\begin{proposition} \label{spanning}
  \(L_{m,M} = \spn \{f^\vect{s} \ell_{m,M} : \vect{s} \in S_{m,M}\}\).
\end{proposition}

Since \(L_{m,M} = \Symm(\nlie_d) \ell_{m,M}\) and \(\nlie_d = \spn \{f_\alpha : \alpha \in R_d\}\), it is clear that
\[ L_{m,M} = \spn \left\{ f^\vect{s} \ell_{m,M} : \vect{s} \in \Integerge^{R_d} \right\}. \]
A first step in making the spanning set smaller is:
\begin{lemma} \label{supported_on_long_roots}
  For any \(\vect{s} \in \Integerge^{R_d}\) supported only on the long roots with \(\abs{\vect{s}} > m \abs{\supp\vect{s}} + M\), we have \(f^\vect{s} \ell_{m,M} = 0\).
\end{lemma}
\begin{proof}
  The action of the symmetric algebra on the cyclic vector is given by
  \[
    f^\vect{s} \ell_{m,M}
    = f^\vect{s} (\ell_{m\omega_d}^\ab \otimes v_M)
    = \sum_{\vect{t} + \vect{u} = \vect{s}} (f^\vect{t} \ell_{m\omega_d}^\ab \otimes f^\vect{u} v_M),
  \]
  where the summation is over all decompositions of \(\vect{s}\) into a (componentwise) sum of two multi-exponents \(\vect{t}, \vect{u} \in \Integerge^{R_d}\).
  Let \(\vect{u} \in \Integerge^{R_d}\) and consider \(f^\vect{u} v_M\); it would be zero if \(\abs{\vect{u}} > M\) by the definition \(V_M = \Symm(\nlie_d) / \langle\Symm^{M + 1} (\nlie_d)\rangle\).
  Consequently, the summation remains the same if we
  only consider decompositions of \(\vect{s}\) satisfying \(\abs{\vect{u}} \le M\).

  We show that each term in the summation is zero, so fix a decomposition \(\vect{t} + \vect{u} = \vect{s}\) satisfying \(\abs{\vect{u}} \le M\), and we will show that \(f^\vect{t} \ell_{m\omega_d}^\ab = 0\).
  Recall that \(L_{m \omega_d}^\ab \simeq (L_{\omega_d}^\ab)^{\odot m}\) via \(\ell_{m\omega_d}^\ab \mapsto (\ell_{\omega_d}^\ab)^{\otimes m}\) (\Cref{cyclic_power_and_abelianization_commute}) hence it suffices to show that \(f^\vect{t} \cdot (\ell_{\omega_d}^\ab)^{\otimes m} = 0\).
  But
  \[
    f^\vect{t} \cdot (\ell_{\omega_d}^\ab)^{\otimes m}
    = \sum_{\sum_{i = 1}^m \vect{t}^i  = \vect{t}} \bigotimes_{i = 1}^m f^{\vect{t}^i} \ell_{\omega_d}^\ab,
  \]
  where the summation is over all decompositions of \(\vect{t}\) into a sum of \(m\) multi-exponents \(\vect{t}^i \in \Integerge^{R_d}\).
  Consequently, it suffices to show that for any decomposition \(\sum_{i = 1}^m \vect{t}^i = \vect{t}\) there exists \(i \in [m]\) such that \(f^{\vect{t}^i} \ell_{\omega_d}^\ab = 0\), which is moreover implied by showing \(f^{\vect{t}^i} \ell_{\omega_d} = 0\).

  The assumptions \(\abs{\vect{s}} > m \abs{\supp\vect{s}} + M\) and \(\abs{\vect{u}} \le M\) together give
  \[
    \sum_{i = 1}^m \abs{\vect{t}^i}
    = \abs*{\sum_{i = 1}^m \vect{t}^i}
    = \abs{\vect{t}}
    = \abs{\vect{s}} - \abs{\vect{u}}
    > m \abs{\supp\vect{s}},
  \]
  so by the pigeonhole principle there is \(i \in [m]\) with \(\abs{\vect{t}^i} > \abs{\supp\vect{s}} \ge \abs{\supp\vect{t}^i}\) (the latter inequality follows from \(\vect{t}^i \le \vect{t} \le \vect{s}\), componentwise).
  Therefore there exists \(\alpha \in R_d\) satisfying \(t^i_\alpha \ge 2\), and by assumption \(\alpha\) must be a long root.
  Then
  \(f^{\vect{t}^i} \ell_{\omega_d} = f^{\vect{t}'} f_\alpha^2 \ell_{\omega_d}\) for some \(\vect{t}' \in \Integerge^{R_d}\).
  Since \(\alpha\) is a long root, there is \(j \in [n]\) such that \(\alpha = \alpha_{\mirror{j}}\), so \(f_\alpha = f_{j, \mirror{j}}\).
  Then \Cref{power_action} says that \(f_\alpha^2 \ell_{\omega_d} = f_{j, \mirror{j}}^2 \ell_{\omega_d} = 0\) which finishes the proof.
\end{proof}

To prove \Cref{spanning}, we will show that any monomial in \(\Symm(\nlie_d)\) can be rewritten as a linear combination of the monomials defined by \(S_{m,M}\) using the relations of \Cref{supported_on_long_roots}.
This will involve induction on monomials with regard to a monomial order that we define now.

\begin{notation}
  Let \(\vect{s} \in \Integerge^{R_d}\).
  For every \(i \in \Rows\) denote \(s_{i, \bullet} \coloneqq \sum_{j \in \Columns_i} s_{i,j}\) and for every \(j \in \Columns\) denote \(s_{\bullet, j} = \sum_{i \in \Rows_j} s_{i,j}\).
\end{notation}

\begin{definition} \label{monomial_order}
  We define a total order on \(\{f_\alpha : \alpha \in R_d\}\) by saying, for \(i, k \in [d], j \in \Columns_i, l \in \Columns_k\), that \(f_{i,j} < f_{k,l}\) if \(i < k\), or \(i = k\) and \(j < l\).
  There should be no confusion of the total order \((\{f_\alpha : \alpha \in R_d\}, \le)\) with the partial order \((R_d, \le)\) (induced from \((R_+, \le)\)) since their underlying sets are different.
  Note that \(\alpha_{i,j} \le \alpha_{k,l} \Rightarrow f_{i,j} \le f_{k,l}\).

  Let \(\le\) denote the corresponding homogeneous lexicographic monomial order (see \cite[Chapter 2, \S 2, Definitions 3 and 5]{cox2025}) on \(\Symm(\nlie_d) = \Complex[f_\alpha : \alpha \in R_d]\):
  For \(\vect{s}, \vect{t} \in \Integerge^{R_d}\), we say that \(f^\vect{s} > f^\vect{t}\) if \(\abs{\vect{s}} > \abs{\vect{t}}\), or \(\abs{\vect{s}} = \abs{\vect{t}}\) and the greatest \(f_\alpha\) satisfying \(s_\alpha \ne t_\alpha \) has \(s_\alpha > t_\alpha \).

  We define another monomial order on \(\Symm(\nlie_d)\) denoted \(\dotop{\le}\).
  For \(\vect{s}, \vect{t} \in \Integerge^{R_d}\), we say that \(f^\vect{s} \dotop{>} f^\vect{t}\) if either
  \begin{enumerate}
    \def\labelenumi{(\alph{enumi})}
    \item \(\abs{\vect{s}} > \abs{\vect{t}}\), or
    \item \(\abs{\vect{s}} = \abs{\vect{t}}\) and \((s_{n + 1 - i, \bullet})_{i = 1}^n < (t_{n + 1 - i, \bullet})_{i = 1}^n\) in the lexicographic order of \(\Integer^n\), or
    \item \(\abs{\vect{s}} = \abs{\vect{t}}\) and \((s_{n + 1 - i, \bullet})_{i = 1}^n = (t_{n + 1 - i, \bullet})_{i = 1}^n\) and \(f^\vect{s} > f^\vect{t}\) in the homogeneous lexicographic monomial order on \(\Symm(\nlie_d)\) (this amounts to lexicographic order because the two monomials have the same total degree).
  \end{enumerate}
\end{definition}

\begin{example}
  For \(n = 4\), i.e., \(\splie_{8}\), and \(d = 3\), the total order \(\le\) on \(\{f_\alpha : \alpha \in R_3\}\) has the following Hasse diagram.
  \[
    \begin{tikzcd}[sep=small]
      f_{1,3} \arrow[r] & f_{1,\mirror{4}} \arrow[r] & f_{1,\mirror{3}} \arrow[r] & f_{1,\mirror{2}} \arrow[r] & f_{1,\mirror{1}} \arrow[dllll] \\
      f_{2,3} \arrow[r] & f_{2,\mirror{4}} \arrow[r] & f_{2,\mirror{3}} \arrow[r] & f_{2,\mirror{2}} \arrow[dlll] \\
      f_{3,3} \arrow[r] & f_{3,\mirror{4}} \arrow[r] & f_{3,\mirror{3}}.
    \end{tikzcd}
  \]
\end{example}

\begin{lemma} \label{monomial_with_chain_support_is_maximal_among_those_with_same_row_column_sums}
  Let \(\vect{s}, \vect{t} \in \Integerge^{R_d}\) such that \(\supp \vect{s}\) is a chain in the poset \(R_d\), \(s_{i, \bullet} = t_{i, \bullet}\) for all \(i \in \Rows\), and \(s_{\bullet, j} = t_{\bullet, j}\) for all \(j \in \Columns\).
  Then \(\vect{s} \ne \vect{t}\) implies \(f^\vect{s} \dotop{>} f^\vect{t}\).
\end{lemma}
\begin{proof}
  First, note that conditions (a-b) of \Cref{monomial_order} do not hold, that is, we have \(\abs{\vect{s}} = \sum_{i = 1}^n s_{i, \bullet} = \sum_{i = 1}^n t_{i, \bullet} = \abs{\vect{t}}\) and \((s_{n + 1 - i, \bullet})_{i = 1}^n = (t_{n + 1 - i, \bullet})_{i = 1}^n\), so the \(\dotop{\le}\)-ordering of \(f^\vect{s}, f^\vect{t}\) is determined by condition (c).
  In other words, we must prove \(f^\vect{s} > f^\vect{t}\) in the lexicographic monomial order on \(\Symm(\nlie_d)\) induced by the total order on \(\{f_\alpha : \alpha \in R_d\}\).

  Since \(\vect{s} \ne \vect{t}\), the set \(\{f_\alpha : \alpha \in R_d, \, s_\alpha \ne t_\alpha\}\) is nonempty, hence admits a maximum element \(f_{i,j}\) with some \(i \in [d], j \in \Columns_i\).
  We have a dichotomy \(s_{i,j} < t_{i,j}\) or \(s_{i,j} > t_{i,j}\).
  If \(s_{i,j} > t_{i,j}\) then by definition of the lexicographic order, \(f^\vect{s} > f^\vect{t}\) and we are done, so we suppose \(s_{i,j} < t_{i,j}\) and derive a contradiction.

  Since \(\sum_{k \in \Rows_j} s_{k,j} = s_{\bullet, j} = t_{\bullet, j} = \sum_{k \in \Rows_j} t_{k,j}\) and \(s_{i,j} < t_{i,j}\) there must be \(k \in \Rows_j \setminus \{i\}\) such that \(s_{k,j} > t_{k,j} \ge 0\), and by maximality of \(f_{i,j}\) we have \(f_{k,j} < f_{i,j}\) hence \(k < i\).
  Since \(\sum_{l \in \Columns_i} s_{i,l} = s_{i, \bullet} = t_{i, \bullet} = \sum_{l \in \Columns_i} t_{i,l}\) and \(s_{i,j} < t_{i,j}\) there must be \(l \in \Columns_i \setminus \{j\}\) such that \(s_{i,l} > t_{i,l} \ge 0\), and by maximality of \(f_{i,j}\) we have \(f_{i,l} < f_{i,j}\) hence \(l < j\).

  \(k < i\) and \(l < j\) imply that \(\{\alpha_{k,j}, \alpha_{i,l}\}\), a subset of \(\supp \vect{s}\), is an antichain in the poset \(R_d\), contradicting the assumption that \(\supp \vect{s}\) is a chain.
\end{proof}

In what follows we set up notation used in showing that general monomials can be rewritten as linear combinations of monomials defined by \(S_{m,M}\) using the relations of \Cref{supported_on_long_roots}.

\begin{notation} \label{definition_i}
  Let \(\vect{s} \in \Integerge^{R_d} \setminus \{\vect{0}\}\) such that \(\supp \vect{s}\) is a chain in the poset \(R_d\).
  Define \(i(\vect{s}) \in \Rows\) to be the row index of \(\min \supp \vect{s}\), i.e., there exists \(j \in \Columns_{i(\vect{s})}\) such that \(\min \supp \vect{s} = \alpha_{i(\vect{s}), j}\).
  Similarly, define \(i'(\vect{s}) \in \Rows\) to be the row index of \(\max \supp \vect{s}\).
\end{notation}

\begin{lemma} \label{supp_s_rectangle}
  Let \(\vect{s}, i \coloneqq i(\vect{s}), i' \coloneqq i'(\vect{s})\) be as in \Cref{definition_i}.
  Then \(i \le i' \le d\) and \(\vect{s}\) is supported in the rectangle
  \begin{multline*}
    \{\alpha_{j,k} : j \in \{i, \dots, i'\}, \, k \in \Columns_j \setminus [d - 1]\} \\
    = \{\alpha_{j,k} : i \le j \le i' \le d \le k < n\} \cup \{\alpha_{j,\mirror{k}} : i \le j \le i' \le k \le n\}.
  \end{multline*}
\end{lemma}
\begin{proof}
  Let \(l \in \Columns_i, l' \in \Columns_{i'}\) such that \(\alpha_{i,l} = \min \supp \vect{s}, \, \alpha_{i', l'} = \max \supp \vect{s}\).
  Recall that
  \[
    R_d = \{\alpha_{j,k} : j \in [d], k \in \Columns_j \setminus [d - 1]\}.
  \]
  Suppose \(\alpha_{j,k} \in R_d \cap \supp \vect{s}\), then by definition of \(i, i'\) we have \(\alpha_{i,l} \le \alpha_{j,k} \le \alpha_{i', l'}\) hence \(i \le j \le i'\) as required.
\end{proof}

In what follows we deal with the action of \(\Univ(\nlie_+)\) on \(\Symm(\nlie_d)\).
Thus, elements of \(\nlie_+\) will be called ``operators'' and elements of \(\nlie_d\) will be called ``factors'' (of monomials in the symmetric algebra).

\begin{notation} \label{definition_z}
  Let \(\vect{s}, i(\vect{s}), i'(\vect{s})\) be as in \Cref{definition_i}.
  Define \(z(\vect{s}) \coloneqq x(\vect{s}) y(\vect{s})\), elements of \(\Univ(\nlie_+)\), by
  \[
    x(\vect{s}) \coloneqq \prod_{j = i(\vect{s}) + 1}^{i'(\vect{s})} e_{i(\vect{s}), j - 1}^{s_{j, \bullet}}, \quad
    y(\vect{s}) \coloneqq \prod_{k = d}^{n - 1} e_{i(\vect{s}), \mirror{k + 1}}^{s_{\bullet, k}} \prod_{k = \max \{i(\vect{s}) + 1 ,i'(\vect{s})\}}^n e_{i(\vect{s}), k - 1}^{s_{\bullet, \mirror{k}}},
  \]
  where the order of the operators in each product is from the least index to the greatest one.
\end{notation}

\begin{remark} \label{deg_z}
  If \(\vect{s}, i \coloneqq i(\vect{s}), z \coloneqq z(\vect{s})\) are as in \Cref{definition_z} then \(\deg z = 2 \abs{\vect{s}} - s_{\bullet, \mirror{i}} - s_{i, \bullet}\) (total degree in positive root vectors).
  In particular, \(s_{i, \mirror{i}} < \abs{\vect{s}}\) implies \(\deg z > 0\).
\end{remark}

Most of the combinatorial machinery for the proof of \Cref{spanning} is encapsulated in the following lemma, which gives the induction step in rewriting a monomial supported on a chain as a linear combination of monomials defined by \(S_{m,M}\).

\begin{lemma} \label{z_f_s}
  Let \(\vect{s}, i(\vect{s}), z(\vect{s})\) be as in \Cref{definition_z}.
  Then
  \[
    z(\vect{s}) \cdot f_{i(\vect{s}), \mirror{i(\vect{s})}}^{\abs{\vect{s}}} \in c f^\vect{s} + \spn \{f^\vect{t} : \vect{t} \in T(\vect{s})\}
  \]
  for some \(c \in \Integergt\), where
  \[
    T(\vect{s}) \coloneqq \left\{ \vect{t} \in \Integerge^{R_d} : \abs{\vect{s}} = \abs{\vect{t}}, \, (\forall j \in [i(\vect{s}) - 1], t_{j, \bullet} = 0 ), \, f^\vect{s} \dotop{>} f^\vect{t} \right\}.
  \]
\end{lemma}
See \Cref{appendix} for the \hyperlink{proof_z_f_s}{proof}.

We need the next result on the poset \(R_d\) to help us apply \Cref{z_f_s} for monomials that are not supported on a chain, by partitioning an arbitrary subset into disjoint chains.

\begin{lemma} \label{chain_partition}
  Any \(A \subseteq R_d\) can be written as the disjoint union of chains \(A = \bigsqcup_{k = 1}^a C_k\), \(a \coloneqq \width(A)\) such that \((i_k)_{k = 1}^a\) is strictly increasing, where \(i_k\) is the row index of \(\min C_k\).
\end{lemma}
See \Cref{appendix} for the \hyperlink{proof_chain_partition}{proof}.

\begin{example}
  For \(n = 5, d = 4\), the following is a Hasse diagram of \(R_4\) with the elements outside of a certain subset \(A\) deleted.
  Note that \(\width(A) = 3\).
  The partition into disjoint chains \(A = \bigsqcup_{k = 1}^3 C_k\) provided by the lemma is shown with elements of \(C_1\) in (parentheses), elements of \(C_2\) in [brackets], and elements of \(C_3\) in \{braces\}.
  Note \(i_1 = 1 < i_2 = 2 < i_3 = 3\).
  \[
    \begin{tikzcd}[sep=small]
      (\alpha_{1,4}) \arrow[d] \arrow[r] & (\alpha_{1, \mirror{5}}) \arrow[d] \arrow[r] & \phantom{\alpha_{1, \mirror{4}}} \arrow[d] \arrow[r] & (\alpha_{1, \mirror{3}}) \arrow[d] \arrow[r] & \phantom{\alpha_{1, \mirror{2}}} \arrow[d] \arrow[r] & \phantom{\alpha_{1, \mirror{1}}} \\
      {\lbrack\alpha_{2,4}\rbrack} \arrow[d] \arrow[r] & {\lbrack\alpha_{2, \mirror{5}}\rbrack} \arrow[d] \arrow[r] & {\lbrack\alpha_{2, \mirror{4}}\rbrack} \arrow[d] \arrow[r] & (\alpha_{2, \mirror{3}}) \arrow[d] \arrow[r] & (\alpha_{2, \mirror{2}}) \\
      \{\alpha_{3,4}\} \arrow[d] \arrow[r] & \phantom{\alpha_{3, \mirror{5}}} \arrow[d] \arrow[r] & {\lbrack\alpha_{3, \mirror{4}}\rbrack} \arrow[d] \arrow[r] & {\lbrack\alpha_{3, \mirror{3}}\rbrack} \\
      \phantom{\alpha_{4,4}} \arrow[r] & \phantom{\alpha_{4, \mirror{5}}} \arrow[r] & \{\alpha_{4, \mirror{4}}\}.
    \end{tikzcd}
  \]
\end{example}

We can now prove the spanning property.

\begin{proof}[Proof of \Cref{spanning}]
  Since
  \[
    L_{m,M} = \Symm(\nlie_d) \ell_{m,M} = \spn \left\{ f^\vect{s} \ell_{m,M} : \vect{s} \in \Integerge^{R_d} \right\},
  \]
  it suffices to show that \(f^\vect{t} \ell_{m,M} \in \spn \{f^\vect{s} \ell_{m,M} : \vect{s} \in S_{m,M}\}\) for any \(\vect{t} \in \Integerge^{R_d} \setminus S_{m,M}\).
  By induction over the well-order \(\dotop{\le}\), it suffices to show
  \[
    f^\vect{t} \ell_{m,M} \in \spn \left\{ f^\vect{u} \ell_{m,M} : \vect{u} \in \Integerge^{R_d}, \, f^\vect{t} \dotop{>} f^\vect{u} \right\}.
  \]

  Having fixed \(\vect{t} \in \Integerge^{R_d} \setminus S_{m,M}\), there exists \(A \subseteq R_d\) such that \(\sum_A \vect{t} > m \width(A) + M\).
  Let \(A' \coloneqq A \cap \supp \vect{t}\), then \(\width(A) \ge \width(A')\) and
  \[
    \sum_{A'} \vect{t} = \sum_A \vect{t} > m \width(A) + M \ge m \width(A') + M
  \]
  so we may suppose without loss of generality that \(A \subseteq \supp \vect{t}\).
  Moreover, since \(f^\vect{t} = f^{\restr{\vect{t}}{A}} f^{\vect{t} - \restr{\vect{t}}{A}}\) and \(\dotop{\le}\) is a monomial order, it suffices to treat the monomial \(f^{\restr{\vect{t}}{A}}\), i.e., assume that \(A = \supp \vect{t}\).

  Write \(a \coloneqq \width(A)\).
  Then by \Cref{chain_partition} we can write \(A\) as a disjoint union of \(a\) chains in \(R_d\), \(A = \bigsqcup_{k = 1}^a C_k\), such that the sequence \((i_k)_{k = 1}^a\) is strictly increasing for \(i_k\) the row index of \(\min C_k\).
  Let \(\vect{t}^{(k)} \coloneqq \restr{\vect{t}}{C_k}\), i.e., it is the same as \(\vect{t}\) on \(C_k\) and zero elsewhere, then \(\vect{t} = \sum_{k = 1}^a \vect{t}^{(k)}\) and
  \[
    \sum_{k = 1}^a \abs{\vect{t}^{(k)}} = \abs{\vect{t}} = \sum_A \vect{t} > ma + M.
  \]
  Let \(\vect{s} \in \Integerge^{R_d}\) be given by \(s_{i_k, \mirror{i_k}} \coloneqq \abs{\vect{t}^{(k)}}\) for each \(k \in [a]\) and zero everywhere else.
  Then \(\abs{\supp \vect{s}} \le a\) hence
  \[
    \abs{\vect{s}} = \sum_{k = 1}^a \abs{\vect{t}^{(k)}} > ma + M \ge m \abs{\supp \vect{s}} + M,
  \]
  and by \Cref{supported_on_long_roots}, \(f^\vect{s} \ell_{m,M} = 0\).

  Note that \(i_k = i(\vect{t}^{(k)})\) of \Cref{definition_i} and \((i_k)_{k = 1}^a\) is an increasing sequence.
  Set \(z \coloneqq \prod_{k = 1}^a z(\vect{t}^{(k)}) \in \Univ(\nlie_+)\), note that the product is ordered with increasing \(k\).
  We claim that
  \[
    z \cdot f^\vect{s} \in c \cdot f^\vect{t} + \spn \{f^\vect{u} : f^\vect{t} \dotop{>} f^\vect{u}\}
  \]
  for some \(c \in \Integergt\).
  From the claim it follows that
  \[
    f^\vect{t} \ell_{m,M} \in \frac{1}{c} (z \cdot f^\vect{s}) \ell_{m,M} + \spn \{f^\vect{u} \ell_{m,M} : f^\vect{t} \dotop{>} f^\vect{u}\} = \spn \{f^\vect{u} \ell_{m,M} : f^\vect{t} \dotop{>} f^\vect{u}\}
  \]
  since \((z \cdot f^\vect{s}) \ell_{m,M} = z \cdot (f^\vect{s} \ell_{m,M}) = z \cdot 0 = 0\) (by \(\nlie_+\)-linearity of the map \(\Symm(\nlie_d) \twoheadrightarrow L_{m,M}\), see \Cref{Symm_nn_d_to_L_m_M_is_nn_pluss_linear}), and this completes the proof.

  \bigskip

  To prove the claim we compute \(z \cdot f^\vect{s}\):
  \[
    z \cdot f^\vect{s}
    = \prod_{k = 1}^a z(\vect{t}^{(k)}) \cdot \prod_{k = 1}^a f_{i_k, \mirror{i_k}}^{\abs{\vect{t}^{(k)}}}.
  \]
  Recall that \(z(\vect{t}^{(k)})\) is a product of operators \(\{e_{i_k, j}:j \in \Columns_{i_k}\}\) which kill all factors \(\{f_{i, \mirror{i}} : i \in \Rows \setminus \{i_k\}\}\) and in particular the factors \(\{f_{i_j, \mirror{i_j}} : j \in [a] \setminus \{k\}\}\).
  By \Cref{z_f_s},
  \[
    z(\vect{t}^{(k)}) \cdot f_{i_k, \mirror{i_k}}^{\abs{\vect{t}^{(k)}}}
    \in c_k f^{\vect{t}^{(k)}} + \spn \{f^\vect{u} : \vect{u} \in T(\vect{t}^{(k)})\}
  \]
  for some \(c_k \in \Integergt\); if \(\vect{u} \in \{\vect{t}^{(k)}\} \cup T(\vect{t}^{(k)})\) then \(u_{j,  \bullet} = 0\) for all \(j \in [i_k - 1]\) hence all operators \(\{e_{j,l} : j \in [i_k - 1], l \in \Columns_j\}\) kill \(f^\vect{u}\), and in particular \(z(\vect{t}^{(j)})\) kills \(f^\vect{u}\) for all \(j \in [k - 1]\).
  Therefore
  \[
    z \cdot f^\vect{s}
    = \prod_{k = 1}^a \left( z(\vect{t}^{(k)}) \cdot f_{i_k, \mirror{i_k}}^{\abs{\vect{t}^{(k)}}} \right)
    \in \prod_{k = 1}^a \left( c_k f^{\vect{t}^{(k)}} + \spn \{f^\vect{u} : \vect{u} \in T(\vect{t}^{(k)})\} \right).
  \]
  Expanding the product, we get the sum of
  \[
    \prod_{k = 1}^a c_k f^{\vect{t}^{(k)}} = \left( \prod_{k = 1}^a c_k \right)f^\vect{t}
  \]
  and an element of
  \[
    \spn \left\{ \prod_{k = 1}^a f^{\vect{u}^{(k)}} : \left( \forall k \in [a], \, \vect{u}^{(k)} \in \Integerge^{R_d}, f^{\vect{t}^{(k)}} \dotop{\ge} f^{\vect{u}^{(k)}} \right), \, \left( \exists k \in [a], f^{\vect{t}^{(k)}} \dotop{>} f^{\vect{u}^{(k)}} \right) \right\}.
  \]
  Every monomial in the spanning set strictly precedes \(f^\vect{t}\) with regard to \(\dotop{\le}\) by the definition of monomial orders, so in total the claim on the form of \(z \cdot f^\vect{s}\) holds.
\end{proof}

Finally, all ingredients for describing the basis of \(L_{m,M}\) are ready.
\begin{proof}[Proof of \Cref{basis}]
  The claim about a basis of \(L_{m,M}\) is the conjunction of linear independence (\Cref{linear_independence}) and the spanning property just proven (\Cref{spanning}).

  We turn to the claim about the defining relations.
  \Cref{supported_on_long_roots} shows that the given relations indeed hold true in \(L_{m,M}\).
  In the proof of \Cref{spanning} we have shown that these relations allow us to rewrite any \(f^{\vect{t}} \ell_{m,M}, \vect{t} \in \Integerge^{R_d}\) in terms of the basis, so in particular they let us rewrite any annihilating monomial in terms of these relations.
  Hence these relations are defining.
\end{proof}

\section{Geometry} \label{geometry}

We turn now to the geometric side of the paper.
We begin with a recollection of results in type \(\typeA\) from \cite{feigin2024}, then define the geometric object of interest and study its properties.

\subsection{\texorpdfstring{Recollection of type \(\typeA\) results}{Recollection of type A results}}
For any \(d \in [2n]\) we consider the Grassmannian \(\Gr(d,2n)\) of \(d\)-dimensional subspaces of the \(2n\)-dimensional vector space \(W\).
The Plücker embedding \(\Gr(d,2n) \hookrightarrow \Projective(\wedgep^d W)\) is given by \(U \mapsto \wedgep^d U\) and is \(\SL_{2n}\)-equivariant (the exterior power of a representation has a natural structure of a representation).

\(\Gr(d,2n)\) admits a Schubert cell decomposition \(\bigsqcup_{I \in \binom{[2n]}{d}} C_I\) (see \cite{fulton1996}), with the cell \(C_I\) consisting of \(U \in \Gr(d,2n)\) admitting a basis \(\{u_i\}_{i \in I}\) such that \(u_i \in w_i + W_{[2n] \setminus ([i] \cup I)}\) for all \(i \in I\).
In other words,
\[
  C_I = \left\{ U \in \Gr(d,2n): \forall i \in [2n], \, \dim (W_{[2n] \setminus [i]} \cap U) = \abs{I \setminus [i]} \right\}.
\]
\(C_I\) is isomorphic to an affine space of dimension \(d(2n - d) + \binom{d + 1}{2} - \sum I\).
\begin{definition}
  Define
  \[
    \Grc(d,2n)
    \coloneqq C_{[d]}
    = \left\{ U \in \Gr(d,2n) : \dim (W_{[2n] \setminus [d]} \cap U) = 0 \Leftrightarrow \dim \pr_{[d]} U = d \right\};
  \]
  this is the open Schubert cell.
\end{definition}

In the decomposition defined above we used the standard ordering of the basis of \(W\), but we can use any ordering.
An ordering that will be useful later is
\[
  w_1, w_2, \dots, w_d, \ w_{\mirror{d}} = w_{2n + 1 - d}, \dots, w_{\mirror{2}}, w_{\mirror{1}} = w_{2n}, \ w_{d + 1}, w_{d + 2}, \dots, w_{\mirror{d + 1}} = w_{2n - d},
\]
which is given by the permutation \(\sigma\) of \([2n]\) defined as
\[
  \sigma(i) \coloneqq \begin{cases}
    i,             & 1 \le i \le d  \\
    2 (n - d) + i, & d < i \le 2d   \\
    i - d,         & 2d < i \le 2n.
  \end{cases}
\]
Write \(w'_i \coloneqq w_{\sigma(i)}\) for all \(i \in [2n]\) and \(W'_I \coloneqq W_{\sigma(I)}, \pr'_I \coloneqq \pr_{\sigma(I)}\) for all \(I \subseteq [2n]\).
For \(I \in \binom{[2n]}{d}\) we define
\[
  C'_I \coloneqq \left\{ U \in \Gr(d,2n) : \forall i \in [2n], \, \dim (W'_{[2n] \setminus [i]} \cap U) = \abs{I \setminus [i]} \right\}.
\]
Note that we still have the same open cell
\(C'_{[d]} = \Grc(d,2n) = C_{[d]}\) because \(\restr{\sigma}{[d]} = \id_{[d]}\), and \(\dim C'_I = \dim C_I\) for all \(I \in \binom{[2n]}{d}\).

\bigskip

The following isomorphism of algebraic varieties underlies the birational map studied in \cite{feigin2024} (see also \cite{landsberg2002}):
\begin{equation} \label{iso_varieties_type_A}
  \begin{array}{ccccl}
    \alie_d & \longrightarrow & \exp\alie_d & \longrightarrow & \Grc(d,2n)                                    \\
    X       & \longmapsto     & \exp X      & \longmapsto     & \exp X \cdot W_{[d]} = \im ({\pr_{[d]}} + X).
  \end{array}
\end{equation}
It induces a birational map \(\iota_\typeA : \Projective (V_\typeA) \dashrightarrow \Gr(d,2n)\) where \(V_\typeA \coloneqq \Complex v \oplus \alie_d\) and \(\alie_d\) is embedded as an affine open subset in \(\Projective (V_\typeA)\) via \(X \mapsto [v + X]\).
We denote the graph of the map \(\alie_d \to \Grc(d,2n)\) by
\[
  \Gc(d,2n) \coloneqq \{[v + X] \times \iota_\typeA ([v + X]) : X \in \alie_d\} \subset \Projective (V_\typeA) \times \Gr(d,2n)
\]
and its closure by \(\Gg(d,2n)\).
Recall that \(V_\typeA = \Complex v \oplus \alie_d\) is an \(\alie_d\)-module where \(X v = X\) for any \(X \in \alie_d\) and the action on the \(\alie_d\) part is trivial, so \(V_\typeA\) is a representation of \(\exp \alie_d\) and we have \(\exp X \cdot v = v + X\) for any \(X \in \alie_d\).
We obtain a description of the graph as the orbit
\[
  \Gc(d,2n)
  = \exp \alie_d \cdot ([v], W_{[d]})
  \subset \Projective (V_\typeA) \times \Gr(d,2n).
\]
There is a natural projection \(\varphi_\typeA : \Gg(d,2n) \twoheadrightarrow \Gr(d,2n)\).

\begin{theorem}[{\cite[Lemma 3.9 and Theorem 3.10]{feigin2024}}] \label{type_A_fibers}
  For \(U \in \Grc(d,2n)\), the fiber \(\varphi_\typeA^{-1}(U)\) is the single point \([v + X] \times U\) with the unique \(X \in \alie_d\) satisfying \(\im ({\pr_{[d]}} + X) = U\).
  For \(U \in \Gr(d,2n) \setminus \Grc(d,2n)\), the fiber \(\varphi_\typeA^{-1}(U)\) is \(\Projective (V_U) \times \{U\}\), where
  \[
    V_U \coloneqq \{X \in \alie_d : \im X \subseteq U, \ \pr_{[d]} U \subseteq \ker X\} \subseteq \alie_d \subset V_\typeA.
  \]
\end{theorem}

\subsection{The degenerate symplectic Grassmannian}
For any \(d \in [n]\) we consider the symplectic Grassmannian \(\SpGr(d,2n)\) of \(d\)-dimensional isotropic subspaces of the \(2n\)-dimensional symplectic vector space \(W\).
It is well-known to embed into \(\Projective(L_{\omega_d})\) as the \(\Sp_{2n}\)-orbit through the highest weight line \([\ell_{\omega_d}]\).
The same subvariety of \(\Projective(L_{\omega_d})\) may also be described as the closure of the \(N_d\)-orbit through the same line, where \(N_d = \exp \nlie_d \subset \Sp_{2n}\).

The PBW degeneration of \(\SpGr(d, 2n)\) is defined analogously, using the PBW degeneration \(L_{\omega_d}^\ab\) of \(L_{\omega_d}\).

Recall the semidirect product \(\Sp_{2n}^\ab \coloneqq N_-^\ab \rtimes B\) from \cite{feigin2014} where \(N_-^\ab \coloneqq \AdditiveGroup^{\dim\nlie_-} = \AdditiveGroup^{\abs{R_+}}\) is an abelian Lie group with Lie algebra \(\nlie_-^\ab\) and \(B\) is the Borel subgroup of \(\Sp_{2n}\) corresponding to the Borel subalgebra \(\blie\).
We may assume that \(N_d^\ab\) is a subgroup of \(N_-^\ab\) since \(\nlie_d^\ab \subset \nlie_-^\ab\).

Fix \(d \in [n]\).
Recall that \(L_{\omega_d}\) is the irreducible \(\Sp_{2n}\)-representation of highest weight \(\omega_d\), which we embed in the irreducible \(\SL_{2n}\)-representation of highest weight \(\omega_{d, \typeA}\), \(L_{\omega_d, \typeA} = \wedgep^d W\).
We also have the associated graded space \(L_{\omega_d}^\ab\) which is an \(\Sp_{2n}^{(d)}\)-representation as we have shown in \Cref{algebra}, as well as a representation of \(\Sp_{2n}^\ab\).

Following \cite[Sections 2.4 and 4.1]{feigin2014}:
\begin{definition}
  The degenerate symplectic Grassmannian is the projective variety
  \[
    \SpGra(d,2n) \coloneqq \closure{\SpGrac(d,2n)}, \quad
    \SpGrac(d,2n) \coloneqq \Sp_{2n}^\ab [\ell_{\omega_d}^\ab] \subseteq \Projective (L_{\omega_d}^\ab).
  \]
\end{definition}
These varieties, and their generalizations for arbitrary dominant integral weights, the degenerate symplectic flag varieties, were studied in \cite{balla2023}.

\begin{lemma} \label{SpGrac_is_orbit_of_Nda}
  \(\SpGrac(d,2n) = N_d^\ab [\ell_{\omega_d}^\ab]\).
\end{lemma}
\begin{proof}
  \(B\) stabilizes \([\ell_{\omega_d}^\ab]\) because it is a connected Lie group whose Lie algebra \(\blie\) acts on \(\ell_{\omega_d}^\ab\) by scaling.
  Combining with the definition \(\Sp_{2n}^\ab = N_-^\ab \rtimes B\), we get \(\SpGrac(d,2n) = N_-^\ab [\ell_{\omega_d}^\ab]\).
  Then, the bijection \(\exp : \nlie_-^\ab \to N_-^\ab\), the decomposition \(\nlie_- = \nlie_d \oplus \nlie'_d\), and the fact that \((\nlie'_d)^\ab\) kills \(\ell_{\omega_d}^\ab\), imply that \(N_-^\ab [\ell_{\omega_d}^\ab] = N_d^\ab [\ell_{\omega_d}^\ab]\).
\end{proof}

\begin{remark} \label{degenerate_acts_on_SpGra}
  The group \(\Sp_{2n}^{(d)} = N_d^\ab \rtimes P_d\) acts on \(\Projective(L_{\omega_d}^\ab)\).
  Similarly to the Borel subgroup \(B\), the parabolic subgroup \(P_d\) stabilizes \([\ell_{\omega_d}^\ab]\), hence
  \[
    \Sp_{2n}^{(d)} [\ell_{\omega_d}^\ab] = N_d^\ab [\ell_{\omega_d}^\ab] = \SpGrac(d,2n).
  \]
  Thus \(\Sp_{2n}^{(d)}\) also acts on the closure \(\SpGra(d,2n)\).
\end{remark}

\begin{lemma} \label{SpGra_embedding}
  There is an embedding \(\SpGra(d,2n) \hookrightarrow \Projective(\wedgep^d W)\) sending \(\exp X^\ab \cdot [\ell_{\omega_d}^\ab]\) to \([\bigwedge_{i = 1}^d (w_i + X w_i)]\) for any \(X \in \nlie_d\).
  In particular, the image of \(\SpGrac(d,2n)\) sits inside the Plücker embedding of \(\Grc(d,2n)\) hence the image of \(\SpGra(d,2n)\) sits inside the Plücker embedding of \(\Gr(d,2n)\).
\end{lemma}
\begin{proof}
  Recall the embedding of vector spaces (\Cref{connection_A_C})
  \[
    \begin{array}{cccccr}
      L_{\omega_d}^\ab      & \hookrightarrow & L_{\omega_d,\typeA}^\ab                                                  & \simeq  & \wedgep^d W                                      \\
      x \ell_{\omega_d}^\ab & \mapsto         & x \ell_{\omega_d,\typeA}^\ab = \varepsilon(x) \ell_{\omega_d,\typeA}^\ab & \mapsto & \varepsilon(x) w_{[d]} & (x \in \Symm(\nlie_d)).
    \end{array}
  \]
  Since the first map is an embedding of \(\nlie_d^\ab\)-modules, it is \(N_d^\ab\)-equivariant, and since the second map is an embedding of \(\alie_d\)-modules, it is \(\exp\alie_d\)-equivariant.
  Then this sequence works as follows for \(X \in \nlie_d\):
  \[
    \exp X^\ab \cdot \ell_{\omega_d}^\ab
    \mapsto \exp X^\ab \cdot \ell_{\omega_d,\typeA}^\ab
    = \exp\varepsilon(X) \cdot \ell_{\omega_d,\typeA}^\ab
    \mapsto \exp \varepsilon(X) \cdot w_{[d]}.
  \]
  Since \(\exp : \sllie_{2n} \to \SL_{2n}\) restricted to \(\alie_d\) is just \(A \mapsto {\id} + A\), the image equals
  \[
    \exp\varepsilon(X) \cdot \bigwedge_{i = 1}^d w_i
    = \bigwedge_{i = 1}^d \exp \varepsilon(X) \cdot w_i
    = \bigwedge_{i = 1}^d (w_i + \varepsilon(X) w_i)
    = \bigwedge_{i = 1}^d (w_i + X w_i),
  \]
  where we also used the fact that \(X w_i = \varepsilon(X) w_i\), since \(X - \varepsilon(X) \in \alie'_d\), for all \(i \in [d]\).

  This induces an embedding of projective varieties
  \[
    \SpGra(d,2n) \subseteq \Projective(L_{\omega_d}^\ab) \hookrightarrow \Projective \left(\wedgep^d W\right),
  \]
  where, for every \(X \in \nlie_d\), the image of \(\exp X^\ab \cdot [\ell_{\omega_d}^\ab] = [\exp X^\ab \cdot \ell_{\omega_d}^\ab]\) is \([\exp \varepsilon(X) \cdot w_{[d]}] = [\bigwedge_{i = 1}^d (w_i + X w_i)]\).
  As we have seen, this is an element of \(\exp(\alie_d) \cdot [w_{[d]}]\) which is the Plücker embedding of \(\Grc(d,2n)\).
\end{proof}

We get the symplectic parallel of the isomorphism of \Cref{iso_varieties_type_A}.
\begin{corollary}
  There is an isomorphism of algebraic varieties
  \[
    \nlie_d \longrightarrow \nlie_d^\ab \longrightarrow N_d^\ab \longrightarrow \SpGrac(d,2n).
  \]
\end{corollary}
\begin{proof}
  The first map is an isomorphism of vector spaces, the second map is the bijective exponential, the third is surjective by \Cref{SpGrac_is_orbit_of_Nda}.
  The composition \(\nlie_d \to \SpGrac(d,2n)\) is injective because its composition with \(\SpGrac(d,2n) \hookrightarrow \Projective(\wedgep^d W)\) gives \(\nlie_d \to \Projective(\wedgep^d W)\), \(X \mapsto [\bigwedge_{i = 1}^d (w_i + X w_i)]\) which is injective.
\end{proof}

\begin{notation}
  With \(d \in [n]\) fixed, write \(W_1 \coloneqq W_{[d]}, W_2 \coloneqq W_{[2n - d] \setminus [d]}, W_3 \coloneqq W_{\mirror{[d]}}\), and \(\pr_1, \pr_2, \pr_3\) for the respective projections from \(W\).
  We will also write \(W_{ij} \coloneqq W_i \oplus W_j\), and \(\pr_{ij} : W \to W_{ij}\) for the projection, where \(i < j \in [3]\).
\end{notation}

\begin{remark}
  \(W_{13} = W_{[d] \cup \mirror{[d]}} = \spn \{w_i, w_{\mirror{i}}\}_{i = 1}^d \subseteq W\) is a symplectic subspace.
\end{remark}

\cite{feigin2014} gives a geometric realization of the degenerate symplectic Grassmannian.
\begin{proposition}[{\cite[Proposition 4.1]{feigin2014}}]
  The image of \(\SpGra(d,2n)\) in \\ \(\Projective(\wedgep^d W)\) is the Plücker embedding of the following subvariety of the classical Grassmannian:
  \[
    \left\{ U \in \Gr(d,2n) : \pr_{13} U \text{ is isotropic} \right\}.
  \]
\end{proposition}

From now on, we will use the above subvariety of \(\Gr(d,2n)\) as the definition of \(\SpGra(d,2n)\), and use the existence of an \(N_d^\ab\)-equivariant embedding
\[ \SpGra(d,2n) \hookrightarrow \Projective(L_{\omega_d}^\ab) \]
given by \(W_{[d]} \mapsto [\ell_{\omega_d}^\ab]\) whose image is the orbit closure of the original definition.
In these terms, \(\SpGrac(d,2n) = N_d^\ab W_{[d]}\) and the isomorphism of algebraic varieties \(\nlie_d \to \SpGrac(d,2n)\) is just \(X \mapsto \exp \varepsilon(X) \cdot W_{[d]} = \im ({\pr_{[d]}} + \varepsilon(X))\).

\begin{lemma} \label{SpGrac_is_intersection}
  \(\SpGrac(d,2n) = \SpGra(d,2n) \cap \Grc(d,2n)\).
\end{lemma}
\begin{proof}
  Follows from the definitions.
\end{proof}

\begin{remark}
  For \(d = n\) we have \(\pr_{13} = \id : W \rightarrow W\) hence
  \[
    \SpGra(n,2n) = \{ U \in \Gr(n,2n) : U \text{ is isotropic}\} = \SpGr(n,2n),
  \]
  which is the Grassmannian of Lagrangian subspaces of \(W\).
\end{remark}

\bigskip

We continue with further discussion of the action of \(\Sp_{2n}^{(d)}\) on \(\SpGra(d,2n)\).

Every \(x \in P_d\) preserves \(W_1\), hence is block-upper triangular with respect to \(W = W_1 \oplus W_{23}\).
We denote by
\[
  \pi(x) \coloneqq {\pr_1} \circ x \circ {\pr_1} + {\pr_{23}} \circ x \circ {\pr_{23}} \in \GL_{2n} = \GL(W)
\]
its block-diagonal part; then \(\pi : P_d \to \GL_{2n}\) is a group homomorphism, and \(\pi(x)\) commutes with \(\pr_1\).

\begin{lemma} \label{im_epsilon}
  \(\im\varepsilon = \{Z \in \alie_d : {\pr_{13}} \circ Z \in \splie_{2n}\}\) where the composition is implicitly composed with the inclusion \(W_{13} \hookrightarrow W\) to obtain an element of \(\gllie_{2n} = \gllie(W)\).
\end{lemma}
\begin{proof}
  Follows from the definition of \(\varepsilon\) and the description of \(\splie_{2n}\) in \Cref{algebra}.
\end{proof}

\begin{lemma} \label{im_epsilon_symmetric}
  Let \(Z \in \alie_d\). Then \(Z \in \im\varepsilon\) if and only if \((Z w, w') = (Z w', w)\) for all \(w, w' \in W_1\).
\end{lemma}
\begin{proof}
  By \Cref{im_epsilon}, \(Z \in \im\varepsilon\) if and only if
  \((\pr_{13} Z w, w') + (w, \pr_{13} Z w') = 0\) for all \(w, w' \in W\).
  Since \(Z\), and hence \(\pr_{13} Z\), kills \(W_{23}\), and \(\pr_{13} Z\) maps \(W_1\) into \(W_3 \perp W_{23}\),
  this holds automatically if \(w \in W_{23}\) or \(w' \in W_{23}\).
  For \(w, w' \in W_1\) we have \(W_2 \perp W_1\), hence \((\pr_{13} Z w, w') = (Z w, w')\)
  and \((w, \pr_{13} Z w') = -(Z w', w)\).
\end{proof}

\begin{lemma} \label{epsilon_equivariant}
  Let \(x \in P_d, Y \in \nlie_d\), and let \(Y' \in \nlie_d\) be such that \(x \cdot Y^\ab = Y'^\ab\).
  Then \(\varepsilon(Y') = \pi(x) \varepsilon(Y) \pi(x)^{-1}\).
\end{lemma}
\begin{proof}
  Recall that \(\pr_{\alie_d}(M) = \pr_{23} M \pr_1\) for \(M \in \sllie_{2n}\), and \(\varepsilon = \restr{\pr_{\alie_d}}{\nlie_d}\).
  By definition \(Y' = \pr_{\nlie_d}(x Y x^{-1})\), so \(x Y x^{-1} - Y' \in \plie_d \subseteq \plie_{d, \typeA} = \ker \pr_{\alie_d}\), hence
  \[
    \varepsilon(Y') = \pr_{23} \, x Y x^{-1} \pr_1.
  \]
  As \(x\) and \(x^{-1}\) preserve \(W_1\), we have \(\pr_{23} x = \pr_{23} x \pr_{23}\) and \(x^{-1} \pr_1 = \pr_1 x^{-1} \pr_1\), so
  \[
    \varepsilon(Y')
    = (\pr_{23} x \pr_{23}) (\pr_{23} Y \pr_1) (\pr_1 x^{-1} \pr_1)
    = \pi(x) \varepsilon(Y) \pi(x)^{-1}.
  \]
\end{proof}

\begin{lemma} \label{explicit_action}
  Let \(g = \exp(Y^\ab) x \in \Sp_{2n}^{(d)}\) with \(Y \in \nlie_d\) and \(x \in P_d\).
  Then \(g \cdot U = ({\id} + \varepsilon(Y)) \pi(x) U\) for all \(U \in \SpGra(d,2n)\).
\end{lemma}
\begin{proof}
  Set \(\rho(g) \coloneqq ({\id} + \varepsilon(Y)) \pi(x) \in \GL_{2n}\).
  Let \(g' = \exp(Y_1^\ab) \, x' \in \Sp_{2n}^{(d)}\), and let \(Y_2 \in \nlie_d\) with \(x \cdot Y_1^\ab = Y_2^\ab\);
  then \(g g' = \exp((Y + Y_2)^\ab) x x'\).
  Since \(\pi\) is a homomorphism, \Cref{epsilon_equivariant} and \(\alie_d \alie_d = 0\) give
  \[
    \rho(g) \rho(g')
    = ({\id} + \varepsilon(Y)) ({\id} + \varepsilon(Y_2)) \pi(x x')
    = ({\id} + \varepsilon(Y + Y_2)) \, \pi(x x')
    = \rho(g g'),
  \]
  so \(\rho : \Sp_{2n}^{(d)} \to \GL_{2n}\) is a group homomorphism.

  We compare the two maps \(\SpGra(d,2n) \to \Gr(d,2n)\) given by \(U \mapsto g \cdot U\) and \(U \mapsto \rho(g) U\).
  They agree for \(g \in N_d^\ab\), since \(\exp(Y^\ab)\) acts on \(\SpGra(d,2n) \subseteq \Gr(d,2n)\) by
  \(\exp \varepsilon(Y) = {\id} + \varepsilon(Y)\) (\Cref{SpGra_embedding}).
  For \(x \in P_d\), both \(x\) and \(\rho(x)\) fix \(W_{[d]}\), as \(P_d\) stabilizes \([\ell_{\omega_d}^\ab]\) and \(\pi(x)\) preserves \(W_1 = W_{[d]}\).

  Let \(h \in N_d^\ab\) and write \(g h = h' x'\) with \(h' \in N_d^\ab\) and \(x' \in P_d\). Then
  \[
    g \cdot (h \cdot W_{[d]})
    = h' \cdot W_{[d]}
    = \rho(h') \rho(x') W_{[d]}
    = \rho(g h) W_{[d]}
    = \rho(g) \, (h \cdot W_{[d]}).
  \]
  Hence \(U \mapsto g \cdot U\) and \(U \mapsto \rho(g) U\) agree on
  \(\SpGrac(d,2n) = N_d^\ab \cdot W_{[d]}\) (\Cref{SpGrac_is_orbit_of_Nda}).
  Both are morphisms \(\SpGra(d,2n) \to \Gr(d,2n)\),
  and \(\SpGrac(d,2n)\) is dense in \(\SpGra(d,2n)\), so they coincide.
\end{proof}

\begin{lemma} \label{orbit_representatives}
  Every \(U \in \SpGra(d,2n)\) lies in the \(\Sp_{2n}^{(d)}\)-orbit of \(W_I\), for some \(I \in \binom{[2n]}{d}\).
\end{lemma}
\begin{proof}
  For \(U \in \SpGra(d,2n)\) set \(U_1 \coloneqq \pr_1 U\), \(K \coloneqq U \cap W_{23}\), \(L \coloneqq U \cap W_2\) and \(P \coloneqq \pr_3 K\).
  By \Cref{explicit_action}, \(\exp(Y^\ab) x\) acts by \(({\id} + \varepsilon(Y)) \pi(x)\); we use this to move \(U\) within its orbit in three steps.

  \emph{Step 1.}
  Let \(s\) be a linear section of \(\restr{\pr_1}{U} : U \twoheadrightarrow U_1\), whose kernel is \(K\), and set \(\phi \coloneqq {\pr_{23}} \circ s\); then \(U = s(U_1) \oplus K\) and \(s = {\id_{U_1}} + \phi\).
  For \(w, w' \in U_1\), isotropy of \(\pr_{13} U\) and of \(W_1, W_3\), together with \(W_2 \perp W_1\), gives \((\phi(w), w') = (\phi(w'), w)\).
  Hence, for a complement \(U'_1\) of \(U_1\) in \(W_1\), there is a symmetric bilinear form \(\beta\) on \(W_1\) with
  \(\beta(w, w') = (\phi(w), w')\) for \(w \in U_1, w' \in W_1\), and \(\beta(U'_1, U'_1) = 0\).
  Define \(Z \in \alie_d\) by \(\restr{Z}{U_1} = -\phi\) and, for \(c \in U'_1\), by \(Z c\) being the element of \(W_3\) such that \((Z c, \cdot) = -\beta(c, \cdot)\) on \(W_1\).
  Then \((Z w, w') = -\beta(w, w')\) on \(W_1\), so \(Z = \varepsilon(Y)\) for some \(Y \in \nlie_d\) by \Cref{im_epsilon_symmetric},
  and \(\exp(Y^\ab) \cdot U = ({\id} + Z) U = U_1 \oplus K\).

  \emph{Step 2.}
  Assume \(U = U_1 \oplus K\).
  Let \(t\) be a linear section of \(\restr{\pr_3}{K} : K \twoheadrightarrow P\), whose kernel is \(L\), and set \(\psi \coloneqq {\pr_2} \circ t\); then \(K = t(P) \oplus L\).
  Choose \(B \in \Hom(W_3, W_2)\) with \(\restr{B}{P} = -\psi\), and define \(\tilde{B} : W_2 \to W_1\) by \((b, \tilde{B} c) = -(B b, c)\) for \(b \in W_3\), \(c \in W_2\).
  The map \(\Xi\) given by \(0\) on \(W_1\), \(\tilde{B}\) on \(W_2\) and \(B\) on \(W_3\) lies in \(\splie_{2n}\) and kills \(W_1\),
  so \(x \coloneqq \exp \Xi \in P_d\); as \(\Xi^2 W \subseteq W_1\), we get \(\pi(x) = {\id} + B \pr_3\), hence \(x \cdot U = U_1 \oplus P \oplus L\).

  \emph{Step 3.}
  Assume \(U = U_1 \oplus P \oplus L\). Since \(\pr_{13} U\) is isotropic, \(P \subseteq W_3 \cap U_1^\perp\).
  Choose a basis \(\{b_i\}_{i=1}^d\) of \(W_3\) and subsets \(J_2 \subseteq J_1 \subseteq [d]\) with
  \(W_3 \cap U_1^\perp = \spn \{b_j\}_{j \in J_1}\) and \(P = \spn \{b_j\}_{j \in J_2}\),
  and let \(\{a_i\}_{i=1}^d\) be the basis of \(W_1\) with \((a_i, b_j) = \delta_{i,j}\); then \(U_1 = \spn \{a_i\}_{i \in [d] \setminus J_1}\).
  By Witt's theorem there are a symplectic basis \(e_1, \dots, e_{n - d}, f_1, \dots, f_{n - d}\) of \(W_2\)
  and subsets \(J_4 \subseteq J_3 \subseteq [n - d]\) with \(L = \spn (\{e_i\}_{i \in J_3} \cup \{f_i\}_{i \in J_4})\).
  The map \(x \in \GL_{2n}\) given by \(a_i \mapsto w_i\), \(b_i \mapsto w_{\mirror{i}}\), \(e_i \mapsto w_{d + i}\), \(f_i \mapsto w_{\mirror{d + i}}\)
  preserves the symplectic form and \(W_1\), \(W_2\), \(W_3\), so \(x \in P_d\), \(\pi(x) = x\), and \(x \cdot U = W_I\), for \(I \coloneqq ([d] \setminus J_1) \sqcup \mirror{J_2} \sqcup (d + J_3) \sqcup \mirror{d + J_4}\).
\end{proof}

\begin{lemma} \label{preimage_transport}
  Let \(U \in \SpGra(d,2n)\) and \(g \in \Sp_{2n}^{(d)}\).
  Then \(g\) maps \(\varepsilon^{-1}(V_U)\) onto \(\varepsilon^{-1}(V_{g \cdot U})\).
\end{lemma}
\begin{proof}
  Recall that \(V_{U'} = \{ X \in \alie_d : \im X \subseteq U', \ \pr_1 U' \subseteq \ker X \}\) for \(U' \in \Gr(d,2n)\).
  Since every \(X \in \alie_d\) has image in \(W_{23}\), the condition \(\im X \subseteq U'\) is equivalent to \(\im X \subseteq U' \cap W_{23}\);
  thus \(V_{U'}\) depends only on \(\pr_1 U'\) and \(U' \cap W_{23}\).

  For \(Z \in \alie_d\), the map \({\id} + Z\) satisfies \({\pr_1} \circ ({\id} + Z) = \pr_1\) and fixes \(W_{23}\) pointwise,
  so \(V_{({\id} + Z) U'} = V_{U'}\).
  For \(x \in P_d\), conjugation by the block-diagonal map \(\pi(x)\) preserves \(\alie_d\), and \(\pi(x)\) commutes with \(\pr_1\),
  so \(V_{\pi(x) U'} = \pi(x) V_{U'} \pi(x)^{-1}\).

  Now write \(g = \exp(Y^\ab) x\) with \(Y \in \nlie_d\) and \(x \in P_d\), let \(Y_1 \in \varepsilon^{-1}(V_U)\),
  and let \(Y_2 \in \nlie_d\) with \(x \cdot Y_1^\ab = Y_2^\ab\).
  By \Cref{epsilon_equivariant,explicit_action},
  \[
    \varepsilon(Y_2) = \pi(x) \varepsilon(Y_1) \pi(x)^{-1} \in V_{\pi(x) U} = V_{({\id} + \varepsilon(Y)) \pi(x) U} = V_{g \cdot U}.
  \]
  We have \(g \cdot Y_1^\ab = Y_2^\ab\), since \(\exp(Y^\ab)\) acts trivially on \(\nlie_d^\ab\).
  Hence \(g\) maps \(\varepsilon^{-1}(V_U)\) into \(\varepsilon^{-1}(V_{g \cdot U})\),
  and applying this to \(g^{-1}\) and \(g \cdot U\) gives the reverse inclusion.
\end{proof}

\bigskip

Recall the Schubert cells decomposition \(\Gr(d,2n) = \bigsqcup_{I \in \binom{[2n]}{d}} C'_I\) based on the ordered basis \(\{w'_i = w_{\sigma(i)}\}_{i = 1}^{2n}\).
We conclude this section by showing that it induces a cellular decomposition on \(\SpGra(d,2n)\).

\begin{notation}
  With \(d\) fixed, define an involution of \([2d]\) by \(i \mapsto \dmirror{i} \coloneqq 2d + 1 - i\).
  If \(I \subseteq [2n]\) we write \(\dmirror{I} \coloneqq \{\dmirror{i} : i \in I \cap [2d]\} \subseteq [2d]\).
\end{notation}

\begin{proposition} \label{admissible_cells}
  For \(I \in \binom{[2n]}{d}\) we have \(C'_I \cap \SpGra(d,2n) \ne \emptyset\) if and only if \(I \cap \dmirror{I} = \emptyset\).
\end{proposition}
See \Cref{appendix} for the \hyperlink{proof_admissible_cells}{proof}.

\begin{definition}
  We say that the index set \(I \in \binom{[2n]}{d}\) is admissible if \(I \cap \dmirror{I} = \emptyset\).
\end{definition}

Let us show that admissible index sets indeed provide affine cells.
\begin{proposition} \label{affineness}
  For admissible \(I \in \binom{[2n]}{d}\), \(C'_I \cap \SpGra(d,2n)\) is isomorphic to an affine space of dimension
  \[
    \underbrace{d (2n - d) + \binom{d + 1}{2} - \sum I}_{\dim C'_I} - \binom{\abs{[d] \cap I}}{2} - \sum_{i \in [d] \cap \dmirror{I}} \abs{[i - 1] \cap I}.
  \]
\end{proposition}
See \Cref{appendix} for the \hyperlink{proof_affineness}{proof}.

To conclude, we obtained a Schubert cell decomposition
\[
  \SpGra(d,2n) = \bigsqcup_{\substack{I \in \binom{[2n]}{d} \\ \text{admissible}}} C'_I \cap \SpGra(d,2n).
\]

\subsection{The birational map and its graph}
Recall the one-dimensional extension \(V = \Complex v \oplus \nlie_d\).
It embeds into \(V_\typeA\) via
\[
  {\id_v} \oplus \varepsilon : V = \Complex v \oplus \nlie_d \hookrightarrow \Complex v \oplus \alie_d = V_\typeA.
\]
We embed \(\nlie_d\) as an affine open subset of \(\Projective (V)\) via \(X \mapsto [v + X]\); note that under \({\id_v} \oplus \varepsilon\), the image of the affine open subset \(\nlie_d\) lies inside the affine open subset \(\alie_d \hookrightarrow \Projective (V_\typeA)\).

Recall the isomorphism of affine varieties \(\nlie_d \rightarrow \SpGrac(d,2n)\), it fits into a commutative diagram
\[
  \begin{tikzcd}
    \nlie_d \arrow[d, hook, "\varepsilon"] \arrow[r] & \SpGrac(d,2n) \arrow[d, hook] \\
    \alie_d \arrow[r] & \Grc(d,2n).
  \end{tikzcd}
\]
As in type \(\typeA\), the isomorphism of affine varieties induces a birational map between their closures \(\iota : \Projective (V) \dashrightarrow \SpGra(d,2n)\) which fits into a commutative diagram
\[
  \begin{tikzcd}
    \Projective (V) \arrow[d, hook, "\Projective ({\id_v} \oplus \varepsilon)"] \arrow[r, dashed, "\iota"] & \SpGra(d,2n) \arrow[d, hook] \\
    \Projective (V_\typeA) \arrow[r, dashed, "\iota_\typeA"] & \Gr(d,2n).
  \end{tikzcd}
\]
For all \(X \in \nlie_d\) we have
\[
  \iota([v + X])
  = \exp X^\ab \cdot W_{[d]}
  = \exp \varepsilon(X) \cdot W_{[d]}
  = \im ({\pr_{[d]}} + \varepsilon(X)).
\]

Define the graph
\[
  \SpGac(d,2n)
  \coloneqq \left\{ [v + X] \times \iota([v + X]) : X \in \nlie_d \right\}
  \subseteq \nlie_d \times \SpGrac(d,2n)
\]
and its closure \(\SpGa(d,2n) \subseteq \Projective(V) \times \SpGra(d,2n)\).
There is a natural projection
\[ \varphi:\SpGa(d,2n) \twoheadrightarrow \SpGra(d,2n). \]
\begin{example} \label{d_1}
  If \(d = 1\) then we fall back to the type \(\typeA\) case, since \(\pr_{13} U\) is at most one-dimensional hence isotropic for any \(U \in \Gr(1,2n)\), and \(\varepsilon(\nlie_1) = \alie_1\).
  Therefore \(\SpGra(1,2n) = \Gr(1,2n) \simeq \Projective^{2n - 1}\) and \(\SpGa(1,2n) = \Gg(1,2n) \simeq \Projective^{2n - 1}\) is embedded diagonally in \(\Projective^{2n - 1} \times \Gr(1,2n)\).
\end{example}

\begin{lemma} \label{degenerate_acts_on_graph_closure}
  The group \(\Sp_{2n}^{(d)}\) acts on \(\Projective(V) \times \SpGra(d,2n)\), stabilizing the subvariety \(\SpGa(d,2n)\),
  and \(\varphi\) is \(\Sp_{2n}^{(d)}\)-equivariant.
  On \(\Projective(V)\), \(\exp(Y^\ab)\) acts by \(v \mapsto v + Y\) and trivially on \(V(1) = \nlie_d^\ab\),
  and \(x \in P_d\) fixes \(v\) and acts on \(V(1)\) by \(Y_1^\ab \mapsto x \cdot Y_1^\ab\).
\end{lemma}
\begin{proof}
  The \(\nlie_d^\ab\)-module \(V \simeq V_1\) is an \(\splie_{2n}^{(d)}\)-module (\Cref{V_M_module_over_degenerate}) with \(\plie_d\) killing \(v\).
  This gives the stated action on \(\Projective(V)\); together with \Cref{degenerate_acts_on_SpGra} we get an action on the product, for which the projection \(\varphi\) is equivariant.
  Since \(\exp(Y^\ab) \cdot [v] = [v + Y]\) and \(\exp(Y^\ab) \cdot W_{[d]} = \iota([v + Y])\), and \(P_d\) fixes \([v] \times W_{[d]}\),
  \begin{align*}
    \SpGac(d,2n)
     & = \left\{ \exp(Y^\ab) \cdot ([v] \times W_{[d]}) : Y \in \nlie_d \right\} \\
     & = N_d^\ab ([v] \times W_{[d]})
    = \Sp_{2n}^{(d)} ([v] \times W_{[d]}).
  \end{align*}
  As \(\Sp_{2n}^{(d)}\) acts by automorphisms, it stabilizes the closure \(\SpGa(d,2n)\) of this orbit.
\end{proof}

Note the embedding
\[
  \bar\varepsilon
  \coloneqq \Projective({\id_v} \oplus \varepsilon) \times \operatorname{inclusion}
  : \Projective(V) \times \SpGra(d,2n) \hookrightarrow \Projective(V_\typeA) \times \Gr(d,2n)
\]
which restricts to an embedding \(\SpGa(d,2n) \hookrightarrow \Gg(d,2n)\), fitting into a commutative diagram
\begin{equation} \label{diagram}
  \begin{tikzcd}
    \SpGa(d,2n) \arrow[d, hook, "\bar\varepsilon"] \arrow[r, two heads, "\varphi"] & \SpGra(d,2n) \arrow[d, hook] \\
    \Gg(d,2n) \arrow[r, two heads, "\varphi_\typeA"] & \Gr(d,2n).
  \end{tikzcd}
\end{equation}
The diagram commutes, because it is obtained by taking the closure of the following commutative diagram:
\[
  \begin{tikzcd}[sep=small]
    \SpGac(d,2n) \arrow[ddd, hook, "\bar\varepsilon"] \arrow[rrr, two heads, "\varphi"] & & & \SpGrac(d,2n) \arrow[ddd, hook] \\
    & {\lbrack v + X \rbrack} \times \iota(\lbrack v + X \rbrack) \arrow[d, mapsto] \arrow[r, mapsto] & \iota(\lbrack v + X \rbrack) \arrow[d, mapsto] \\
    & {\lbrack v + \varepsilon(X) \rbrack} \times \iota(\lbrack v + X \rbrack) \arrow[r, mapsto] & \iota(\lbrack v + X \rbrack) \\
    \Gc(d,2n) \arrow[rrr, two heads, "\varphi_\typeA"] & & & \Grc(d,2n).
  \end{tikzcd}
\]

\subsection{The fibers}
In this section we give an explicit description of \(\SpGa(d,2n)\) using its projection \(\varphi\) onto \(\SpGra(d,2n)\), by using the results in type \(\typeA\) (\Cref{type_A_fibers}).

\begin{theorem} \label{type_C_fibers}
  For \(U \in \SpGrac(d,2n)\), the fiber \(\varphi^{-1}(U)\) is the single point \([v + X] \times U\) with the unique \(X \in \nlie_d\) satisfying \(\im ({\pr_{[d]}} + \varepsilon(X)) = U\).
  For \(U \in \SpGra(d,2n) \setminus \SpGrac(d,2n)\), the fiber \(\varphi^{-1}(U)\) is \(\Projective (\varepsilon^{-1}( V_U)) \times \{U\}\), where
  \[
    V_U = \left\{ X \in \alie_d : \im X \subseteq U, \ \pr_{[d]} U \subseteq \ker X \right\} \subseteq \alie_d \subset V_\typeA
  \]
  as defined in \Cref{type_A_fibers}.
  Since \(\varepsilon : \nlie_d \hookrightarrow \alie_d\) is linear, \(\varepsilon^{-1}(V_U)\) is a vector subspace hence \(\Projective (\varepsilon^{-1}(V_U))\) is a projective space.
\end{theorem}

\begin{remark}
  Let \(I \in \binom{[2n]}{d}\) with \(W_I \in \SpGra(d,2n)\).
  Since \(\pr_{[d]} W_I = W_{[d] \cap I}\) and \(W_I \cap W_{[2n] \setminus [d]} = W_{I \setminus [d]}\), the space \(V_{W_I}\) consists of the \(Z \in \alie_d\)
  supported on rows \(I \setminus [d]\) and columns \([d] \setminus I\).
  There are no \(i \in [d]\) with \(i, \mirror{i} \in I\) (since \(W_I \in \SpGra(d,2n)\)), so \([d] \cap \mirror{I} \subseteq [d] \setminus I\); moreover \(\mirror{[d]} \cap I \subseteq I \setminus [d]\),
  and \(i \mapsto \mirror{i}\) is a bijection \([d] \cap \mirror{I} \to \mirror{[d]} \cap I\). Hence
  \begin{equation} \label{coordinate_decomposition}
    [d] \setminus I = ([d] \cap \mirror{I}) \sqcup ([d] \setminus (I \cup \mirror{I})), \quad
    I \setminus [d] = (\mirror{[d]} \cap I) \sqcup (I \setminus ([d] \cup \mirror{[d]})),
  \end{equation}
  where the second parts have the same number of elements.
\end{remark}

\begin{lemma} \label{coordinate_fiber_inclusion}
  Let \(I \in \binom{[2n]}{d} \setminus \{[d]\}\) such that \(U \coloneqq W_I \in \SpGra(d,2n)\).
  Then \(\Projective(\varepsilon^{-1}(V_U)) \times \{U\} \subseteq \SpGa(d,2n)\).
\end{lemma}
\begin{proof}
  Since \(\SpGa(d,2n)\) is closed, it suffices to show that it contains a dense subset of \(\Projective(\varepsilon^{-1}(V_U)) \times \{U\}\).

  Since \(\pr_{[d]} U = W_{[d] \cap I}\), for every \(X \in \varepsilon^{-1}(V_U)\), \(\varepsilon(X)\) kills \(W_{[d] \cap I}\) and maps \(W_{[d] \setminus I}\) to \(W_{I \setminus [d]}\); both of the latter spaces have the same dimension.
  Let \(S\) be the subset of \(\varepsilon^{-1}(V_U)\) consisting of \(X\) such that \(\restr{\varepsilon(X)}{W_{[d] \setminus I}} : W_{[d] \setminus I} \to W_{I \setminus [d]}\) is an isomorphism.

  By \eqref{coordinate_decomposition}, we may fix a bijection \(\beta : [d] \setminus (I \cup \mirror{I}) \to I \setminus ([d] \cup \mirror{[d]})\).
  The matrix \(M \coloneqq \sum_{i \in [d] \cap \mirror{I}} E_{\mirror{i}, i} + \sum_{i \in [d] \setminus (I \cup \mirror{I})} E_{\beta(i), i}\)
  then maps \(W_{[d] \setminus I}\) isomorphically onto \(W_{I \setminus [d]}\), lies in \(V_{W_I}\),
  and has persymmetric lower-left \(d \times d\) block, so \(M \in \im\varepsilon\) by \Cref{nlie_d}.

  Thus, \(\Projective(S)\) is nonempty, since \(S\) contains \(\varepsilon^{-1}(M)\), which is nonzero because \(I \ne [d]\).
  Moreover, \(\Projective(S)\) is open in \(\Projective(\varepsilon^{-1}(V_U))\), as it is given in \(\Projective(\varepsilon^{-1}(V_U))\) by a certain determinant being nonzero.
  Consequently, \(\Projective(S)\) is dense in \(\Projective(\varepsilon^{-1}(V_U))\).
  We show that \(\Projective(S) \times \{U\} \subseteq \SpGa(d,2n)\) to finish the proof.

  Indeed, let \(X \in S\).
  Then for all \(t \in \Complex\), the point \([v + t X] \times \im ({\pr_{[d]}} + \varepsilon(t X))\) belongs to the graph \(\SpGac(d,2n)\).
  Note that
  \begin{align*}
    \im ({\pr_{[d]}} + \varepsilon(t X))
     & = W_{[d] \cap I} \oplus \spn \{w_i + t \varepsilon(X) w_i\}_{i \in [d] \setminus I}                    \\
     & \xrightarrow[t \to \infty]{} W_{[d] \cap I} \oplus \spn \{\varepsilon(X) w_i\}_{i \in [d] \setminus I}
    = W_{[d] \cap I} \oplus \im \varepsilon(X)
    = W_I,
  \end{align*}
  so the point above tends to \([X] \times U\) as \(t \to \infty\).
  Thus, \([X] \times U \in \SpGa(d,2n)\).
\end{proof}

\begin{lemma} \label{fiber_inclusion}
  Let \(U \in \SpGra(d,2n) \setminus \SpGrac(d,2n)\).
  Then \(\Projective(\varepsilon^{-1}(V_U)) \times \{U\} \subseteq \SpGa(d,2n)\).
\end{lemma}
\begin{proof}
  By \Cref{orbit_representatives}, \(U = g \cdot W_I\) for some \(g \in \Sp_{2n}^{(d)}\) and \(I \in \binom{[2n]}{d}\).
  Since \(\SpGra(d,2n)\) is \(\Sp_{2n}^{(d)}\)-stable and \(\SpGrac(d,2n) = \Sp_{2n}^{(d)} \cdot W_{[d]}\) is a single orbit (\Cref{degenerate_acts_on_SpGra}),
  we have \(W_I \in \SpGra(d,2n) \setminus \SpGrac(d,2n)\), in particular \(I \ne [d]\).
  By \Cref{coordinate_fiber_inclusion}, \(\Projective(\varepsilon^{-1}(V_{W_I})) \times \{W_I\} \subseteq \SpGa(d,2n)\).
  Applying \(g\), \Cref{preimage_transport} and the \(\Sp_{2n}^{(d)}\)-stability of \(\SpGa(d,2n)\) (\Cref{degenerate_acts_on_graph_closure}) give the claim.
\end{proof}

\begin{proof}[Proof of \Cref{type_C_fibers}]
  Let \(U \in \SpGra(d,2n)\).
  By the commutative diagram \eqref{diagram},
  \[
    \varphi^{-1}(U) = (\restr{\bar\varepsilon}{\SpGa})^{-1} \circ \varphi_\typeA^{-1}(U).
  \]
  Suppose \(U \in \SpGrac(d,2n)\).
  Then in particular, \(U \in \Grc(d,2n)\), so by \Cref{type_A_fibers}, \(\varphi_\typeA^{-1}(U)\) is a single point, and since \(\bar\varepsilon\) is injective, \(\varphi^{-1}(U)\) is also a singleton.
  But \(U \in \SpGrac(d,2n)\) means that there is \(X \in \nlie_d\) such that \(U = \iota([v + X]) = \im ({\pr_{[d]}} + \varepsilon(X))\) hence \(\varphi^{-1}(U) = \{[v + X] \times U\}\).

  Suppose now \(U \notin \SpGrac(d,2n)\).
  Since \[
    \SpGrac(d,2n) = \SpGra(d,2n) \cap \Grc(d,2n)
  \]
  (\Cref{SpGrac_is_intersection}), this means that \(U \in \Gr(d,2n) \setminus \Grc(d,2n)\).
  By \Cref{type_A_fibers}, \(\varphi_\typeA^{-1}(U) = \Projective(V_U) \times \{U\}\).
  We get
  \[
    \varphi^{-1}(U)
    = (\restr{\bar\varepsilon}{\SpGa})^{-1} (\Projective(V_U) \times \{U\})
    = \SpGa(d, 2n) \cap (\Projective(\varepsilon^{-1}(V_U)) \times \{U\}).
  \]
  By \Cref{fiber_inclusion}, this is \(\Projective(\varepsilon^{-1}(V_U)) \times \{U\}\).
\end{proof}

We wish to use this result to compute the dimension of fibers \(\varphi^{-1}(U)\) for all \(U \in \SpGra(d,2n)\).
If \(U \in \SpGrac(d,2n)\), then the fiber is a singleton hence zero-dimensional.
Otherwise, \(U \in \SpGra(d,2n) \setminus \SpGrac(d,2n)\) so \(\varphi^{-1}(U)\) is a projective space of dimension \(\dim \varepsilon^{-1}(V_U) - 1\).
It remains to find the dimension of the subspace \(\varepsilon^{-1}(V_U) \subseteq \nlie_d\).

\begin{definition}
  For \(k, l \in \Integerge\), define subsets \(\SpGra(d,2n)_{k,l}\) by
  \[
    \left\{ U \in \SpGra(d,2n) : \dim (W_{[2n] \setminus [d]} \cap U) = k, \; \dim (W_{[2n - d] \setminus [d]} \cap U) = l \right\}
  \]
  and
  \[ \SpGra(d,2n)_k \coloneqq \left\{ U \in \SpGra(d,2n) : \dim (W_{[2n] \setminus [d]} \cap U) = k \right\}. \]
\end{definition}

\begin{remark}
  Recall the Schubert decomposition of \(\SpGra(d,2n)\) into cells \(C'_I \cap \SpGra(d,2n)\) for admissible \(I \in \binom{[2n]}{d}\).
  Then the defined subsets are disjoint unions of such cells.
  We have \(\SpGra(d,2n)_{k,l} = \emptyset\) unless \(0 \le k \le d\) and \(0 \le l \le \min \{k, 2(n - d)\}\), so
  \[
    \SpGra(d,2n) = \bigsqcup_{k = 0}^d \bigsqcup_{l = 0}^{\min \{k, 2(n - d)\}} \SpGra(d,2n)_{k,l} = \bigsqcup_{k = 0}^d \SpGra(d,2n)_k
  \]
  are stratifications of \(\SpGra(d,2n)\).
  Note that in the Lagrangian case \(d = n\), \(\SpGra(d,2n)_{k,l} \ne \emptyset\) only if \(l = 0\).
  Also, \(\SpGra(d,2n)_{0,0} = \SpGra(d,2n)_{0}\) is the open cell \(\SpGrac(d,2n)\).
\end{remark}

\begin{lemma} \label{strata_stable}
  Each stratum \(\SpGra(d,2n)_{k,l}\) is \(\Sp_{2n}^{(d)}\)-stable.
\end{lemma}
\begin{proof}
  We show that for \(U \in \SpGra(d,2n)\) and \(g \in \Sp_{2n}^{(d)}\) we have
  \(\dim (W_{[2n] \setminus [d]} \cap (g \cdot U)) = \dim (W_{[2n] \setminus [d]} \cap U)\) and \(\dim (W_{[2n - d] \setminus [d]} \cap (g \cdot U)) = \dim (W_{[2n - d] \setminus [d]} \cap U)\).

  Write \(g = \exp(Y^\ab) x\) with \(Y \in \nlie_d\) and \(x \in P_d\); by \Cref{explicit_action}, \(g\) acts by \(({\id} + \varepsilon(Y)) \pi(x)\).
  It suffices to show that both factors preserve the subspaces \(W_{23} = W_{[2n] \setminus [d]}\) and \(W_2 = W_{[2n - d] \setminus [d]}\).

  Indeed, \(\varepsilon(Y) \in \alie_d\) kills \(W_{23}\) hence the map \({\id} + \varepsilon(Y)\) fixes \(W_{23}\) pointwise, and so also \(W_2\).
  The block-diagonal map \(\pi(x)\) preserves \(W_{23}\).
  Moreover, \(x\) (acting as an element of \(P_d \subset \Sp_{2n}\)) preserves \(W_1\), hence also \(W_1^\perp = W_{12}\), so \(\pi(x) W_2 = \pr_{23} x W_2 \subseteq \pr_{23} W_{12} = W_2\).
\end{proof}

\begin{lemma} \label{coordinate_preimage_dimension}
  Let \(I \in \binom{[2n]}{d}\) and \(k, l\) such that \(W_I \in \SpGra(d,2n)_{k,l}\).
  Then
  \[ \dim \varepsilon^{-1}(V_{W_I}) = kl + \binom{k - l + 1}{2}. \]
\end{lemma}
\begin{proof}
  As \(\varepsilon\) is a linear embedding, we count \(\dim \varepsilon^{-1}(V_{W_I}) = \dim(V_{W_I} \cap \im\varepsilon)\) using \Cref{nlie_d} and \eqref{coordinate_decomposition}.
  Note that \(k = \abs{I \setminus [d]}\), \(l = \abs{I \setminus ([d] \cup \mirror{[d]})}\), and \(\abs{[d] \cap \mirror{I}} = \abs{\mirror{[d]} \cap I} = k - l\).

  For a matrix belonging to \(V_{W_I} \cap \im\varepsilon\), the entries in rows \(I \setminus ([d] \cup \mirror{[d]}) \subseteq [2n - d] \setminus [d]\) are free, giving \(kl\).
  In rows \(\mirror{[d]} \cap I\), persymmetry relates the entries \((\mirror{j}, i)\) and \((\mirror{i}, j)\);
  for \(i \in [d] \setminus (I \cup \mirror{I})\) the latter vanishes since \(\mirror{i} \notin I\),
  so only a persymmetric \((\mirror{[d]} \cap I) \times ([d] \cap \mirror{I})\) block remains, giving \(\binom{k - l + 1}{2}\).
\end{proof}

\begin{corollary} \label{preimage_dimension}
  If \(U \in \SpGra(d,2n)_{k,l}\), then \(\dim \varepsilon^{-1}(V_U) = kl + \binom{k - l + 1}{2}\).
\end{corollary}
\begin{proof}
  By \Cref{orbit_representatives}, \(U = g \cdot W_I\) for some \(g \in \Sp_{2n}^{(d)}\) and \(I \in \binom{[2n]}{d}\),
  and \(W_I \in \SpGra(d,2n)_{k,l}\) by \Cref{strata_stable}.
  By \Cref{preimage_transport}, the linear automorphism of \(V\) given by \(g\) maps \(\varepsilon^{-1}(V_{W_I})\) onto \(\varepsilon^{-1}(V_U)\),
  so \(\dim \varepsilon^{-1}(V_U) = \dim \varepsilon^{-1}(V_{W_I}) = kl + \binom{k - l + 1}{2}\) by \Cref{coordinate_preimage_dimension}.
\end{proof}

The summary of the discussion above is
\begin{theorem} \label{fiber_dim}
  If \(0 \le k \le d\), \(0 \le l \le \min\{k, 2(n - d)\}\), and \(U \in \SpGra(d,2n)_{k,l}\), then
  \[ \dim\varphi^{-1}(U) = kl + \binom{k - l + 1}{2} - 1 = \binom{k + 1}{2} + \binom{l}{2} - 1. \]
\end{theorem}

\begin{corollary} \label{phi_injective}
  The projection \(\varphi\) is injective over \(\SpGra(d,2n)_0 \sqcup \SpGra(d,2n)_1\).
\end{corollary}
\begin{proof}
  The first is the open cell, over which the fibers are always single points, and the second has fibers which are zero-dimensional projective spaces.
\end{proof}

\begin{example}[\(d = 1\)]
  We have already seen (\Cref{d_1}) that \(\SpGa(1,2n)\) is embedded diagonally in \(\Projective^{2n - 1} \times \Gr(1,2n)\).
  This fits with the general result, since
  \[ \SpGra(1,2n) = \SpGra(1,2n)_{0,0} \sqcup \SpGra(1,2n)_{1,0} \sqcup \SpGra(1,2n)_{1,1} \]
  and \Cref{phi_injective} shows that the fibers over these strata are single points.
\end{example}
\begin{example}[\(d = 2, 2n = 4\)]
  We have
  \[ \SpGra(2,4) = \SpGra(2,4)_0 \sqcup \SpGra(2,4)_1 \sqcup \SpGra(2,4)_{2}. \]
  \Cref{phi_injective} shows that the fibers over the \(0, 1\)-strata are single points.
  The \(2\)-stratum is the single point \(W_{\{3, 4\}}\), and the fiber over it is \(\Projective^2\).
\end{example}
\begin{example}[\(d = 2, 2n \ge 6\)]
  We have \(\SpGra(2,2n) = \bigsqcup_{k = 0}^2 \SpGra(2,2n)_k\).
  \Cref{phi_injective} shows that the fibers over the \(0, 1\)-strata are single points.
  The remainder is
  \[ \SpGra(2,2n)_2 = \SpGra(2,2n)_{2,0} \sqcup \SpGra(2,2n)_{2,1} \sqcup \SpGra(2,2n)_{2,2}, \]
  with the fibers over the strata being \(\Projective^2, \Projective^2, \Projective^{3}\), respectively.
\end{example}
\begin{example}[\(d = 3, 2n = 6\)]
  We have
  \[ \SpGra(3,6) = \SpGra(3,6)_0 \sqcup \SpGra(3,6)_1 \sqcup \SpGra(3,6)_2 \sqcup \SpGra(3,6)_{3}. \]
  \Cref{phi_injective} shows that the fibers over the \(0, 1\)-strata are single points.
  The \(2\)-stratum has \(\Projective^2 \) for fibers and the \(3\)-stratum, \(\Projective^{5}\).
\end{example}

\begin{lemma} \label{stratum_dim}
  Let \(0 \le k \le d\) and \(0 \le l \le \min\{k, 2(n - d)\}\). Then
  \[ \dim \SpGra(d,2n)_{k,l} = d(2n - d) - \binom{d}{2} - \binom{k + 1}{2} - l^2. \]
\end{lemma}
See \Cref{appendix} for the \hyperlink{proof_stratum_dim}{proof}.

\begin{remark}
  Note that \(d (2n - d) - \binom{d}{2} = \dim \SpGra(d,2n)\), so for \(k = l = 0\) we recover the dimension of the open cell \(\SpGra(d,2n)_{0,0} = \SpGrac(d,2n)\).
\end{remark}

\begin{corollary}
  If \(0 \le k \le d\) and \(0 \le l \le \min\{k, 2(n - d)\}\), then
  \[ \dim \varphi^{-1}(\SpGra(d,2n)_{k,l}) = \dim \SpGra(d,2n) - \binom{l + 1}{2} - 1. \]
\end{corollary}
\begin{proof}
  Combine the fiber dimension theorem for the projection \(\varphi\), \Cref{fiber_dim}, and \Cref{stratum_dim}.
\end{proof}

\begin{corollary}
  If \(k \in [d]\) then
  \[
    \dim \varphi^{-1}(\SpGra(d,2n)_k) = \dim\SpGra(d,2n) - 1.
  \]
\end{corollary}
\begin{proof}
  \(\varphi^{-1}(\SpGra(d,2n)_k)\) is a disjoint union of \(\varphi^{-1}(\SpGra(d,2n)_{k,l})\), hence its dimension is the maximum over \(\dim \varphi^{-1}(\SpGra(d,2n)_{k,l})\), which is clearly achieved at \(l = 0\) with \(\dim \varphi^{-1}(\SpGra(d,2n)_{k,0}) = \dim \SpGra(d,2n) - 1\).
\end{proof}

\subsection{The bihomogeneous coordinate ring}
In this section we describe the bihomogeneous coordinate ring of \(\SpGa(d,2n) \hookrightarrow \Projective(L_{\omega_d}^\ab) \times \Projective(V)\).
We adapt the argument from the first section of \cite{feigin2017} to the case of two cyclic modules and orbit closure in the product of their projectivizations.

We begin with a short recollection of linear algebra and algebro-geometric results.
For a finite-dimensional complex vector space \(U\) and \(k \in \Integerge\), we identify the symmetric power \(\Symm^k U\) with the subspace of symmetric tensors in \(U^{\otimes k}\).
Every symmetric tensor is a linear combination of pure tensor powers, hence \(\Symm^k U = \spn \{u^{\otimes k} : u \in U\} = \spn (\GL(U) u_0^{\otimes k})\) for any \(u_0 \in U \setminus \{0\}\).
If in addition \(U\) is cyclic for a connected complex algebraic group \(N\) with cyclic vector \(u_0 \in U\), i.e., \(U = \spn (N u_0)\), then
\[
  U^{\odot k}
  = \spn (Nu_0^{\otimes k})
  \subseteq \spn (\GL(U) u_0^{\otimes k})
  = \Symm^k U.
\]
There is a natural \(\GL(U)\)-equivariant (nonlinear) embedding \(\psi : U \hookrightarrow \Symm^k U\) given by \(u \mapsto u^{\otimes k}\).
It induces a \(\GL(U)\)-equivariant embedding \(\bar\psi : \Projective(U) \hookrightarrow \Projective(\Symm^k U)\) given by \([u] \mapsto [u^{\otimes k}]\), which in turn induces an isomorphism between homogeneous parts of the homogeneous coordinate rings
\[ \Complex[\bar\psi(\Projective(U))]_1 \simeq \Complex[\Projective(U)]_k. \]
But the Veronese variety \(\bar\psi(\Projective(U)) \subseteq \Projective(\Symm^k U)\) is not contained in any linear projective subspace, hence on the left we have \(\Complex[\Projective(\Symm^k U)]_1\):
\[ (\Symm^k U)^* = \Complex[\Projective(\Symm^k U)]_1 \simeq \Complex[\Projective(U)]_k = \Symm^k U^*. \]
The image of \(f \in \Complex[\Projective(\Symm^k U)]_1\) under this isomorphism is the element of \(\Complex[\Projective(U)]_k\), i.e., the degree-\(k\) form on \(U\), given by \(u \mapsto f(u^{\otimes k})\).

Applying this to the situation of the two cyclic modules \(V, L_{\omega_d}^\ab\) over \(N_d^\ab\), we get an \(N_d^\ab\)-equivariant embedding
\[
  \tau : \Projective(L_{\omega_d}^\ab) \times \Projective(V) \hookrightarrow \Projective(\Symm^m L_{\omega_d}^\ab) \times \Projective(\Symm^M V)
\]
inducing an isomorphism between the bihomogeneous parts
\begin{multline*}
  \Complex[\Projective(\Symm^m L_{\omega_d}^\ab) \times \Projective(\Symm^M V)]_{1,1}
  = (\Symm^m L_{\omega_d}^\ab)^* \otimes (\Symm^M V)^* \\
  \overset{\tau^*}\simeq \Symm^m (L_{\omega_d}^\ab)^* \otimes \Symm^M V^*
  = \Complex[\Projective(L_{\omega_d}^\ab) \times \Projective(V)]_{m,M},
\end{multline*}
sending the simple tensor \(f \otimes g\) in the top row (bilinear forms on \(\Symm^m L_{\omega_d}^\ab \times \Symm^M V\)) to \(\tilde{f} \otimes \tilde{g}\) in the bottom row, where \(\tilde{f}(x) \coloneqq f(x^{\otimes m})\) and \(\tilde{g}(y) \coloneqq g(y^{\otimes M})\) for all \(x \in L_{\omega_d}^\ab, y \in V\).

\begin{definition}
  For each \(m, M \in \Integerge\) define \(\mathcal{X}_{m,M}\) to be the orbit closure
  \[
    \closure{N_d^\ab\left( \left[ (\ell_{\omega_d}^\ab)^{\otimes m} \right] \times \left[ v^{\otimes M} \right] \right)}
    \subseteq \Projective\left((L_{\omega_d}^\ab)^{\odot m} \right) \times \Projective\left(V^{\odot M}\right)
    \subseteq \Projective\left(\Symm^m L_{\omega_d}^\ab\right) \times \Projective\left(\Symm^M V\right).
  \]
\end{definition}
\begin{remark}
  \(\mathcal{X}_{m,M} = \tau(\mathcal{X}_{1,1})\) because \(\tau\) is an \(N_d^\ab\)-equivariant \emph{closed} embedding.
\end{remark}

\begin{lemma}
  \(\mathcal{X}_{1,1}\) is the image of the embedding
  \[
    \SpGa(d,2n) \hookrightarrow \Projective(V) \times \Projective(L_{\omega_d}^\ab) \simeq \Projective(L_{\omega_d}^\ab) \times \Projective(V).
  \]
\end{lemma}
\begin{proof}
  From \Cref{degenerate_acts_on_graph_closure} we know that \(\SpGac(d,2n) = N_d^\ab ([v] \times W_{[d]}) \subseteq \Projective(V) \times \SpGra(d,2n)\).
  \([v] \times W_{[d]}\) is mapped under \(\Projective(V) \times \SpGra(d,2n) \hookrightarrow \Projective(V) \times \Projective(L_{\omega_d}^\ab)\) to \([v] \times [\ell_{\omega_d}^\ab]\) hence \(\SpGac(d,2n)\) is mapped to \(N_d^\ab ([v] \times [\ell_{\omega_d}^\ab])\).
  Taking closures completes the proof.
\end{proof}

Thus, we are looking for the bihomogeneous coordinate ring of \(\mathcal{X}_{1,1} \subseteq \Projective(L_{\omega_d}^\ab) \times \Projective(V)\):
\[
  \Complex[\mathcal{X}_{1,1}]
  = \bigoplus_{m = 0}^\infty \bigoplus_{M = 0}^\infty \Complex[\mathcal{X}_{1,1}]_{m,M}.
\]

\begin{proposition}
  The bihomogeneous part \(\Complex[\mathcal{X}_{1,1}]_{m,M}\) is isomorphic to \(L_{m,M}^*\) as \(\splie_{2n}^{(d)}\)-modules.
\end{proposition}
\begin{proof}
  We have a commutative diagram of vector spaces
  \[
    \begin{tikzcd}
      \Complex\lbrack\Projective(\Symm^m L_{\omega_d}^\ab) \times \Projective(\Symm^M V)\rbrack_{1,1} \arrow[d, two heads, "\mathrm{restriction}"] \arrow[r, "\tau^*"] & \Complex\lbrack\Projective(L_{\omega_d}^\ab) \times \Projective(V)\rbrack_{m,M} \arrow[d, two heads, "\mathrm{restriction}"] \\
      \Complex\lbrack\mathcal{X}_{m,M}\rbrack_{1,1} \arrow[r, "(\restr\tau{\mathcal{X}_{1,1}})^*"] & \Complex\lbrack\mathcal{X}_{1,1}\rbrack_{m,M}
    \end{tikzcd}
  \]
  with rows the isomorphisms induced by \(\tau\).
  In particular, we have \(\Complex[\mathcal{X}_{1,1}]_{m,M} \simeq \Complex[\mathcal{X}_{m,M}]_{1,1}\), so let us understand the latter by focusing on the left restriction.

  A bilinear form \(F \in \Complex[\Projective(\Symm^m L_{\omega_d}^\ab) \times \Projective(\Symm^M V)]_{1,1} = (\Symm^m L_{\omega_d}^\ab)^* \otimes (\Symm^M V)^*\) vanishes on \(\mathcal{X}_{m,M}\) if and only if the image of \(F\) in \(\Complex[\Projective(\Symm^m L_{\omega_d}^\ab \otimes \Symm^M V)]_1 = (\Symm^m L_{\omega_d}^\ab \otimes \Symm^M V)^*\) vanishes on the image of \(\mathcal{X}_{m,M}\) under the Segre embedding
  \[
    \sigma : \Projective(\Symm^m L_{\omega_d}^\ab) \times \Projective(\Symm^M V) \hookrightarrow \Projective(\Symm^m L_{\omega_d}^\ab \otimes \Symm^M V).
  \]
  \(\sigma\) is closed and \(N_d^\ab\)-equivariant therefore
  \begin{align*}
    \sigma(\mathcal{X}_{m,M})
     & = \sigma \left(\closure{N_d^\ab\left( \left[ (\ell_{\omega_d}^\ab)^{\otimes m} \right] \times \left[ v^{\otimes M} \right] \right)}\right)
    = \closure{\sigma \left( N_d^\ab\left( \left[ (\ell_{\omega_d}^\ab)^{\otimes m} \right] \times \left[ v^{\otimes M} \right] \right) \right)}     \\
     & = \closure{N_d^\ab \left( \sigma \left( \left[ (\ell_{\omega_d}^\ab)^{\otimes m} \right] \times \left[ v^{\otimes M} \right] \right) \right)}
    = \closure{N_d^\ab \left( \left[ (\ell_{\omega_d}^\ab)^{\otimes m} \otimes v^{\otimes M} \right] \right)}
    = \closure{N_d^\ab \left[ \ell'_{m,M} \right]}                                                                                                   \\
     & \subseteq \Projective(L'_{m,M})
    = \Projective\left(\left( L_{\omega_d}^\ab \right)^{\odot m} \odot V^{\odot M}\right)
    \subseteq \Projective\left(\Symm^m L_{\omega_d}^\ab \otimes \Symm^M V\right).
  \end{align*}
  A linear form on \(\Symm^m L_{\omega_d}^\ab \otimes \Symm^M V\) vanishes on \(\sigma(\mathcal{X}_{m,M})\) if and only if it vanishes on its affine cone, if and only if it vanishes on the affine cone's span.
  Now,
  \[
    \spn\operatorname{cone}(\sigma(\mathcal{X}_{m,M}))
    = \spn\operatorname{cone}(\closure{N_d^\ab\left[ \ell'_{m,M} \right]})
    = \spn\left(N_d^\ab \ell'_{m,M} \right)
    = L'_{m,M}.
  \]
  Thus, the image \(\Complex[\mathcal{X}_{m,M}]_{1,1}\) of the left restriction is isomorphic to the quotient of \((\Symm^m L_{\omega_d}^\ab \otimes \Symm^M V)^*\) by the subspace of linear forms vanishing on \(L'_{m,M}\); but this quotient is naturally isomorphic to \((L'_{m,M})^* \simeq L_{m,M}^*\), completing the proof.
\end{proof}

\begin{corollary} \label{embedding_into_L_m_M}
  For \(m, M \in \Integergt\), \(\SpGa(d,2n)\) is isomorphic to the orbit closure \(\closure{N_d^\ab [\ell_{m,M}]} \subseteq \Projective(L_{m,M})\).
\end{corollary}
\begin{proof}
  For \(m, M > 0\), \(\tau\) and the Segre embedding \(\sigma\) are closed \(N_d^\ab\)-equivariant embeddings,
  and the proof above shows \(\sigma(\tau(\mathcal{X}_{1,1})) = \closure{N_d^\ab [\ell'_{m,M}]} \subseteq \Projective(L'_{m,M})\).
  Conclude with \(\mathcal{X}_{1,1} \simeq \SpGa(d,2n)\) and \(L'_{m,M} \simeq L_{m,M}\) (\Cref{module_isomorphism}).
\end{proof}

\appendix
\crefalias{section}{appendix}

\section{Proofs} \label{appendix}
\begin{proof}[\hypertarget{proof_z_f_s}{Proof of}~\Cref{z_f_s}]
  Rescaling the \(\splie_{2n}\) root vectors multiplies the constant \(c\) by a nonzero scalar and does not change the \(\spn\) in the statement, so it is independent of the normalization; we may therefore choose a normalization of the root vectors so that all structure constants appearing below are positive, which lets us avoid tracking signs.
  Explicitly, we choose
  \begin{align*}
     & e_{i,j} \coloneqq E_{\mirror{j + 1}, \mirror{i}} - E_{i, j + 1},   &  &
    f_{i,j} \coloneqq E_{j + 1, i} - E_{\mirror{i}, \mirror{j + 1}}
     & (1 \le i \le j < n),                                                    \\
     & e_{i, \mirror{j}} \coloneqq E_{i, \mirror{j}} + E_{j, \mirror{i}}, &  &
    f_{i, \mirror{j}} \coloneqq E_{\mirror{j}, i} + E_{\mirror{i}, j}
     & (1 \le i < j \le n),                                                    \\
     & e_{i, \mirror{i}} \coloneqq E_{i, \mirror{i}},                     &  &
    f_{i, \mirror{i}} \coloneqq E_{\mirror{i}, i}
     & (1 \le i \le n).
  \end{align*}

  Write \(i \coloneqq i(\vect{s}), i' \coloneqq i'(\vect{s}), x \coloneqq x(\vect{s}), y \coloneqq y(\vect{s}), z \coloneqq z(\vect{s})\).

  Recall that the action of \(\Univ(\nlie_+)\) on \(\Symm(\nlie_d)\) is given by the sum of all the ways to distribute the operators among the factors, with the action of a single operator on a single factor being just the adjoint action of \(\plie_d\) on \(\nlie_d^\ab\).
  In our context, any distribution applying at least three operators to the same factor produces zero, since \(e_{i,j} e_{i, k } e_{i,l} \cdot f_{i, \mirror{i}} = 0\) for any choice of \(j, k, l \in \Columns_i\).
  Therefore the only distributions to consider are those applying at most two operators to each factor.

  \(f_{i, \mirror{i}}\) is a vector of the root \(-\alpha_{\mirror{i}}\) which has zero coefficient at all simple roots \(\{\alpha_j\}_{j = 1}^{i - 1}\) in its decomposition into a sum of simple roots.
  All the applied operators \(\{e_{i,l} : l \in \Columns_i\}\) are vectors corresponding to positive roots which also have zero coefficient at all simple roots \(\{\alpha_j\}_{j = 1}^{i - 1}\).
  Consequently, the application of any number of these operators to \(f_{i, \mirror{i}}\) results in zero or a vector corresponding to a negative root with zero coefficient at all simple roots \(\{\alpha_j\}_{j = 1}^{i - 1}\).
  It is now clear that if \(f^\vect{t}\) is a monomial in the expansion of \(z \cdot f_{i, \mirror{i}}^{\abs{\vect{s}}}\) then \(t_{j, \bullet} = 0\) for \(j \in [i - 1]\).

  Another important note is that any action of a single operator on a single factor either kills the factor or replaces it with another root vector.
  Thus, all the resulting monomials (after applying any of \(x, y, z\)) have the same total degree \(\abs{\vect{s}}\).
  This shows that the first two conditions in the definition of \(T(\vect{s})\) are satisfied.

  We describe now the possible results of applying operators from \(y\) to a single factor \(f_{i, \mirror{i}}\); as discussed, we need to consider only applications of at most two operators.
  In \(y\) there are two types of operators:
  \(\{e_{i, k - 1} : \max \{i + 1, i'\} \le k \le n\}\) and \(\{e_{i, \mirror{k + 1}} : d \le k < n\}\).
  When applying one operator, we have to choose one type:
  \begin{align*}
     & e_{i, k - 1} \cdot f_{i, \mirror{i}} = f_{i, \mirror{k}} & (\max \{i + 1, i'\} \le k \le n), \\
     & e_{i, \mirror{k + 1}} \cdot f_{i, \mirror{i}} = f_{i,k}  & (d \le k < n),
  \end{align*}
  so in any case the result belongs to
  \begin{equation} \label{applying_one_y_op}
    \left\{f_{i,k} : k \in \left\{d, \dots, n - 1, \mirror{n}, \dots, \mirror{\max \{i + 1, i'\}}\right\}\right\}.
  \end{equation}

  When applying two operators, we have to choose two of the same type, or one of each type:
  \begin{align*}
     & e_{i, k - 1} e_{i, k' - 1} \cdot f_{i, \mirror{i}}
    = e_{i, k - 1} \cdot f_{i, \mirror{k'}}
    = f_{k, \mirror{k'}}
     & (\max \{i + 1, i'\} \le k < k' \le n),                               \\
     & e_{i, k - 1} e_{i, k - 1} \cdot f_{i, \mirror{i}}
    = e_{i, k - 1} \cdot f_{i, \mirror{k}}
    = 2 f_{k, \mirror{k}}
     & (\max \{i + 1, i'\} \le k \le n),                                    \\
     & e_{i, \mirror{k + 1}} e_{i, \mirror{k' + 1}} \cdot f_{i, \mirror{i}}
    = e_{i, \mirror{k + 1}} \cdot f_{i, k'} = 0
     & (d \le k \le k' < n),                                                \\
     & e_{i, \mirror{k + 1}} e_{i, k' - 1} \cdot f_{i, \mirror{i}}
    = e_{i, \mirror{k + 1}} \cdot f_{i, \mirror{k'}}
    =
    \begin{cases}
      f_{k', k}, & k' \le k \\
      0,         & k' > k
    \end{cases}
     &
    \left(\begin{gathered}
            d \le k < n, \\
            \max \{i + 1, i'\} \le k' \le n
          \end{gathered}\right).
  \end{align*}
  We see that applying any two operators of \(y\) to \(f_{i, \mirror{i}}\) yields zero or a positive integer multiple of an element of
  \begin{equation} \label{applying_two_y_op}
    \left\{ f_{j,k} : \max \{i + 1, i'\} \le j \le n, \, k \in \Columns_j \setminus [d - 1] \right\}.
  \end{equation}

  In what follows, we handle the two cases \(i = i'\) and \(i < i'\) separately.

  \bigskip

  Suppose first that \(\boldsymbol{i = i'}\).
  Then \(\supp \vect{s} \subseteq \{\alpha_{i,k} : k \in \Columns_i \setminus [d - 1]\}\) (\Cref{supp_s_rectangle}), \(x\) is the empty product \(1 \in \Univ(\nlie_+)\), and
  \[
    z
    = y
    = \prod_{k = d}^{n - 1} e_{i, \mirror{k + 1}}^{s_{\bullet, k}} \prod_{k = i + 1}^n e_{i, k - 1}^{s_{\bullet, \mirror{k}}}
    = \prod_{k = d}^{n - 1} e_{i, \mirror{k + 1}}^{s_{i,k}} \prod_{k = i + 1}^n e_{i, k - 1}^{s_{i, \mirror{k}}}.
  \]
  Also, \Cref{deg_z} gives
  \[
    \deg z
    = 2 \abs{\vect{s}} - s_{\bullet, \mirror{i}} - s_{i, \bullet}
    = 2 \abs{\vect{s}} - s_{i, \mirror{i}} - \abs{\vect{s}}
    = \abs{\vect{s}} - s_{i, \mirror{i}}.
  \]
  We partition the distributions in the calculation of \(z \cdot f_{i, \mirror{i}}^{\abs{\vect{s}}}\) into two kinds:
  Either every factor gets at most one operator, or there is at least one factor getting at least two operators.

  In the first kind, one operator is applied to each of \(\abs{\vect{s}} - s_{i, \mirror{i}}\) factors, leaving \(s_{i, \mirror{i}}\) factors unaffected, so the distribution produces
  \begin{align*}
    \left( \prod_{k = d}^{n - 1} (e_{i, \mirror{k + 1}} \cdot f_{i, \mirror{i}})^{s_{i,k}} \prod_{k = i + 1}^n (e_{i, k - 1} \cdot f_{i, \mirror{i}})^{s_{i, \mirror{k}}} \right) f_{i, \mirror{i}}^{s_{i, \mirror{i}}}
     & = \left( \prod_{k = d}^{n - 1} f_{i,k}^{s_{i,k}} \prod_{k = i + 1}^n f_{i, \mirror{k}}^{s_{i, \mirror{k}}} \right) f_{i, \mirror{i}}^{s_{i, \mirror{i}}} \\
     & = \prod_{k = d}^{n - 1} f_{i,k}^{s_{i,k}} \prod_{k = i}^n f_{i, \mirror{k}}^{s_{i, \mirror{k}}}                                                          \\
     & = \prod_{\alpha \in \supp \vect{s}} f_\alpha^{s_\alpha}
    = f^\vect{s}.
  \end{align*}

  In the second kind, there is at least one factor getting two operators, which by the calculation above (\Cref{applying_two_y_op}) results in zero or a positive integer multiple of an element of \(\{f_{j,k} : i + 1 \le j \le n, \, k \in \Columns_j\}\).
  Hence, the distribution produces either zero or a positive integer multiple of a monomial \(f^\vect{t}\) for some \(\vect{t} \in \Integerge^{R_d}\) with \(\abs{\vect{s}} = \abs{\vect{t}}\) satisfying \(t_{j, \bullet} > 0\) for some \(j > i\).
  Now, \(\vect{s}\) is supported only in row \(i\), so in particular, \(s_{j, \bullet} = 0\) for all \(j > i\), hence \(f^\vect{s} \dotop{>} f^\vect{t}\) by condition (b) in \Cref{monomial_order}, i.e., \(\vect{t} \in T(\vect{s})\).

  Combining the two cases of distributions we get exactly the desired form for \(z \cdot f_{i, \mirror{i}}^{\abs{\vect{s}}}\) under the assumption \(i = i'\).

  \bigskip

  Suppose now that \(\boldsymbol{i < i'}\), then
  \[
    y = \prod_{k = d}^{n - 1} e_{i, \mirror{k + 1}}^{s_{\bullet, k}} \prod_{k = i'}^n e_{i, k - 1}^{s_{\bullet, \mirror{k}}}.
  \]
  We proceed in two steps, first evaluating \(y \cdot f_{i, \mirror{i}}^{\abs{\vect{s}}}\).
  The number of operators applied here is
  \[
    \sum_{k = d}^{n - 1} s_{\bullet, k} + \sum_{k = i'}^n s_{\bullet, \mirror{k}} = \abs{\vect{s}},
  \]
  to the same number of factors.
  We partition the distribution into the same two kinds as before.
  In the first kind, there is one operator applied to each factor, producing
  \[
    \prod_{k = d}^{n - 1} (e_{i, \mirror{k + 1}} \cdot f_{i, \mirror{i}})^{s_{\bullet, k}} \prod_{k = i'}^n (e_{i, k - 1} \cdot f_{i, \mirror{i}})^{s_{\bullet, \mirror{k}}}
    = \prod_{k = d}^{n - 1} f_{i,k}^{s_{\bullet, k}} \prod_{k = i'}^n f_{i, \mirror{k}}^{s_{\bullet, \mirror{k}}};
  \]
  let \(\vect{s}' \in \Integerge^{R_d}\) such that \(f^{\vect{s}'}\) is the above monomial.
  In the second kind, there is at least one factor to which two operators are applied, which by the calculation above (\Cref{applying_two_y_op}) results in zero or a positive integer multiple of an element of \(\{f_{j,k} : i' \le j \le n, \, k \in \Columns_j \setminus [d - 1]\}\).
  Hence, the distribution produces either zero or a positive integer multiple of \(f^\vect{t}\) for some \(\vect{t} \in \Integerge^{R_d}\) supported in \(\{\alpha_{i, \mirror{i}}\} \cup A_1 \cup A_2\) and nonzero on \(A_2\), where
  \[
    A_1 \coloneqq \left\{ \alpha_{i,l} : l \in \left\{ d, \dots, n - 1, \mirror{n}, \dots,\mirror{i'} \right\} \right\}
  \]
  consists of roots obtained by applying a single operator to one factor (\Cref{applying_one_y_op}) and
  \[
    A_2 \coloneqq \left\{ \alpha_{k,l} : i' \le k \le n, \, l \in \Columns_k \setminus [d - 1] \right\}
  \]
  consists of roots obtained by applying two operators to one factor.
  Let us do some counting: The number of operators and factors is the same, any factor gets at most two operators, hence the number of factors that got two operators is exactly the number of factors that were left unaffected.
  In other words, \(t_{i, \mirror{i}} = \sum_{A_2} \vect{t} = \sum_{k = i'}^n t_{k, \bullet}\).
  Denoting by \(T'\) the set of all multi-exponents obtained by the second case of distributions, we have
  \[
    T' \subseteq \left\{ \vect{t} \in \Integerge^{R_d} : \supp \vect{t} \subseteq \{\alpha_{i, \mirror{i}}\} \cup A_1 \cup A_2, \, \exists \alpha \in A_2 \text{ s.t.
    } t_\alpha > 0, \, t_{i, \mirror{i}} = \sum_{k = i'}^n t_{k, \bullet} \right\}
  \]
  and
  \[
    y \cdot f_{i, \mirror{i}}^{\abs{\vect{s}}} \in c f^{\vect{s}'} + \spn \{f^\vect{t} : \vect{t} \in T'\}
  \]
  for some \(c \in \Integergt\).

  \bigskip

  It remains to apply \(x = \prod_{j = i + 1}^{i'} e_{i, j - 1}^{s_{j, \bullet}}\) to the result.
  We first consider \(x \cdot f^\vect{t}\) for some \(\vect{t} \in T'\).
  \(x\) is composed of operators \(\{e_{i, j - 1} : j \in \{i + 1, \dots, i'\}\}\).
  \begin{itemize}
    \item \(f_{i, \mirror{i}}\) can be applied up to two operators without being killed, giving \(e_{i, j - 1} \cdot f_{i, \mirror{i}} = f_{i, \mirror{j}}\) for one operator or \(e_{i, j - 1} e_{i, j' - 1} \cdot f_{i, \mirror{i}} = (1 + \delta_{j, j'}) f_{j, \mirror{j'}}\) for two operators with \(j \le j'\).
    \item For \(l \in \{d, \dots, n - 1, \mirror{n}, \dots, \mirror{i'}\}\) so that \(\alpha_{i,l} \in A_1\) is arbitrary, applying one operator gives \(e_{i, j - 1} \cdot f_{i,l} = (1 + \delta_{j, i'} \delta_{l, \mirror{i'}}) f_{j,l}\), while applying two operators gives zero.
    \item All \(A_2\) factors, i.e., elements of \(\{f_\alpha : \alpha \in A_2\}\), are killed by any of these operators.
  \end{itemize}
  Thus, when calculating \(x \cdot f^\vect{t}\) we may consider only distributions applying at most two operators to any \(f_{i, \mirror{i}}\) factor, at most one operator to any \(A_1\) factor, and leaving the \(A_2\) factors unaffected.

  Let \(\vect{u} \in \Integerge^{R_d}\) such that \(f^\vect{u}\) is the result of some such distribution.
  Since \(x\) does not affect the \(A_2\) factors, we have \(u_{k, \bullet} \ge t_{k, \bullet}\) for all \(k \in \{i', \dots, n \}\).

  By the description of \(T'\) above there is a maximal \(k \in \{i', \dots, n\}\) such that \(t_{k, \bullet} > 0\).
  If \(k > i'\) then \(u_{k, \bullet} \ge t_{k, \bullet} > 0 = s_{k, \bullet}\) hence \(f^\vect{u} \dotop{<} f^\vect{s}\) according to condition (b) in \Cref{monomial_order}, as \(s_{j, \bullet} = 0\) for all \(j > i'\) and in particular for \(j > k\).
  Otherwise, \(k = i'\), so \(t_{j, \bullet} = 0\) for all \(j \in \{i' + 1, \dots, n\}\), hence \(t_{i, \mirror{i}} = t_{i', \bullet} > 0\).
  Also, in the distribution that produced \(f^\vect{t}\) in the expansion of \(y \cdot f_{i, \mirror{i}}^{\abs{\vect{s}}}\), if a factor had two operators applied to it, one of them must have been \(e_{i, i' - 1}\).
  We assign numbers to the distribution that produced \(f^\vect{t}\) in the expansion of \(y \cdot f_{i, \mirror{i}}^{\abs{\vect{s}}}\):
  \begin{itemize}
    \item \(a\):
          Number of \(f_{i, \mirror{i}}\) factors to which a single \(e_{i, i' - 1}\) operator was applied, producing \(f_{i, \mirror{i'}}\).
    \item \(b\):
          Number of \(f_{i, \mirror{i}}\) factors to which two \(e_{i, i' - 1}\) operators were applied, producing \(f_{i', \mirror{i'}}\).
    \item \(c\):
          Number of \(f_{i, \mirror{i}}\) factors to which one \(e_{i, i' - 1}\) operator and one other operator were applied, i.e., \(e_{i, \mirror{k + 1}}\) with \(k \in \{d, \dots, n - 1\}\) producing \(f_{i', k}\), or \(e_{i, k - 1}\) with \(k \in \{i' + 1, \dots, n\}\) producing \(f_{i', \mirror{k}}\).
  \end{itemize}
  Let also \(\vect{r} \in \Integerge^{\{d, \dots, n - 1, \mirror{n}, \dots, \mirror{i' + 1}\}}\) count the number of operators other than \(e_{i, i' - 1}\) applied with the \(e_{i, i' - 1}\) operators, so \(\abs{\vect{r}} = c\) and \(r_k \le s_{\bullet, k}\) for each \(k \in \{d, \dots, n - 1, \mirror{n}, \dots, \mirror{i' + 1}\}\).
  Then \(a + 2b + c = s_{\bullet, \mirror{i'}}\), the number of \(e_{i, i' - 1}\) operators in \(y\).
  Note that \(b + c\) equals the number of factors to which two operators were applied, which is also the number \(t_{i, \mirror{i}} = t_{i', \bullet}\) of factors left unaffected.
  Therefore
  \[
    f^\vect{t}
    = f_{i, \mirror{i}}^{b + c} f_{i, \mirror{i'}}^a f_{i', \mirror{i'}}^b \prod_{k = d}^{n - 1} (f_{i,k}^{s_{\bullet, k} - r_k} f_{i',k}^{r_k}) \prod_{k = i' + 1}^n (f_{i, \mirror{k}}^{s_{\bullet, \mirror{k}} - r_{\mirror{k}}} f_{i', \mirror{k}}^{r_{\mirror{k}}}).
  \]
  Note that
  \[
    t_{\bullet, k}
    = (s_{\bullet, k} - r_k) + r_k
    = s_{\bullet, k}
    \quad \left( k \in \left\{ d, \dots, n - 1, \mirror{n}, \dots, \mirror{i' + 1} \right\} \right)
  \]
  so \(t_{\bullet, k} = s_{\bullet, k}\) for all \(k \in \Columns \setminus \{\mirror{i'}\}\), as the rest of the indices give \(0 = 0\).
  We also have
  \[
    t_{\bullet, \mirror{i'}}
    = a + b \le a + 2b + c
    = s_{\bullet,\mirror{i'}}.
  \]

  Since \(x\) consists of operators \(\{e_{i, j - 1} : j \in \{i + 1, \dots, i'\}\}\), it kills any factor \(\{f_{i', l} : l \in \Columns_{i'}\}\):
  \begin{align*}
    x \cdot f^\vect{t}
     & = x \cdot \left( f_{i, \mirror{i}}^{b + c} f_{i, \mirror{i'}}^a f_{i', \mirror{i'}}^b \prod_{k = d}^{n - 1} (f_{i,k}^{s_{\bullet, k} - r_k} f_{i', k}^{r_k}) \prod_{k = i' + 1}^n (f_{i, \mirror{k}}^{s_{\bullet, \mirror{k}} - r_{\mirror{k}}} f_{i', \mirror{k}}^{r_{\mirror{k}}}) \right)                                                     \\
     & = \left( x \cdot \left( f_{i, \mirror{i}}^{b + c} f_{i, \mirror{i'}}^a \prod_{k = d}^{n - 1} f_{i,k}^{s_{\bullet,k} - r_k} \prod_{k = i' + 1}^n f_{i, \mirror{k}}^{s_{\bullet, \mirror{k}} - r_{\mirror{k}}} \right) \right) f_{i',\mirror{i'}}^b \prod_{k = d}^{n - 1} f_{i',k}^{r_k} \prod_{k = i' + 1}^n f_{i', \mirror{k}}^{r_{\mirror{k}}}.
  \end{align*}
  We assign numbers to the distribution that produced \(f^\vect{u}\) in the expansion of the last expression:
  \begin{itemize}
    \item \(a'\):
          Number of \(f_{i, \mirror{i}}\) factors to which a single \(e_{i, i' - 1}\) operator was applied, producing \(f_{i, \mirror{i'}}\).
    \item \(b'\):
          Number of \(f_{i, \mirror{i}}\) factors to which two \(e_{i, i' - 1}\) operators were applied, producing \(f_{i', \mirror{i'}}\).
    \item \(c'\):
          Number of \(f_{i, \mirror{i}}\) factors to which one \(e_{i, i' - 1}\) operator and one other operator were applied, i.e., \(e_{i, j - 1}\) with \(j \in \{i + 1, \dots, i' - 1\}\) producing \(f_{j, \mirror{i'}}\).
    \item \(g'\):
          Number of \(f_{i,k}\) factors, with \(k \in \{d, \dots, n - 1, \mirror{n}, \dots, \mirror{i'}\}\), to which one \(e_{i, i' - 1}\) operator was applied, producing \(f_{i', k}\).
          (Applying more than one operator to this factor results in zero.)
  \end{itemize}
  Then \(a' + 2b' + c' + g' = s_{i', \bullet}\), the number of \(e_{i, i' - 1}\) operators in \(x\), and we have \(a' + b' + c' \le t_{i, \mirror{i}} = t_{i', \bullet} = b + c\).
  Consequently,
  \[
    u_{i', \bullet} = t_{i', \bullet} + b' + g' \ge (a' + b' + c') + b' + g' = a' + 2b' + c' + g' = s_{i', \bullet}.
  \]
  Consider the two alternatives in the inequality above:
  If \(u_{i', \bullet} > s_{i', \bullet}\) then \(f^\vect{u} \dotop{<} f^\vect{s}\) according to condition (b) in \Cref{monomial_order}, since \(s_{j, \bullet} = 0\) for all \(j \in \{i' + 1, \dots, n\}\).
  Otherwise, \(u_{i', \bullet} = s_{i', \bullet}\) and \(a' + b' + c' = t_{i, \mirror{i}} = b + c\).
  Note that the latter equality means that in the considered distribution, all the \(f_{i, \mirror{i}}\) factors of \(f^\vect{t}\) got only \(e_{i, i' - 1}\) operators, so the rest of the operators \(\{e_{i, j - 1} : j \in \{i + 1, \dots, i' - 1\}\}\) were applied only to the \(A_1\) factors of \(f^\vect{t}\).
  Any such application is of at most one operator to each factor, which is then of the form \(e_{i, j - 1} \cdot f_{i,k} = f_{j,k}\) with \(j \in \{i + 1, \dots, i' - 1\}, k \in \{d, \dots, n - 1, \mirror{n}, \dots, \mirror{i'}\}\).
  This means that \(u_{\bullet, k} = t_{\bullet, k} = s_{\bullet, k}\) for all \(k \in \{d, \dots, n - 1, \mirror{n}, \dots, \mirror{i' + 1}\}\), and also
  \[
    u_{\bullet, \mirror{i'}} = t_{\bullet, \mirror{i'}} + a' + b' + c' = (a + b) + b + c = a + 2b + c = s_{\bullet,\mirror{i'}},
  \]
  so \(u_{\bullet, k} = s_{\bullet, k}\) for all \(k \in \Columns\) (the rest of the indices give \(0 = 0\)).
  Moreover, \(u_{j, \bullet} = s_{j, \bullet}\) is the number of \(e_{i, j - 1}\) operators in \(x\), for all \(j \in \{i + 1, \dots, i' - 1\}\).
  Therefore, \(u_{j, \bullet} = s_{j, \bullet}\) for all \(j \in \Rows\):
  \begin{itemize}
    \item If \(j \in \{1, \dots, i - 1, i' + 1, \dots, n\}\) then both are zero.
    \item If \(j = i'\) then we have equality by assumption.
    \item \(j \in \{i + 1, \dots, i' - 1\}\) was just shown.
    \item If \(j = i\) then \(\sum_{k = i}^{i'} u_{k, \bullet} = \abs{\vect{u}} = \abs{\vect{s}} = \sum_{k = i}^{i'} s_{k, \bullet}\) and equality for the other indices imply the result.
  \end{itemize}
  Thus, \(\vect{s}, \vect{u}\) have the same row and column sums and \(\supp\vect{s}\) is a chain, so by \Cref{monomial_with_chain_support_is_maximal_among_those_with_same_row_column_sums}, \(f^\vect{s} \dotop{\ge} f^\vect{u}\).

  This completes the proof that \(\vect{t} \in T'\) implies
  \[
    x \cdot f^\vect{t} \in c f^\vect{s} + \spn \left\{ f^\vect{u} : \vect{u} \in \Integerge^{R_d}, \, f^\vect{u} \dotop{<} f^\vect{s} \right\}
  \]
  for some \(c \in \Integerge\).

  \bigskip

  Finally, we evaluate
  \[
    x \cdot f^{\vect{s}'}
    = \prod_{j = i + 1}^{i'} e_{i, j - 1}^{s_{j, \bullet}} \cdot \left( \prod_{k = d}^{n - 1} f_{i,k}^{s_{\bullet, k}}\prod_{k = i'}^n f_{i, \mirror{k}}^{s_{\bullet, \mirror{k}}} \right).
  \]
  As always, this is the sum of all distributions of the operators among the factors.
  Note that any distribution that applies at least two operators indexed by \(i < j \le j' \le i'\) to the same factor \(f_{i,l}\) with \(l \in \{d, \dots, n - 1, \mirror{n}, \dots, \mirror{i'}\}\) produces zero since \(i < i' \le d \le l\) implies \(e_{i, j - 1} e_{i, j' - 1} \cdot f_{i,l} = 0\).
  Thus, we concern ourselves only with distributions of at most one operator applied to any factor.
  Since the number of operators is
  \[
    \deg x = \sum_{j = i + 1}^{i'} s_{j, \bullet} = \abs{\vect{s}} - s_{i, \bullet}
  \]
  and the number of factors is
  \(\abs{\vect{s}'} = \abs{\vect{s}}\), there are exactly \(s_{i, \bullet}\) factors left unaffected.
  There is at least one distribution resulting in \(f^\vect{s}\), namely,
  \[
    \left( \prod_{j = i + 1}^{i'} \left( \prod_{k = d}^{n - 1} (e_{i, j - 1} \cdot f_{i,k})^{s_{j,k}} \prod_{k = i'}^n (e_{i, j - 1} \cdot f_{i, \mirror{k}})^{s_{j, \mirror{k}}} \right) \right)\left( \prod_{k = d}^{n - 1} f_{i,k}^{s_{i,k}} \prod_{k = i'}^n f_{i, \mirror{k}}^{s_{i, \mirror{k}}} \right),
  \]
  where the product in the last pair of parentheses has exactly \(s_{i, \bullet}\) unaffected factors.

  Let now \(\vect{t} \in \Integerge^{R_d} \setminus \{\vect{s}\}\) such that \(f^\vect{t}\) is a monomial in the expansion of \(x \cdot f^{\vect{s}'}\), we must prove \(f^\vect{s} \dotop{>} f^\vect{t}\).
  As discussed above, \(f^\vect{t}\) was produced by a distribution of at most one operator applied to any factor.
  Any application of operator to factor is of the form \(e_{i, j - 1} \cdot f_{i,l} = b f_{j,l}\) with \(j \in \{i + 1, \dots, i'\}, l \in \{d, \dots, n - 1, \mirror{n}, \dots, \mirror{i'}\}\) and some \(b \in \{1, 2\}\).
  This means that the application of the operators does not change the sums along each column, i.e., \(t_{\bullet, l} = s'_{\bullet, l} = s_{\bullet, l}\) for all \(l \in \Columns\).
  In addition, for \(j \in \{i + 1, \dots, i'\}\), \(t_{j, \bullet}\) is the number of operators \(e_{i, j - 1}\) in \(x\), which is \(s_{j, \bullet}\).
  We have that \(t_{i, \bullet}\) equals the number of unaffected factors which we already calculated to be \(s_{i, \bullet}\).
  For the rest of the rows, i.e., \(j \in \{1, \dots, i - 1, i' + 1, \dots, n\}\), we have \(t_{j, \bullet} = 0 = s_{j, \bullet}\).
  So in total, \(t_{j, \bullet} = s_{j, \bullet}\) for all \(j \in \Rows\).
  Then \Cref{monomial_with_chain_support_is_maximal_among_those_with_same_row_column_sums} implies that \(f^\vect{s} \dotop{\ge} f^\vect{t}\).

  In total, \(x \cdot f^{\vect{s}'} \in c f^\vect{s} + \spn \{f^\vect{t} : \vect{t} \in \Integerge^{R_d}, \, f^\vect{s} \dotop{>} f^\vect{t}\}\) for some \(c \in \Integergt\) which completes the proof of the lemma.
\end{proof}

\begin{proof}[\hypertarget{proof_chain_partition}{Proof of}~\Cref{chain_partition}]
  The proof is by induction on \(|A|\).
  The base case is \(A = \emptyset\) where there is nothing to prove, so suppose that \(A \ne \emptyset\) and that the assertion holds for any subset of \(R_d\) of strictly smaller cardinality.

  For each \(i \in [n]\) set \(A_i \coloneqq \{\alpha_{i,l} : l \in \Columns_i\} \cap A\) (elements of \(A\) on row \(i\)) and define an increasing sequence \((b_i)_{i = 0}^n \in (\{0\} \cup \Columns)^{n + 1}\) inductively by \(b_0 \coloneqq 0\) and
  \[
    b_{i + 1} \coloneqq \max \left( \{b_i\} \cup \{l \in \Columns_{i + 1} : \alpha_{i + 1, l} \in A\} \right);
  \]
  in particular we have the property \(\alpha_{i,l} \in A \Rightarrow l \le b_i\).
  In words, \(b_i\) is the greatest column with an element of \(A\) on row \(i\) or less.
  Set \(A_{i,l} \coloneqq \{\alpha_{i, l'} : l \le l' \in \Columns_i\} \cap A\) (elements of \(A\) on row \(i\) in column \(l\) or greater) and define
  \[
    C_0 \coloneqq \bigsqcup_{i = 1}^n A_{i, b_{i - 1}} \subseteq A.
  \]
  Let \(i_0 \in [n]\) be minimal with \(A_{i_0} \ne \emptyset\), which exists since \(\bigcup_{i = 1}^n A_i = A \ne \emptyset\).
  We have \(b_{i_0 - 1} = 0\).
  Then \(C_0 \supseteq A_{i_0, b_{i_0 - 1}} = A_{i_0, 0} = A_{i_0} \ne \emptyset\) ensures \(C_0 \ne \emptyset\).
  \(C_0\) is a chain, because for any pair of incomparable elements \(\alpha_{i,j}, \alpha_{k,l} \in A\), i.e., the indices \(i, k \in [d], j \in \Columns_i, l \in \Columns_k\) satisfy \(i < k\) and \(j > l\), we have \(l < j \le b_i \le b_{k - 1}\) hence \(\alpha_{k,l} \notin A_{k, b_{k - 1}}\) therefore \(\alpha_{k,l} \notin C_0\).

  Set \(A' \coloneqq A \setminus C_0\), a proper subset.
  By the induction hypothesis, there is a partition into chains \(A' = \bigsqcup_{k = 1}^{a'} C_k, a' \coloneqq \width(A')\) such that \((i_k)_{k = 1}^{a'}\) is strictly increasing.
  It is clear that \(A = \bigsqcup_{k = 0}^{a'} C_k\) is a partition into chains.
  \((i_k)_{k = 0}^{a'}\) is strictly increasing because \(A_{i_0} \subseteq C_0\) hence \(A'_{i_0} = \emptyset\) implying \(i_1 > i_0\).

  Write \(a \coloneqq \width(A)\), we claim that \(a = a' + 1\) to finish the proof.
  Certainly \(a \le a' + 1\), since we have constructed a partition of \(A\) into \(a' + 1\) chains.
  By Dilworth's theorem (\cite{dilworth1950}), to show the reverse inequality \(\width(A) = a \ge a' + 1\) it suffices to find an antichain in \(A\) of cardinality \(a' + 1\).
  Dilworth's theorem also provides an antichain \(\tilde{C} \subseteq A'\) of cardinality \(\width(A') = a'\).
  An antichain in \(R_d\) is of the form \(\tilde{C} = \{\alpha_{k_i, l_i}\}_{i = 1}^{a'}\) where \(k_i \in [d], l_i \in \Columns_{k_i}\) with the sequence \((k_i)_{i = 1}^{a'}\) strictly increasing and the sequence \((l_i)_{i = 1}^{a'}\) strictly decreasing.
  Since \(\alpha_{k_1, l_1} \in A' = A \setminus C_0\), \(\alpha_{k_1, l_1} \notin A_{k_1, b_{k_1 - 1}}\), hence \(l_1 < b_{k_1 - 1}\).
  Let \(k_0 \in \{0, \dots, k_1 - 1\}\) be minimal with \(b_{k_0} = b_{k_1 - 1}\); since \(b_0 = 0 \le l_1 < b_{k_0}\) we have \(k_0 > 0\).
  Moreover, \(b_{k_0} > b_{k_0 - 1}\) so \(b_{k_0} = \max \{l \in \Columns_{k_0} : \alpha_{k_0, l} \in A\}\) hence \(\alpha_{k_0, b_{k_0}} \in A\), and \(\alpha_{k_0, b_{k_0}} \in A_{k_0, b_{k_0 - 1}} \subseteq C_0\).
  Set \(l_0 \coloneqq b_{k_0} > l_1\).
  We get that \(\{\alpha_{k_i, l_i}\}_{i = 0}^{a'} \subseteq A\) is an antichain since the sequence \((k_i)_{i = 0}^{a'}\) is strictly increasing and the sequence \((l_i)_{i = 0}^{a'}\) is strictly decreasing, and it has cardinality \(a' + 1\) as required.
\end{proof}

\begin{proof}[\hypertarget{proof_admissible_cells}{Proof of}~\Cref{admissible_cells}]
  Recall that \(U \in C'_I\) is uniquely determined by the scalars \(\{c_{i,j} :i \in I, j \in [2n] \setminus ([i] \cup I)\}\) such that \(\{ u_i \coloneqq w'_i + \sum_{j \in [2n] \setminus ([i] \cup I)} c_{i,j} w'_j\}_{i \in I}\) is a basis of \(U\).
  Then \(C'_I\) has as coordinate ring the polynomial ring \(\mathcal{A} \coloneqq \Complex [\zeta_{i,j} : i \in I, j \in [2n] \setminus ([i] \cup I)]\) with the coordinate functions given by \(\zeta_{i,j}(U) = c_{i,j}\) as above.
  For ease of notation, we also set \(\zeta_{i,i} = 1\) for \(i \in I\) and \(\zeta_{i,j} = 0\) for \(j \in ([i] \cup I) \setminus \{i\}\).

  \(U \in \SpGra(d,2n)\) if and only if \((\pr_{13} u_k, \pr_{13} u_l) = 0\) for every \(k, l \in I\).
  Let \(p_{k,l} \in \mathcal{A}\) be the polynomial given as a function on \(C'_I\) by \(U \mapsto (\pr_{13} u_k, \pr_{13} u_l)\).
  Then \(U \in \SpGra(d,2n)\) if and only if \(p_{k,l}(U) = 0\) for every \(k, l \in I\).
  Since \(\pr_{13} = \pr'_{[2d]}\),
  \[ p_{k,l} = \sum_{i = 1}^{2d} \sum_{j = 1}^{2d} (w'_i, w'_j) \zeta_{k,i} \zeta_{l,j}. \]
  For \(i, j \in [2d]\) we have \((w'_i, w'_j) = 0\) unless \(j = \dmirror{i}\), so
  \begin{equation} \label{p_kl}
    p_{k,l} = \sum_{i = 1}^{2d} (w'_i, w'_{\dmirror{i}}) \zeta_{k,i} \zeta_{l, \dmirror{i}}.
  \end{equation}

  Suppose \(I \cap \dmirror{I} = \emptyset\), we show that \(W'_I \in C'_I\) belongs to \(\SpGra(d,2n)\), so \(C'_I \cap \SpGra(d,2n) \ne \emptyset\).
  Indeed, let \(k, l \in I\), then \(\zeta_{k,i}(W'_I) = \delta_{k,i}\) hence \(p_{k,l}(W'_I) = \pm \zeta_{l, \dmirror{k}}(W'_I) = \pm \delta_{l, \dmirror{k}}\); but this is zero because \(k, l \in I\) and \(I \cap \dmirror{I} = \emptyset\).

  Conversely, let \(k \in I \cap \dmirror{I}\), we show that \(p_{k, \dmirror{k}} = 1\) on \(C'_I\) hence \(C'_I \cap \SpGra(d,2n) = \emptyset\).
  Replacing \(k\) by \(\dmirror{k}\) if necessary, we may assume \(k \le d\), so \(k, \dmirror{k} \in I\) and \(k < \dmirror{k}\).
  A term of \(p_{k, \dmirror{k}}\) is nonzero only if \(k \le i\) and \(\dmirror{k} \le \dmirror{i}\), i.e., \(i = k\).
  Hence \(p_{k, \dmirror{k}} = (w'_k, w'_{\dmirror{k}}) = 1\).
\end{proof}

\begin{proof}[\hypertarget{proof_affineness}{Proof of}~\Cref{affineness}]
  We use the coordinate ring \(\mathcal{A}\), the conventions and the formula \eqref{p_kl} from the proof of \Cref{admissible_cells}.
  \(C'_I \cap \SpGra(d,2n)\) is the vanishing locus of the ideal \(\mathcal{I} \coloneqq \langle p_{k,l} : k, l \in I \rangle \vartriangleleft \mathcal{A}\).
  By skew-symmetry of the symplectic form, \(p_{k,k} = 0\) and \(p_{k,l} = - p_{l,k}\), so \(\mathcal{I} = \langle p_{k,l} : k, l \in I, \, k < l \rangle\).

  Fix \(k, l \in I\) with \(k < l\).
  \(\zeta_{k,i} \zeta_{l, \dmirror{i}} = 0\) unless \(k \le i\) and \(l \le \dmirror{i}\).
  Therefore, by \eqref{p_kl}, \(p_{k,l} = 0\) unless \(k < l \le 2d\) and \(k \le \dmirror{l}\).  But \(k, l \in I\), so admissibility of \(I\) means that \(k \ne \dmirror{l}\).
  Let
  \[
    K \coloneqq \left\{ (k,l) \in I^2 : k < l \le 2d, \, k < \dmirror{l} \right\}
    = \left\{ (k,l) \in I^2 : k \le d, \, k < l < \dmirror{k} \right\}.
  \]
  Hence \(\mathcal{I} = \langle p_{k,l} : (k,l) \in K \rangle\).
  Let now \((k,l) \in K\).

  Note that \((w'_i, w'_{\dmirror{i}})\) is \(1\) for \(i \le d\) and \(-1\) for \(i > d\).
  By admissibility, \(\dmirror{k}, \dmirror{l} \notin I\), so the terms \(i = k \le d\) and \(i = \dmirror{l}\) contribute \(\zeta_{l, \dmirror{k}}\) and \((w'_{\dmirror{l}}, w'_l) \zeta_{k, \dmirror{l}}\).
  All other terms (those with \(i \in [2d] \setminus \{k, \dmirror{l}\}\)) have \(\zeta_{k,i} = 0\) if \(i \in I\) and \(\zeta_{l, \dmirror{i}} = 0\) if \(i \in \dmirror{I}\).
  Thus, all other nonzero terms have \(i, \dmirror{i} \notin I\).
  Then \(p_{k,l} = \zeta_{l, \dmirror{k}} - q_{k,l}\) where
  \[
    q_{k,l} \coloneqq - (w'_{\dmirror{l}}, w'_l) \, \zeta_{k, \dmirror{l}}
    - \sum_{\substack{k < i < \dmirror{l} \\ i \notin I \cup \dmirror{I}}} (w'_i, w'_{\dmirror{i}}) \, \zeta_{k,i} \zeta_{l, \dmirror{i}}.
  \]

  We have
  \[
    \left\{ \zeta_{l',\dmirror{k'}} : (k',l') \in K \right\}
    = \left\{ \zeta_{i,j} : i \in I, \, j \in \dmirror{I}, \, \dmirror{j} < i < j \right\};
  \]
  no such coordinate occurs in \(q_{k,l}\):
  The coordinate \(\zeta_{k, \dmirror{l}}\) has \(\dmirror{\dmirror{l}} = l > k\), and in each of the remaining coordinates \(\zeta_{k,i}, \zeta_{l, \dmirror{i}}\) the second index (\(i\) or \(\dmirror{i}\)) does not belong to \(\dmirror{I}\).
  Hence \(q_{k,l} \in \mathcal{B}\), where \(\mathcal{B} \subseteq \mathcal{A}\) is the polynomial ring generated by all coordinates other than \(\{\zeta_{l, \dmirror{k}} : (k,l) \in K\}\).
  Since \(\mathcal{A} = \mathcal{B}[\zeta_{l, \dmirror{k}} : (k,l) \in K]\) and \(\mathcal{I} = \langle \zeta_{l, \dmirror{k}} - q_{k,l} : (k,l) \in K \rangle\), the substitution epimorphism \(\zeta_{l, \dmirror{k}} \mapsto q_{k,l}\) gives \(\mathcal{A} / \mathcal{I} \simeq \mathcal{B}\).
  Consequently, \(C'_I \cap \SpGra(d,2n)\) is an affine space of codimension \(\abs{K}\) in \(C'_I\).

  Finally, for \(l \in I \cap [2d]\) the number of \(k\) with \((k,l) \in K\) is \(\abs{[l - 1] \cap I}\) for \(l \le d\)
  and \(\abs{[\dmirror{l} - 1] \cap I}\) for \(l > d\). Hence
  \[
    \abs{K} = \binom{\abs{[d] \cap I}}{2} + \sum_{i \in [d] \cap \dmirror{I}} \abs{[i - 1] \cap I}.
  \]
\end{proof}

\begin{proof}[\hypertarget{proof_stratum_dim}{Proof of}~\Cref{stratum_dim}]
  Recall that \(\SpGra(d,2n)_{k,l}\) is a disjoint union of the Schubert cells
  \[ \bigsqcup_{I \in \mathcal{I}} (C'_I \cap \SpGra(d,2n)), \]
  where
  \[
    \mathcal{I} \coloneqq \left\{ I \in \binom{[2n]}{d} : I\text{ admissible}, \, \abs{I \setminus [d]} = k, \, \abs{I \setminus [2d]} = l \right\}.
  \]
  Since the cells are affine spaces (\Cref{affineness}), the dimension of the stratum is the maximum of their dimensions.

  Let \(I \in \mathcal{I}\) and write
  \begin{gather*}
    J \coloneqq I \cap [d] \in \binom{[d]}{d - k}, \quad
    K' \coloneqq I \cap [2d] \setminus [d] \in \binom{[2d] \setminus [d]}{k - l}, \\
    L \coloneqq I \setminus [2d] \in \binom{[2n] \setminus [2d]}{l},
  \end{gather*}
  so that \(I = J \sqcup K' \sqcup L\).
  By admissibility of \(I\), \(J \cap \dmirror{K'} = \emptyset\), so \(\dmirror{K'} \in \binom{[d] \setminus J}{k - l}\).
  Let \(K \in \binom{[k]}{k - l}\) be the set of positions of the elements of \(\dmirror{K'}\) in the increasing sequence of the \(k\) elements of \([d] \setminus J\), i.e.,
  \[ K \coloneqq \left\{ \abs{[i] \setminus J} : i \in \dmirror{K'} \right\}. \]

  Recall (\Cref{affineness}) that
  \[
    \dim (C'_I \cap \SpGra(d,2n))
    = d (2n - d) + \binom{d + 1}{2} - \binom{d - k}{2} - \sum I - \sum_{i \in [d] \cap \dmirror{I}} \abs{[i - 1] \cap I}.
  \]
  Since \([d] \cap \dmirror{I} = \dmirror{K'}\), we have
  \[ \sum I = (k - l)(2d + 1) + \sum J + \sum L - \sum_{i \in \dmirror{K'}} i \]
  and \(\abs{[i - 1] \cap I} = \abs{[i - 1] \cap J}\) for \(i \in \dmirror{K'}\).
  Moreover, \(i - \abs{[i - 1] \cap J} = \abs{[i] \setminus J}\) for \(i \in [d] \setminus J\), so
  \(\sum_{i \in \dmirror{K'}} (i - \abs{[i - 1] \cap J}) = \sum K\).
  Thus
  \begin{multline*}
    \dim(C'_I \cap \SpGra(d,2n)) \\
    = d (2n - d) + \binom{d + 1}{2} - \binom{d - k}{2} - (k - l)(2d + 1) - \sum J + \sum K - \sum L.
  \end{multline*}

  As \(J \subseteq [d]\), \(K \subseteq [k]\) and \(L \subseteq [2n] \setminus [2d]\) have \(d - k\), \(k - l\) and \(l\) elements, respectively,
  \[
    \sum J \ge \binom{d - k + 1}{2}, \quad
    \sum K \le \binom{k + 1}{2} - \binom{l + 1}{2}, \quad
    \sum L \ge 2dl + \binom{l + 1}{2},
  \]
  with equality for \(J_0 \coloneqq [d - k]\), \(K_0 \coloneqq [k] \setminus [l]\) and \(L_0 \coloneqq \{2d + 1, \dots, 2d + l\}\).
  These come from \(I_0 \coloneqq J_0 \sqcup K'_0 \sqcup L_0 \in \mathcal{I}\) with \(K'_0 \coloneqq \{d + 1, \dots, d + k - l\}\):
  the elements of \([d] \setminus J_0 = \{d - k + 1, \dots, d\}\) in positions \(K_0\) are \(\dmirror{K'_0} = \{d - k + l + 1, \dots, d\}\),
  and \(I_0\) is admissible since these are disjoint from \(J_0\).
  Hence the maximal cell dimension is
  \begin{multline*}
    d (2n - d) + \binom{d + 1}{2} - \binom{d - k}{2} - (k - l)(2d + 1) \\
    - \binom{d - k + 1}{2} + \binom{k + 1}{2} - 2\binom{l + 1}{2} - 2dl,
  \end{multline*}
  which simplifies to the claimed value.
\end{proof}

\bibliographystyle{amsalpha}
\bibliography{main}

\end{document}